\documentclass[11pt]{article}%
\usepackage{amssymb,amsmath,amsfonts,amsthm,array,bm,bbm,color}%
\usepackage{amsmath}
\usepackage{graphicx}
\usepackage{enumitem}
\usepackage{appendix}
\usepackage{mathrsfs}
\usepackage[normalem]{ulem}
\providecommand{\U}[1]{\protect\rule{.1in}{.1in}}
\usepackage[
  deletedmarkup=sout,    %ÖÐ»®ÏßÉ¾³ý
  todonotes={textwidth=2.5cm} %comment¿í¶È
]{changes}
\definechangesauthor[name={Tang}, color=blue]{A}
\setdeletedmarkup{\ifmmode\textcolor{black}{\text{\sout{$#1$}}}\else\textcolor{black}{\sout{#1}}\fi}

\usepackage[
a4paper,
left=22mm,
right=22mm,
top=22mm,
bottom=25mm
]{geometry}

\numberwithin{equation}{section}

\newtheorem{theorem}{Theorem}[section]
\newtheorem{lemma}[theorem]{Lemma}

\newtheorem{proposition}[theorem]{Proposition}
\newtheorem{remark}[theorem]{Remark}

\newtheorem{definition}[theorem]{Definition}

\newtheorem{assumption}[theorem]{Assumption}
\def\<{\langle}
\def\>{\rangle}
\def\E{\mathbb{E}}
\def\P{\mathbb{P}}
\def\R{\mathbb{R}}
\def\T{\mathbb{T}}
\def\Z{\mathbb{Z}}
\def\d{{\rm d}}

\begin{document}

\title{Particle approximation and scaling limit of white noise solutions to 2D Euler equations with L\'evy transport noise}

\author{Dejun Luo$^{1,2}$\thanks{Email: luodj@amss.ac.cn} \quad Bin Tang$^{3}$\thanks{Email: tangbin@njust.edu.cn} \quad Feifan Teng$^{1,2}$\thanks{Email: tengfeifan@amss.ac.cn} \bigskip \\
{\scriptsize $^1$SKLMS, Academy of Mathematics and Systems Science, Chinese Academy of Sciences, Beijing 100190, China} \\
{\scriptsize $^2$School of Mathematical Sciences, University of Chinese Academy of Sciences, Beijing 100049, China} \\
{\scriptsize $^3$School of Mathematics and Statistics, Nanjing University of Science and Technology, Nanjing, Jiangsu, 210094, China} \\
}

\maketitle

\vspace{-15pt}

\begin{abstract}
We study the vorticity form of incompressible 2D Euler equations on the torus, driven by a pure jump L\'evy transport noise which is understood in the Marcus sense. 
 %We first consider the associated point-vortex system and prove that, for independent uniformly distributed initial positions and Gaussian intensities, it admits a unique global strong solution without collisions, and that its stochastic flow preserves Lebesgue measure. 
We first construct stationary white-noise solutions to stochastic 2D Euler equations by considering the point-vortex approximation with independent Gaussian intensities and uniformly distributed initial positions. Next, we show that in the limits of high-frequency and low-intensity noises, these solutions converge to the unique stationary white noise solution of the stochastic 2D Navier--Stokes equations driven by space-time white noise, so that purely discontinuous approximations give rise to a continuous stochastic dynamics.
\end{abstract}



%\tableofcontents

\section{Introduction}

%Small-scale eddies are often created by obstacles or irregularities, too complex to describe deterministically. We idealize their creation as instantaneous, divergence-free jumps of the fluid velocity (see also \cite{Flandolinotes}). 

We consider the stochastic two-dimensional (2D) incompressible Euler equations driven by pure jump L\'evy transport noise on the torus $\T^2=\R^2/\Z^2$:
\begin{equation} \label{eq: intro-Euler}
  \d\omega_t+u_t\cdot\nabla\omega_t\,\d t
  +\sum_{k}\theta_k\sigma_k\cdot\nabla\omega_{t-}\diamond\d Z_t^k=0,
  \quad u_t=K*\omega_t,
\end{equation}
where $\omega$ and $u$ are respectively the fluid vorticity and velocity field, related by the Biot--Savart kernel $K$; $\theta= (\theta_k)_{k\in\Z_0^2}\in\ell^2(\Z_0^2)$ are the coefficients of noise, which will be assumed to be finitely supported on $\Z_0^2$ and radially symmetric, $\{ \sigma_k\}_{k\in\Z_0^2}$ are divergence-free vector fields, and $\{Z^k\}_{k\in\Z_0^2}$ is a family of mutually independent pure jump L\'evy processes; see Subsection \ref{subs-equation-notation-levy-noise} for more details. The notation $\diamond\, \d$ denotes the Marcus integral which preserves the chain rule in stochastic calculus and corresponds nicely to the Lagrangian structure of the equation; it is the natural framework for transport noise driven by jump processes, see \cite{HP23} and Subsection \ref{subs-marcus-solution-concepts} below. Moreover, similarly as the deterministic 2D Euler equation, the dynamics of \eqref{eq: intro-Euler} preserves the white-noise measure $\mu$ (also called the enstrophy measure), i.e.\ the law of spatial white noise on $\T^2$, which is a centered Gaussian measure supported on the Sobolev space $H^{-1-\delta}(\T^2)$ for every $\delta>0$.

The purpose of this paper is two-fold. Firstly, we will construct stationary white-noise solutions of Eq. \eqref{eq: intro-Euler}, namely, solutions having the white-noise measure $\mu$ as their one-time marginals. The construction is based on approximation by stochastic point-vortex system with Marcus noises:
\begin{equation}\label{stoch-point-vortex-syst}
  \d X_t^{i,N}
  =\frac1{\sqrt N}\sum_{j\neq i}\xi_j K\bigl(X_t^{i,N}-X_t^{j,N}\bigr)\,\d t
  +\sum_{k}\theta_k\sigma_k\bigl(X_{t-}^{i,N}\bigr)\diamond\d Z_t^k,
  \quad i=1,\ldots,N.    
\end{equation}
We prove that, for independent standard Gaussian intensities $\xi_i$ and initial vortices $X_0^i$ uniformly distributed on $\T^2$ that are independent of the noises $\{Z^k \}_k$, the above system admits $\P$-a.s. a unique global strong solution without collisions. The empirical vorticity $\omega_t^N= N^{-1/2} \sum_{i=1}^N \xi_i \delta_{X_t^{i,N}}$ is stationary in law, since the flow of \eqref{stoch-point-vortex-syst} preserves the Lebesgue measure on $(\T^2)^N$. As $N\to\infty$, the weak limits of $\omega^N$ give us stationary white-noise solutions to Eq. \eqref{eq: intro-Euler}. Secondly, we show that, in the scaling limits of high-frequency and low-intensity noises, these solutions converge to the unique stationary white-noise solution of the stochastic 2D Navier--Stokes equation driven by space-time white noise. As a result, small-scale jump transport noises manifest themselves, in the scaling limit, as an effective viscosity and a Gaussian forcing, both determined by the second moment of the L\'evy measure of $\{Z^k \}_k$. Our results extend the previous works \cite{FlandoliLuo2019, FlandoliLuo2020} to the jump noise setting.

The statistical description of the 2D Euler dynamics by invariant measures goes back to Albeverio, Ribeiro de Faria and H\o egh-Krohn \cite{Albeverio1979}, who constructed the Gibbsian measures given by the energy and enstrophy functionals of the periodic Euler flow and proved their infinitesimal invariance. Using the method of Galerkin approximations, Albeverio and Cruzeiro \cite{AlbeverioCruzeiro1990} proved the existence of global Euler flow such that a family of Gaussian (Gibbs) measures is invariant; they also showed that the same measures are invariant for the stochastic 2D Navier--Stokes equation with space time white-noise force, thus providing its stationary solutions. This stochastic Navier--Stokes equation was also studied by Da Prato and Debussche \cite{DaPratoDebussche2002} who proved pathwise uniqueness for almost every initial condition with respect to the invariant measure. These works motivate the study of white-noise solutions of the inviscid Euler equation.

Since the white-noise measure $\mu$ is supported on distributions of negative Sobolev regularity, a suitable meaning for the 2D Euler equation in this setting is given by the weak vorticity formulation, a notion previously used in \cite{Delort91, Schochet95} to treat measure-valued initial vorticity. Flandoli \cite{FL17} revisited the Albeverio--Cruzeiro theory in this framework and constructed white-noise solutions to 2D Euler equations as limits of random point vortices, uniformly distributed and rescaled according to the central limit theorem. With a further approximation of point vortices by vortex patches, he was able to show that $L^\infty$-vorticity solutions converge to white-noise solutions, thus connecting the latter to the classical well-posedness theory of Yudovich \cite{Yudovich}. Later, Flandoli and Saal \cite{FlandoliSaal2019} also constructed stationary white-noise solutions to the modified surface quasi-geostrophic (mSQG) equation, which shares with 2D Euler the transport structure and the invariant measure $\mu$.

A natural extension of the above results is to consider stochastic 2D Euler equations with Brownian transport noises in the Stratonovich form. The corresponding stochastic point-vortex system contains an environmental noise, instead of independent Brownian motions as considered in many particle systems. Flandoli, Gubinelli and Priola \cite{FGP11} showed that a generic environmental noise prevents the coalescence of point vortices and yields global well-posedness of the vortex dynamics; the same regularization mechanism prevents the collapse of Vlasov--Poisson point charges \cite{DelarueFV} and the vortex system of mSQG equations \cite{LuoSaal2021}. Building on the results of \cite{FL17, FGP11}, Flandoli and Luo \cite{FlandoliLuo2019} constructed $\rho$-white noise solutions to the stochastic 2D Euler equations with Brownian transport noise via approximation by random point vortices; moreover, their densities $\rho$ with respect to $\mu$ are shown to satisfy a Fokker--Planck equation in weak form, together with a gradient-type estimate. Under a suitable scaling of the transport noises, Flandoli and Luo \cite{FlandoliLuo2020} further proved that stationary white-noise solutions of stochastic 2D Euler equations converge weakly to the unique stationary solution of 2D Navier--Stokes equations with space-time white noise, see \eqref{eq:intro-limit-equation} below which is the vorticity form of the equation studied in \cite{DaPratoDebussche2002}. Later on, they proved in \cite{FlandoliLuo2021} that the same limit equation can be derived directly from the empirical vorticity $\omega^N$, provided that the noises in the stochastic point-vortex system in \cite{FlandoliLuo2019} are rescaled in a proper way, without resorting to the stochastic 2D Euler equation with Brownian transport noise as an intermediate step. Luo and Zhu \cite{LuoZhu2021} adapted the methods in \cite{FlandoliLuo2019, FlandoliLuo2020} to construct white-noise solutions of the stochastic mSQG equation driven by transport noise and showed that, under a similar scaling of the noise, the solutions converge weakly to the unique stationary solution of the dissipative mSQG equation driven by space-time white noise; in this setting, the main difficulty is to show the uniqueness of stationary solutions to the limit equation, which follows the approach of \cite{GubPer20}.

As a comparison with more regular settings, let us recall that Flandoli, Galeati and Luo \cite{FlanGalLuo2021} considered the stochastic 2D Euler equations with Brownian transport noise and $L^2$-initial vorticity; under a suitable rescaling of transport noises, they proved that $L^2$-weak solutions converge to the unique solution of deterministic 2D Navier--Stokes equation. This result was inspired by the slightly earlier work \cite{Gal20} on the scaling limit of stochastic linear transport equations, which is the source of a series of recent works on regularization and dissipation enhancement by transport noise for fluid dynamics equations, see e.g. \cite{Agresti, Agresti26, ButFlaLuo26, BFLT26, FlanGalLuo2021b, FlandoliLuo2021b, FlaRusso26} and the lecture notes \cite{FlaLuongo23}. In the recent paper \cite{LT25}, Luo and Teng have extended the results in \cite{FlanGalLuo2021, Gal20} to the setting of SPDEs with L\'evy transport noise which is understood in the Marcus sense, see also \cite{FlaPapReh25} for related work on this topic. 

In the remainder parts of this section, we first introduce some useful notation and the solution concept in Subsections \ref{subs-equation-notation-levy-noise} and \ref{subs-marcus-solution-concepts}, then we will present in Subsection \ref{subs-main-results} the exact formulations of our models and state the main results, including the global well-posedness of the Marcus point-vortex system (Theorem \ref{thm:intro-global-solvability}), the existence of stationary white-noise solutions to the L\'evy-driven 2D Euler equation (Theorem \ref{thm:intro-white-noise-existence}), and the scaling limit to the stochastic 2D Navier--Stokes equation (Theorem \ref{thm:intro-scaling-limit}). We will discuss along the way the main difficulties and the strategies of proofs. Finally, we remark that, following the approach in \cite{FlandoliLuo2021}, we can also rescale the noises in the stochastic point-vortex system \eqref{stoch-point-vortex-syst} and show that the associated empirical vorticity $\omega^N$ converges weakly to the unique stationary solution of 2D Navier-Stokes equation \eqref{eq:intro-limit-equation} drvien by space-time white noise. We omit such an extension to save size of the paper.

\subsection{Notation and structure of the noise}
\label{subs-equation-notation-levy-noise}
Throughout the paper, we work on the torus $\T^2:=\R^2/\Z^2$ equipped with normalized Lebesgue measure. For $x,y\in\T^2$, we denote the distance by
\[
|x-y|:=\min_{m\in\Z^2}|x-y+m|,
\quad |x|:=|x-0|.
\]
For $s\in\R$, we write $H^s(\T^2)$ for the usual inhomogeneous Sobolev space of order $s$, with $H^0(\T^2)=L^2(\T^2)$, and denote by $L_0^2(\T^2)$ the subspace of functions with zero spatial average. The notation $\langle\cdot,\cdot\rangle$ stands for the duality pairing between distributions and test functions.

We next introduce the standard real trigonometric basis $\{e_k\}_{k\in\Z_0^2}$ of $L_0^2(\T^2)$, where $\Z_0^2:=\Z^2\setminus\{0\}$. Let $\{\Z_+^2,\Z_-^2\}$ be a partition of $\Z_0^2$ satisfying $\Z_-^2=-\Z_+^2$. Define
\[
e_k(x):=\sqrt{2}
\begin{cases}
\cos(2\pi k\cdot x), & k\in\Z_+^2,\\[0.4ex]
\sin(2\pi k\cdot x), & k\in\Z_-^2.
\end{cases}
\]
These functions satisfy
\[
-\Delta e_k=4\pi^2|k|^2e_k,
\quad k\in\Z_0^2.
\]
We shall also use the notation
\begin{equation*}
\langle k\rangle:=\bigl(1+4\pi^2|k|^2\bigr)^{1/2}.
\end{equation*}
With this notation, the Sobolev norm is given by
\[
\|f\|_{H^s(\T^2)}^2
=|\langle f,1\rangle|^2
+\sum_{k\in\Z_0^2}\langle k\rangle^{2s}
|\langle f,e_k\rangle|^2.
\]

Let $(\Omega,\mathcal F,(\mathcal F_t)_{t\geq0},\P)$ be a filtered probability space; we now present the pure jump L\'evy vector field defined on $\Omega$: 
\begin{equation}\label{eq:fixed-levy-transport-field}
L_\theta(t,x)
:=\sum_{k\in\Z_0^2}\theta_k\sigma_k(x)Z_t^k.
\end{equation}
Here, the coefficients $\theta=\{\theta_k\}_{k\in\Z_0^2}$ form a real sequence belonging to $\ell^2(\Z_0^2)$, the space of square-summable sequences indexed by $\Z_0^2$; furthermore, $\|\theta\|_{\ell^2}=1$ and $\theta_k$ is radially symmetric in $k$, that is, $\theta_k=\theta_j$ whenever $|k|=|j|$. For simplicity, we assume that only finitely many components of $\theta$ are nonzero, and denote its support by
\[
\Gamma:=\{k\in\Z_0^2:\theta_k\neq0\}.
\]
Thus the noise in \eqref{eq:fixed-levy-transport-field} is finite dimensional and smooth in $x\in\T^2$.

Next, the family $\{\sigma_k\}_{k\in\Z_0^2}$ consists of divergence-free vector fields on $\T^2$, defined by
\begin{equation*}
\sigma_k(x):=
\begin{cases}
\displaystyle\frac{k^\perp}{|k|}e_k(x),
& k\in\Z_+^2,\\[2ex]
\displaystyle-\frac{k^\perp}{|k|}e_k(x),
& k\in\Z_-^2,
\end{cases}
\end{equation*}
where $k^\perp=(k_2,-k_1)$ for $k=(k_1,k_2)\in\Z_0^2$. This family is an orthonormal system in $L^2(\T^2;\R^2)$ and satisfies
\begin{equation}\label{eq:noise-vector-field-properties}
\operatorname{div}\sigma_k=0,
\quad
\sigma_k\cdot\nabla\sigma_k=0,
\quad
\sup_{k\in\Gamma}\|\sigma_k\|_{L^\infty}<\infty.
\end{equation}
Indeed, the first two identities follow from $k^\perp\cdot k=0$, since $\nabla e_k$ is parallel to $k$.

We recall an important identity involving the radially symmetric coefficients $\{\theta_k\}_k$ and the vector fields
$\{\sigma_k\}_{k\in\Z_0^2}$:
\begin{equation}\label{eq-important-equality}
\sum_{k\in\Gamma}\theta_k^2
\bigl(\sigma_k\otimes\sigma_k\bigr)(x)
=\frac12 I_2,
\quad x\in\T^2,
\end{equation}
where $I_2$ is the $2\times2$ identity matrix, cf. \cite[Lemma 2.6]{FlandoliLuo2020} for the proof.

Finally, let $\nu$ be a L\'evy measure on $\R$ satisfying
\begin{equation}\label{eq:levy-measure-assumption}
\nu(\{0\})=0,
\quad
0<\int_{|z|\leq1}z^2\,\nu(\d z)<\infty,
\end{equation}
and let $\{N^k\}_{k\in\Z_0^2}$ be independent $(\mathcal F_t)$-Poisson random measures on $(\Omega,\mathcal{F}, (\mathcal{F}_t)_{t \geq 0}, \P)$ with compensator $\nu(\mathrm{d}z)\mathrm{d}s$. We regard the transport noise as a model for small-scale perturbations of the fluid velocity, and thus consider only the compensated small-jump component of each driving process:
\begin{equation}\label{eq:levy-small-jump-processes}
Z_t^k
:=\int_0^t\int_{|z|\leq1}
z\,\widetilde N^k(\d z,\d s),
\end{equation}
where
$\widetilde N^k(\d z,\d s)
:=N^k(\d z,\d s)-\nu(\d z)\,\d s$
is the compensated Poisson random measure. Then $\{Z^k\}_{k\in\Z_0^2}$ is a collection of independent, identically distributed (i.i.d.) one dimensional  pure jump L\'evy processes. In particular,  $\E[Z_t^k]=0$ and $\E\bigl[|Z_t^k|^p\bigr]<\infty$ for every $p>0$ and $t\ge0$.

We end this part by writing the noise in matrix form.
We write $\Gamma=\{k_1,\ldots,k_m\}$, where $m:=\#\Gamma$, and define $\sigma:\T^2\to\R^{2\times m}$ by
\[
\sigma(x):=\bigl(\theta_{k_1}\sigma_{k_1}(x),\ldots,\theta_{k_m}\sigma_{k_m}(x)\bigr).
\]
We use the same ordering for the driving processes and write $Z_t:=(Z_t^{k_1},\ldots,Z_t^{k_m})^{\mathsf T}$. Then
$$
L_\theta(t,x)=\sum_{j=1}^m\theta_{k_j}\sigma_{k_j}(x)Z_t^{k_j}=\sigma(x)Z_t.
$$
The L\'evy measure of $Z$ is therefore supported on the coordinate axes of $\R^m$ and agrees with $\nu$ on each axis since the processes $Z^k$ are independent. In this sense, $L_\theta$ is a cylindrical L\'evy noise.

\subsection{Marcus formulation and solution concepts}
\label{subs-marcus-solution-concepts}

We recall that the Euler equation \eqref{eq: intro-Euler} with initial vorticity $\omega_0$ and the L\'evy noise from Subsection~\ref{subs-equation-notation-levy-noise} reads
\begin{equation}\label{eq:fixed-noise-euler}
\begin{cases}
\displaystyle
\d\omega_t+u_t\cdot\nabla\omega_t\,\d t
+\sum_{k\in\Gamma}\theta_k\sigma_k\cdot\nabla\omega_{t-}
\diamond\d Z_t^k=0,\\[1ex]
\omega|_{t=0}=\omega_0.
\end{cases}
\end{equation}
Here $\Gamma=\operatorname{supp}\theta$, and the velocity $u_t$ is recovered from the vorticity $\omega_t$ by the Biot--Savart law
\[
u_t=K*\omega_t=-\nabla^\perp(-\Delta)^{-1}\omega_t,
\quad
\nabla^\perp=(\partial_2,-\partial_1),
\]
where $K$ is the Biot--Savart kernel on $\T^2$ and $(-\Delta)^{-1}$ denotes the inverse of $-\Delta$ on zero-mean distributions.

Following \cite{HP23}, we understand \eqref{eq:fixed-noise-euler} formally as the following integral equation:
\begin{equation*}
\begin{aligned}
\omega_t
&=\omega_0-\int_0^t u_s\cdot\nabla\omega_s\,\d s
+\sum_{k\in\Gamma}\int_0^t\!\int_{|z|\leq1}
\bigl[
{\rm e}^{-z\theta_k\sigma_k\cdot\nabla}\omega_{s-}
-\omega_{s-}
\bigr]\,\widetilde N^k(\d z,\d s)\\
&\quad+\sum_{k\in\Gamma}\int_0^t\!\int_{|z|\leq1}
\bigl[
{\rm e}^{-z\theta_k\sigma_k\cdot\nabla}\omega_s
-\omega_s+z\theta_k\sigma_k\cdot\nabla\omega_s
\bigr]\,\nu(\d z)\,\d s.
\end{aligned}
\end{equation*}
To give the meaning of the operator ${\rm e}^{-z\theta_k\sigma_k\cdot\nabla}$, we introduce the flow $\{\varphi_t^k\}_{t\in\R}$ generated by
$\sigma_k$:
\begin{equation}\label{eq:fixed-marcus-flow}
\partial_t\varphi_t^k(x)
=\sigma_k\bigl(\varphi_t^k(x)\bigr),
\quad
\varphi_0^k(x)=x\in\T^2,
\quad t\in\R.
\end{equation}
Since $\sigma_k$ is smooth, autonomous, and divergence-free, $\{\varphi_t^k\}_{t\in\R}$ is a group of measure-preserving diffeomorphisms on $\T^2$, with $(\varphi_t^k)^{-1}= \varphi_{-t}^k$. Moreover, owing to the identity $\sigma_k\cdot\nabla\sigma_k=0$ in \eqref{eq:noise-vector-field-properties}, the flow admits the explicit representation
\begin{equation}\label{eq:fixed-marcus-map-explicit}
\varphi_t^k(x)=x+t\sigma_k(x),
\quad t\in\R.
\end{equation}
In particular, we also have
\begin{equation*}\label{eq:fixed-marcus-map-inverse}
\begin{aligned}
\varphi_{z\theta_k}^k(x)
=x+z\theta_k\sigma_k(x),\quad
\bigl(\varphi_{z\theta_k}^k\bigr)^{-1}(x)
=\varphi_{-z\theta_k}^k(x)
=x-z\theta_k\sigma_k(x).
\end{aligned}
\end{equation*}
For $t\in\R$ and $g,f\in L^2(\T^2)$, we write
\begin{equation*}
{\rm e}^{t\sigma_k\cdot\nabla}g
=g\circ\varphi_t^k,
\end{equation*}
and the identity
$\bigl\langle
{\rm e}^{t\sigma_k\cdot\nabla}g,f
\bigr\rangle
=
\bigl\langle
g,{\rm e}^{-t\sigma_k\cdot\nabla}f
\bigr\rangle$
follows from the preservation of Lebesgue measure. In particular,
${\rm e}^{-z\theta_k\sigma_k\cdot\nabla}g
=g\circ\varphi_{-z\theta_k}^k$.

To write the equation in weak form, we next specify how to interpret the nonlinear term. The vorticity in the point-vortex approximation takes values in $\mathcal M(\T^2)$, the space of finite signed Borel measures on $\T^2$, whereas the stationary solutions have spatial white-noise law and take values in $H^{-1-\delta}(\T^2)$ for every $\delta>0$. In both cases, we use the symmetrized kernel associated with a test function $\phi\in C^2(\T^2)$, defined by
\begin{equation}\label{eq:symmetrized-kernel-definition}
H_\phi(x,y):=
\begin{cases}
\displaystyle
\frac12K(x-y)\cdot
\bigl(\nabla\phi(x)-\nabla\phi(y)\bigr),
&x\neq y,\\[1.2ex]
0,&x=y.
\end{cases}
\end{equation}
If $\omega\in\mathcal M(\T^2)$, then $\langle\omega\otimes\omega,H_\phi\rangle$ is the usual pairing of the product measure $\omega\otimes\omega$ with the bounded kernel $H_\phi$.

We denote by $\mu$ the law of spatial white-noise $\omega$ on $\T^2$, namely $\omega$ is a centered Gaussian random variable $\omega: \Omega\to (C^\infty(\T^2))^\ast$ such that
\[
\E\bigl[
\langle\omega,\phi\rangle
\langle\omega,\psi\rangle
\bigr]
=
\langle\phi,\psi\rangle_{L^2(\T^2)},
\quad
\phi,\psi\in C^\infty(\T^2).
\]
It is well known that $\mu$ is supported on $H^{-s}(\T^2)$ for any $s>1$. In this case, we define the pairing $\langle\omega\otimes\omega,H_\phi\rangle$ by using suitable smooth symmetric approximations of $H_\phi$, following \cite[Section~2.4]{FL17}. In particular, for any measurable process $\{\omega_t\}_{t\in[0,T]}$ with $\mathcal L(\omega_t)=\mu$ for every $t\in[0,T]$, the integral $\int_0^t\langle\omega_s\otimes\omega_s,H_\phi\rangle\,\d s$ appearing in the weak formulation below is well defined.

Stationary white-noise solutions in the Brownian setting were studied by Flandoli and Luo \cite{FlandoliLuo2019}. We extend this formulation to the L\'evy-driven equation \eqref{eq:fixed-noise-euler}.

\begin{definition}[Stationary white-noise solution]
\label{def:stationary-white-noise-solution}
We say that an $(\mathcal F_t)$-adapted c\`adl\`ag process $\omega$, with trajectories in $D\bigl([0,T];H^{-1-\delta}(\T^2)\bigr)$, is a stationary white-noise solution to \eqref{eq:fixed-noise-euler} if
\[
\mathcal L(\omega_t)=\mu,
\quad t\in[0,T],
\]
and, for every $\phi\in C^\infty(\T^2)$, the identity
\begin{equation}\label{eq:fixed-noise-weak-formulation}
\begin{aligned}
\langle\omega_t,\phi\rangle
&=\langle\omega_0,\phi\rangle
+\int_0^t
\bigl\langle\omega_s\otimes\omega_s,H_\phi\bigr\rangle\,\d s+\sum_{k\in\Gamma}\int_0^t\!\int_{|z|\leq1}
\bigl\langle
\omega_{s-},
\phi\bigl(\varphi_{z\theta_k}^k\bigr)-\phi
\bigr\rangle\,\widetilde N^k(\d z,\d s)\\
&\quad+\sum_{k\in\Gamma}\int_0^t\!\int_{|z|\leq1}
\bigl\langle
\omega_s,
\phi\bigl(\varphi_{z\theta_k}^k\bigr)
-\phi-z\theta_k\sigma_k\cdot\nabla\phi
\bigr\rangle\,\nu(\d z)\,\d s
\end{aligned}
\end{equation}
holds $\P$-a.s. for all $t\in[0,T]$.
\end{definition}
\subsection{Main results}

\label{subs-main-results}

This subsection consists of three parts: we first introduce the point-vortex approximation and state a theorem on global solvability; then we present an existence result for stationary white-noise solutions of \eqref{eq:fixed-noise-weak-formulation}; finally, we study their convergence under a scaling
limit of the transport noise. Throughout the paper, $N$ denotes the number of vortices, while $n$ indexes the noise coefficients in the scaling limit.

\subsubsection{Global well-posedness of point-vortex system}
\label{subs-point-vortex-white-noise}

In this part, we fix the number $N\geq1$ of point vortices and nonzero vortex intensities $\xi_1, \ldots, \xi_N\in\R\setminus\{0\}$. For the global solvability result below, the intensities and initial positions are deterministic, and the randomness comes only from the driving L\'evy processes. Thus we consider the following point-vortex system with Marcus noises:
\begin{equation}\label{eq:stochastic-point-vortex-system}
\begin{aligned}
\d X_t^{i,N}
&= \sum_{j\neq i}\xi_j
K\bigl(X_t^{i,N}-X_t^{j,N}\bigr)\,\d t+\sum_{k\in\Gamma}\theta_k
\sigma_k\bigl(X_{t-}^{i,N}\bigr)\diamond\d Z_t^k,
\quad i=1,\ldots,N.
\end{aligned}
\end{equation}
We denote the initial configuration by $X_0= (x_1, \ldots, x_N)\in(\T^2)^N$.

To prove global solvability of \eqref{eq:stochastic-point-vortex-system}, we have to exclude collisions between vortices, owing to the singularity of the Biot--Savart kernel. To this end, for $N\geq1$, let
\begin{equation}\label{delta}
\Delta_N
:=\left\{
(x_1,\ldots,x_N)\in(\T^2)^N:
x_i=x_j\text{ for some }i\neq j
\right\}
\end{equation}
be the collision set, and write
$\operatorname{Leb}_N:=\operatorname{Leb}_{\T^2}^{\otimes N}$ for the normalized product Lebesgue measure on $(\T^2)^N$. Now we can state the first main result of our paper.

\begin{theorem}[Almost-everywhere global solvability]
\label{thm:intro-global-solvability}
Fix $N\geq1$ and deterministic nonzero vortex intensities
$\xi_1,\ldots,\xi_N\in\R\setminus\{0\}$. There exists a measurable set
$$
U_N(\xi)\subset(\T^2)^N\setminus\Delta_N,
\quad
\operatorname{Leb}_N\bigl(U_N(\xi)\bigr)=1,
$$
such that, for every $X_0\in U_N(\xi)$, the Marcus point-vortex system
\eqref{eq:stochastic-point-vortex-system}
$\P$-a.s. admits a unique global strong solution. For every $X_0\in U_N(\xi)$,
$$
\P\left(
X_t^{i,N}\neq X_t^{j,N}
\text{ for all }t\geq0\text{ and all }i\neq j
\right)=1.
$$
Moreover, $\P$-a.s., the a.e.\ defined stochastic flow
$X_0\mapsto X_t(X_0)$ preserves $\operatorname{Leb}_N$
for every $t\geq0$.
\end{theorem}

In Section~\ref{sec:ae-global-solvability}, we adapt the regularization argument of \cite{FGP11} to pure-jump transport noise. The models studied in \cite{FGP11,FlandoliLuo2019,FlandoliLuo2020} are driven by continuous noise, whereas in our system each jump moves all vortices simultaneously. In the Marcus formulation, the same explicit measure-preserving map acts on every vortex at a jump. Using this map and the Marcus chain rule, we obtain bounds on the regularized Hamiltonian that are uniform in the regularization parameter.

\subsubsection{Existence of stationary white-noise solutions}
To construct stationary white-noise solutions of \eqref{eq:fixed-noise-euler}, we now apply the global solvability result to random vortex intensities and initial positions, following \cite{FL17}. Let $\{\xi_i\}_{i\geq1}$ be independent standard Gaussian random variables and $\{X_0^i\}_{i\geq1}$ be independent random variables uniformly distributed on $\T^2$. We assume that these random variables are $\mathcal F_0$-measurable, that the two sequences are mutually independent, and that both are independent of the driving L\'evy processes. For each $N\geq1$, we take $X_0^{i,N}=X_0^i$, $i=1,\ldots,N$. We also introduce a CLT scaling in the interacting part of \eqref{eq:stochastic-point-vortex-system}, that is, we consider
\begin{equation}\label{stoch-point-vortex-system-1}
\begin{aligned}
\d X_t^{i,N}
&= \frac1{\sqrt N} \sum_{j\neq i}\xi_j
K\bigl(X_t^{i,N}-X_t^{j,N}\bigr)\,\d t+\sum_{k\in\Gamma}\theta_k
\sigma_k\bigl(X_{t-}^{i,N}\bigr)\diamond\d Z_t^k,
\quad i=1,\ldots,N.
\end{aligned}
\end{equation}

By conditioning on $(\xi_1,\ldots,\xi_N)$ and applying
Theorem \ref{thm:intro-global-solvability} and Fubini's theorem, we obtain a unique global strong solution for these random data, which is $\P$-a.s. free of collisions. We can thus define the empirical vorticity by
\begin{equation}\label{omega_t^N}
\omega_t^N
:=\frac1{\sqrt N}\sum_{i=1}^N\xi_i\delta_{X_t^{i,N}},
\end{equation}
which is an $\mathcal M(\T^2)$-valued process. To derive the equation satisfied by $\omega^N$, we take $\phi\in C^\infty(\T^2)$ and apply the Marcus chain rule to $\phi(X_t^{i,N})$. More precisely, for every $i=1,\ldots,N$, we have $\P$-a.s. for all $t\geq0$,
\begin{equation*}
\begin{aligned}
\phi(X_t^{i,N})
&=\phi(X_0^{i,N})
+\frac1{\sqrt N}\sum_{j\neq i}\xi_j
\int_0^t
K\bigl(X_s^{i,N}-X_s^{j,N}\bigr)
\cdot\nabla\phi\bigl(X_s^{i,N}\bigr)\,\d s\\
&\quad+\sum_{k\in\Gamma}\int_0^t\!\int_{|z|\leq1}
\Bigl[
\phi\Bigl(\varphi_{z\theta_k}^k
\bigl(X_{s-}^{i,N}\bigr)\Bigr)
-\phi\bigl(X_{s-}^{i,N}\bigr)
\Bigr]\,\widetilde N^k(\d z,\d s)\\
&\quad+\sum_{k\in\Gamma}\int_0^t\!\int_{|z|\leq1}
\Bigl[
\phi\Bigl(\varphi_{z\theta_k}^k
\bigl(X_s^{i,N}\bigr)\Bigr)
-\phi\bigl(X_s^{i,N}\bigr)
-z\theta_k\sigma_k\bigl(X_s^{i,N}\bigr)
\cdot\nabla\phi\bigl(X_s^{i,N}\bigr)
\Bigr]\,\nu(\d z)\,\d s.
\end{aligned}
\end{equation*}
Multiplying this identity by $N^{-1/2}\xi_i$ and summing over $i$, we arrive at
\begin{equation}\label{eq:marcus-chain-rule-summed-vortices}
\langle\omega_t^N,\phi\rangle
=\langle\omega_0^N,\phi\rangle
+I_1(t)
+I_2(t)
+I_3(t).
\end{equation}
For the interacting term $I_1(t)$, interchanging $i$ and $j$, using the oddness of the Biot--Savart kernel $K$, and averaging the two expressions, we obtain
\begin{equation*}
\begin{aligned}
I_1(t)
&:=\int_0^t\frac1N\sum_{i\neq j}
\xi_i\xi_jK\bigl(X_s^{i,N}-X_s^{j,N}\bigr)
\cdot\nabla\phi\bigl(X_s^{i,N}\bigr)\,\d s\\
&=\int_0^t\frac1{2N}\sum_{i\neq j}
\xi_i\xi_jK\bigl(X_s^{i,N}-X_s^{j,N}\bigr)
\cdot\bigl(\nabla\phi(X_s^{i,N})-\nabla\phi(X_s^{j,N})\bigr)\,\d s\\
&=\int_0^t
\bigl\langle\omega_s^N\otimes\omega_s^N,H_\phi\bigr\rangle\,\d s,
\end{aligned}
\end{equation*}
where the last equality follows from \eqref{eq:symmetrized-kernel-definition}, \eqref{omega_t^N} and $H_\phi(x,x)=0$.
Similarly, the jump term can be written in terms of the empirical vorticity as
\begin{equation*}
\begin{aligned}
I_2(t)
&:=\sum_{k\in\Gamma}\int_0^t\!\int_{|z|\leq1}
\frac1{\sqrt N}\sum_{i=1}^N\xi_i
\Bigl[
\phi\Bigl(\varphi_{z\theta_k}^k
\bigl(X_{s-}^{i,N}\bigr)\Bigr)
-\phi\bigl(X_{s-}^{i,N}\bigr)
\Bigr]\,\widetilde N^k(\d z,\d s)\\
&=\sum_{k\in\Gamma}\int_0^t\!\int_{|z|\leq1}
\bigl\langle
\omega_{s-}^N,
\phi\bigl(\varphi_{z\theta_k}^k\bigr)-\phi
\bigr\rangle\,\widetilde N^k(\d z,\d s).
\end{aligned}
\end{equation*}
For the compensator term, we likewise have
\begin{equation*}
\begin{aligned}
I_3(t)
&:=\sum_{k\in\Gamma}\int_0^t\!\int_{|z|\leq1}
\frac1{\sqrt N}\sum_{i=1}^N\xi_i
\Bigl[
\phi\Bigl(\varphi_{z\theta_k}^k
\bigl(X_s^{i,N}\bigr)\Bigr)
-\phi\bigl(X_s^{i,N}\bigr)
-z\theta_k\sigma_k\bigl(X_s^{i,N}\bigr)
\cdot\nabla\phi\bigl(X_s^{i,N}\bigr)
\Bigr]\,\nu(\d z)\,\d s\\
&=\sum_{k\in\Gamma}\int_0^t\!\int_{|z|\leq1}
\bigl\langle
\omega_s^N,
\phi\bigl(\varphi_{z\theta_k}^k\bigr)
-\phi-z\theta_k\sigma_k\cdot\nabla\phi
\bigr\rangle\,\nu(\d z)\,\d s.
\end{aligned}
\end{equation*}

Using these identities, \eqref{eq:marcus-chain-rule-summed-vortices} can be written as
\begin{equation}\label{eq:fixed-noise-weak-formulation-vortex}
\begin{aligned}
\langle\omega_t^N,\phi\rangle
&=\langle\omega_0^N,\phi\rangle
+\int_0^t
\bigl\langle\omega_s^N\otimes\omega_s^N,H_\phi\bigr\rangle
\,\d s+\sum_{k\in\Gamma}\int_0^t\!\int_{|z|\leq1}
\bigl\langle
\omega_{s-}^N,
\phi\bigl(\varphi_{z\theta_k}^k\bigr)-\phi
\bigr\rangle\,\widetilde N^k(\d z,\d s)\\
&\quad+\sum_{k\in\Gamma}\int_0^t\!\int_{|z|\leq1}
\bigl\langle
\omega_s^N,
\phi\bigl(\varphi_{z\theta_k}^k\bigr)
-\phi-z\theta_k\sigma_k\cdot\nabla\phi
\bigr\rangle\,\nu(\d z)\,\d s.
\end{aligned}
\end{equation}
Thus the empirical vorticity $\omega^N$ satisfies
\eqref{eq:fixed-noise-weak-formulation}. We shall construct a white-noise solution by passing to the
limit in this weak formulation along a suitable subsequence as $N\to\infty$.

We next record the marginal laws of $\omega^N$. Its initial value is given by
\begin{equation*}
\omega_0^N
:=\frac1{\sqrt N}\sum_{i=1}^N\xi_i\delta_{X_0^i}.
\end{equation*}
Conditioning on the intensities $\xi_1,\ldots,\xi_N$, the initial vortices $(X^1_0, \ldots, X^N_0)$ have the law $\operatorname{Leb}_N$, which is preserved $\P$-a.s. by the stochastic flow generated by
\eqref{stoch-point-vortex-system-1}. Consequently,
the conditional law of $\omega_t^N$ given the intensities
coincides with that of $\omega_0^N$. Averaging over the
intensities, we obtain
\begin{equation*}
\mathcal L(\omega_t^N)=\mathcal L(\omega_0^N),
\quad t\geq0.
\end{equation*}
Moreover, as $N\to\infty$, the initial empirical vorticities converge in law to spatial white noise; see
\cite[Proposition~2.2]{FlandoliLuo2019}.
More precisely, for every $\delta>0$,
\begin{equation}\label{eq:empirical-white-noise-convergence}
\mathcal L(\omega_0^N)\rightharpoonup\mu
\quad\text{on }H^{-1-\delta}(\T^2),
\end{equation}
where $\rightharpoonup$ denotes weak convergence of probability measures. Using these marginal properties and compactness arguments, we obtain the following existence result, which is the second main result of the paper.

\begin{theorem}[Existence of stationary white-noise solutions]
\label{thm:intro-white-noise-existence}
For every $T>0$ and $\delta>0$, the sequence $\{\omega^N\}_{N\geq1}$ has a subsequence converging in distribution in $D\bigl([0,T];H^{-1-\delta}(\T^2)\bigr)$ to a stationary white-noise solution $\omega$ of \eqref{eq:fixed-noise-euler} in the sense of Definition \ref{def:stationary-white-noise-solution}.
\end{theorem}

We prove Theorem \ref{thm:intro-white-noise-existence} in Section \ref{sec:white-noise-existence}. The key step is a uniform estimate for $\omega^N$ in $H^{-1-\delta}$, $\delta>0$. As in \cite{FlandoliLuo2019,FlandoliLuo2020}, the estimates available so far control $\omega^N$ at each fixed time only. However, Aldous' criterion requires that the expectation of time supremum of suitable Sobolev norms to be controlled. We obtain such an estimate by estimating the time supremum of each Fourier coefficient and summing over the modes, cf. Theorem \ref{thm:wn-uniform-H-minus-a}. Aldous' criterion is verified through the $H^{-\beta}$ increments, $\beta>3$, and interpolation with the uniform $H^{-1-\delta}$ estimate. This yields joint tightness of the empirical vorticities and the driving L\'evy processes. Passing to the limit in \eqref{eq:fixed-noise-weak-formulation-vortex} then shows that the limiting process is a stationary white-noise solution to  \eqref{eq: intro-Euler}. 

%We prove Theorem \ref{thm:intro-white-noise-existence} in Section \ref{sec:white-noise-existence}. The key step is to establish a uniform negative Sobolev estimate for $\omega^N$. Together with Aldous' criterion, this estimate yields joint tightness of the empirical vorticities and the driving L\'evy processes. We then pass to the limit in \eqref{eq:fixed-noise-weak-formulation-vortex} to show that the limiting process is a stationary white-noise solution.

\subsubsection{Scaling limit of white-noise solutions}

Our main interest is studying the asymptotic behavior of the stationary white-noise solutions under a scaling limit of the transport noise. To this end, we take a sequence of noise coefficients
$\theta^n=(\theta_k^n)_{k\in\Z_0^2}$, $n\geq1$, satisfying
\begin{assumption}
\label{ass:scaling-theta}
\begin{enumerate}
\item[\textup{(1)}]
For every $n\geq1$, the support
$\Gamma_n:=\{k\in\Z_0^2:\theta_k^n\neq0\}$
is finite;
\item[\textup{(2)}]
$\theta_k^n=\theta_j^n$ whenever $|k|=|j|$;
\item[\textup{(3)}]
$\|\theta^n\|_{\ell^2}=1$ for every $n\geq1$;
\item[\textup{(4)}]
$\|\theta^n\|_{\ell^\infty}\to0$ as $n\to\infty$.
\end{enumerate}
\end{assumption}

Conditions \textup{(3)}--\textup{(4)} imply that
\[
1
=\sum_{k\in\Gamma_n}|\theta_k^n|^2
\leq\#\Gamma_n\,\|\theta^n\|_{\ell^\infty}^2,
\]
and therefore $\#\Gamma_n\to\infty$. Here is an example of such sequences: for $a\in(0,1)$ and $n\geq1$, let
$\tilde\theta_k^n
:=\frac{1}{|k|^a}\mathbf{1}_{\{1\leq|k|\leq n\}}$ and denote $
\theta_k^n
:=\frac{\tilde\theta_k^n}{\|\tilde\theta^n\|_{\ell^2}}$ for $ k\in\Z_0^2.$ Then the family of coefficients
$\{\theta^n\}_{n\geq1}\subset\ell^2(\Z_0^2)$
satisfies the above conditions.

In addition, radial symmetry gives an isotropic covariance structure; see \eqref{eq-important-equality}. The effective viscosity in the limiting equation
is given by
\begin{equation}\label{eq:effective-viscosity}
\kappa:=\frac14\int_{|z|\leq1}z^2\,\nu(\d z)>0.
\end{equation}

Given such a coefficient sequence $\theta^n$, we consider
\eqref{eq:fixed-noise-euler} with $\theta$ replaced by $\theta^n$. Thanks to Theorem \ref{thm:intro-white-noise-existence}, for each $n\geq1$, this equation admits a stationary white-noise solution $\omega^n$. We remark that these solutions are possibly defined on different
probability spaces, and the convergence below concerns their laws on the path space.

Now we can state the third main result of the paper.

\begin{theorem}[Scaling limit]
\label{thm:intro-scaling-limit}
Let $\{\theta^n\}_{n\geq1}$ satisfy Assumption \ref{ass:scaling-theta}, and let $\omega^n$ be the corresponding stationary white-noise solutions.
For every $T>0$ and $\delta>0$, the laws of $\{\omega^n\}_{n\geq1}$ are tight in $D\bigl([0,T];H^{-1-\delta}(\T^2)\bigr)$, and the entire sequence of processes converges in distribution in this space to the unique stationary white-noise solution $\omega$ of the stochastic 2D Navier--Stokes equation in vorticity form
\begin{equation}\label{eq:intro-limit-equation}
\begin{cases}
\displaystyle
\d\omega_t+u_t\cdot\nabla\omega_t\,\d t
=
\kappa\Delta\omega_t\,\d t
-\sqrt{2\kappa}\,\nabla^\perp\cdot\d W_t,
\\[1ex]
\mathcal L(\omega_0)=\mu.
\end{cases}
\end{equation}
Here $\kappa$ is given by \eqref{eq:effective-viscosity}, $W$ is a divergence-free cylindrical Wiener process in $L^2(\mathbb T^2, \mathbb R^2)$, and the nonlinear term is understood in the sense specified in Subsection \ref{subs-marcus-solution-concepts}.
In particular, the limiting process satisfies
\begin{equation}\label{eq:intro-limit-stationarity}
\mathcal L(\omega_t)=\mu,
\quad t\in[0,T].
\end{equation}
\end{theorem}
We conclude this part by comparing Theorem~\ref{thm:intro-scaling-limit} with the scaling limit for $L^2$ vorticity in \cite{LT25}.
\begin{remark}
In the $L^2$-vorticity setting of \cite{LT25}, the Marcus--It\^o correction yields the viscous term $\kappa\Delta\omega$, while the martingale term vanishes in the limit, so the limiting Navier--Stokes equation is deterministic. For stationary white-noise vorticity, the same scaling of the pure-jump transport noise gives the same viscous term, but the martingales also contribute to the limit. Indeed, we show in Section~\ref{sec:scaling-limit} that the compensated Poisson martingales corresponding to smooth test functions $\phi$ and $\psi$ converge jointly in law to Brownian martingales with quadratic covariation $2\kappa t\langle\nabla\phi,\nabla\psi\rangle_{L^2}$. This covariation identifies the additive Gaussian forcing in \eqref{eq:intro-limit-equation}, so its intensity $\sqrt{2\kappa}$ and the viscosity $\kappa$ are both determined by the second moment of the L\'evy measure.
\end{remark}

In the remainder parts of the paper, we first collect some preliminary results in Section~\ref{sec:preliminaries} and then prove global solvability of the point-vortex system for almost every initial configuration in Section~\ref{sec:ae-global-solvability}. Using this result, we construct stationary white-noise solutions in Section~\ref{sec:white-noise-existence} and establish their scaling limit in Section~\ref{sec:scaling-limit}. Appendix~\ref{app:martingale-FCLT} verifies the conditions of the martingale functional central limit theorem used in the proof of the scaling limit.

\section{Preliminaries}
\label{sec:preliminaries}

We first recall estimates for the Biot--Savart kernel and the Marcus flow and then derive moment bounds for spatial white noise and the empirical vorticity of the point-vortex system.
Finally, we recall some basic facts about the Skorokhod space \(D([0,T];S)\), including the characterization of convergence and compact subsets, as well as the Aldous tightness criterion.

\subsection{The Biot--Savart kernel}
\label{The Biot--Savart kernel}

We first recall some properties of the Biot--Savart kernel. Let \(G\) be the zero-mean Green function of the Laplacian on \(\T^2\), characterized by
\begin{equation*}
\Delta G=\delta_0-1,
\quad
\int_{\T^2}G(x)\,\d x=0.
\end{equation*}
The Biot--Savart kernel is
$K:=\nabla^\perp G.$
The function \(G\) is smooth away from the origin and has a logarithmic singularity at \(0\). More precisely, there exists a constant \(C>0\) such that, for \(x\neq0\),
\begin{equation}
\label{eq:G_log_bound}
\frac{1}{2\pi}\log|x|-C
\leq
G(x)
\leq
\frac{1}{2\pi}\log|x|+C
\end{equation}
and
\begin{equation}
\label{eq:G_derivative_bounds}
|\nabla G(x)|\leq C|x|^{-1},
\quad
|D^2 G(x)|\leq C|x|^{-2},
\quad
x\neq0.
\end{equation}
Thanks to these bounds, we have
\begin{equation}
\label{eq:green-kernel-local-bounds}
|K(x)|\leq C|x|^{-1},
\quad
|\nabla K(x)|\leq C|x|^{-2},
\quad
x\neq0.
\end{equation}
In addition, the kernel \(K\) is odd.

We now use \eqref{eq:green-kernel-local-bounds} to derive an estimate for the symmetrized kernel \(H_\phi\) defined in \eqref{eq:symmetrized-kernel-definition}. Indeed, for \(\phi\in C^2(\T^2)\) and \(x\neq y\), the mean-value theorem gives
\[
|\nabla\phi(x)-\nabla\phi(y)|
\leq
\|D^2\phi\|_{L^\infty(\T^2)}|x-y|.
\]
Combining this estimate with \eqref{eq:green-kernel-local-bounds} and the definition of \(H_\phi\), we obtain
\[
\begin{aligned}
|H_\phi(x,y)|
&\leq
\frac12 |K(x-y)|
\,|\nabla\phi(x)-\nabla\phi(y)|
\leq
C\|D^2\phi\|_{L^\infty(\T^2)}.
\end{aligned}
\]
Since \(H_\phi(x,x)=0\) by definition, taking the supremum over \(x,y\in\T^2\) gives
\begin{equation}
\label{eq:ae-Hphi-Linfty}
\|H_\phi\|_{L^\infty(\T^2\times\T^2)}
\leq
C\|D^2\phi\|_{L^\infty(\T^2)}.
\end{equation}
In particular, for the real Fourier basis functions \(\{e_l\}_{l\in\Z_0^2}\), we deduce from the standard derivative estimate $\|D^2e_l\|_{L^\infty(\T^2)} \leq C\langle l\rangle^2$ that
\begin{equation}
\label{eq:wn-Heell-Linfty}
\|H_{e_l}\|_{L^\infty(\T^2\times\T^2)}
\leq C\langle l\rangle^2.
\end{equation}
We shall use this estimate to control the nonlinear drift.

\subsection{Estimates for Marcus flow}

We present some basic estimates for the Marcus flow $\varphi_t^k$ defined in \eqref{eq:fixed-marcus-flow}, which are mainly taken from \cite[Section 2.1]{LT25}. By \eqref{eq:fixed-marcus-map-explicit}, we have
$\varphi_{rz\theta_k}^k(x)=x+rz\theta_k\sigma_k(x)$.
Moreover, the definition of $\sigma_k$ gives
$\|\nabla\sigma_k\|_{L^\infty(\T^2)}\le C|k|$,
where $C$ is a constant. We first prove the following distance comparison.

\begin{lemma}
\label{lem:ae-Marcus-flow-properties}
Set
\[
L_\varphi:=C\sup_{k\in\Gamma}|\theta_k|\,|k|.
\]
Then, for every $k\in\Gamma$, $r\in[0,1]$, $|z|\leq1$, and $x,y\in\T^2$,
\begin{equation}
\label{eq:ae-flow-distance-comparison}
\frac{1}{1+L_\varphi}|x-y|
\leq |\varphi_{rz\theta_k}^k(x)-\varphi_{rz\theta_k}^k(y)|
\leq (1+L_\varphi)|x-y|.
\end{equation}
\end{lemma}

\begin{proof}
By the Lipschitz continuity of $\sigma_k$, we have
\[
\begin{aligned}
|\varphi_{rz\theta_k}^k(x)-\varphi_{rz\theta_k}^k(y)|
&\leq |x-y|+|rz\theta_k|\,|\sigma_k(x)-\sigma_k(y)|\\
&\leq \bigl(1+C|\theta_k|\,|k|\bigr)|x-y|\\
&\leq (1+L_\varphi)|x-y|.
\end{aligned}
\]
By the group property,
$(\varphi_{rz\theta_k}^k)^{-1}=\varphi_{-rz\theta_k}^k$.
Applying the same upper bound to the inverse flow, with $\varphi_{rz\theta_k}^k(x)$ and $\varphi_{rz\theta_k}^k(y)$ in place of $x$ and $y$, we obtain
\[
|x-y|
=\Big|\varphi_{-rz\theta_k}^k\bigl(\varphi_{rz\theta_k}^k(x)\bigr)
-\varphi_{-rz\theta_k}^k\bigl(\varphi_{rz\theta_k}^k(y)\bigr)\Big|
\leq (1+L_\varphi)
|\varphi_{rz\theta_k}^k(x)-\varphi_{rz\theta_k}^k(y)|.
\]
This proves the lower bound.
\end{proof}

We next recall two elementary Taylor estimates. Let \(F\in C^2(\T^2)\), \(v\in\T^2\), and
\(\Delta v\in\R^2\).
By the fundamental theorem of calculus and Taylor's formula with integral remainder, we have
\begin{align}
|F(v+\Delta v)-F(v)|
&\leq |\Delta v|\sup_{r\in[0,1]}
|\nabla F(v+r\Delta v)|,
\label{eq:ae-affine-first-order}\\
|F(v+\Delta v)-F(v)-\nabla F(v)\cdot\Delta v|
&\leq \frac12|\Delta v|^2\sup_{r\in[0,1]}
\|D^2F(v+r\Delta v)\|.
\label{eq:ae-affine-second-order}
\end{align}

The above Taylor estimates yield the following bounds for test functions along the Marcus flow.
\begin{lemma}
\label{lem:ae-one-point-composition-estimates}
Let \(\phi\in C^2(\T^2)\). Then, for every \(k\in\Gamma\) and every \(|z|\leq1\),
\begin{align}
\|\phi\bigl(\varphi_{z\theta_k}^k\bigr)-\phi\|_{L^\infty(\T^2)}
&\leq \sqrt{2} |z\theta_k|\,
\|\nabla\phi\|_{L^\infty(\T^2)},
\label{eq:ae-one-point-first-order}\\
\left\|\phi\bigl(\varphi_{z\theta_k}^k\bigr)-\phi
-z\theta_k\sigma_k\cdot\nabla\phi\right\|_{L^\infty(\T^2)}
&\leq |z|^2|\theta_k|^2
\|D^2\phi\|_{L^\infty(\T^2)}.
\label{eq:ae-one-point-second-order}
\end{align}
\end{lemma}

\begin{proof}
Since
$\varphi_{rz\theta_k}^k(x)=v+r\Delta v$
with \(v=x\) and \(\Delta v=z\theta_k\sigma_k(x)\), we can apply \eqref{eq:ae-affine-first-order} and \eqref{eq:ae-affine-second-order} along the path
\(r\mapsto\varphi_{rz\theta_k}^k(x)\).
In particular, \eqref{eq:ae-affine-first-order} gives
\[
|\phi\bigl(\varphi_{z\theta_k}^k(x)\bigr)-\phi(x)|
\leq
|z\theta_k|\,|\sigma_k(x)|
\sup_{r\in[0,1]}
|\nabla\phi(\varphi_{rz\theta_k}^k(x))|
\leq
\sqrt{2}|z\theta_k|\,
\|\nabla\phi\|_{L^\infty(\T^2)},
\]
taking the supremum over \(x\in\T^2\) proves \eqref{eq:ae-one-point-first-order}. In the same way, we have, by \eqref{eq:ae-affine-second-order}, 
\[
\begin{aligned}
\left|\phi\bigl(\varphi_{z\theta_k}^k(x)\bigr) -\phi(x) -z\theta_k\sigma_k(x)\cdot\nabla\phi(x)\right| &\leq \frac12 |z|^2|\theta_k|^2 |\sigma_k(x)|^2 \sup_{r\in[0,1]} \|D^2\phi(\varphi_{rz\theta_k}^k(x))\| \\
&\leq  |z|^2|\theta_k|^2  \|D^2\phi\|_{L^\infty(\T^2)}.
\end{aligned}
\]
This proves \eqref{eq:ae-one-point-second-order}.
\end{proof}

The following lemma estimates the change from $F(x-y)$ to
$F\bigl(\varphi_{z\theta_k}^k(x)-\varphi_{z\theta_k}^k(y)\bigr)$
using the Taylor estimates above.

\begin{lemma}
\label{lem:ae-general-composition-estimates}
Let \(F\in C^2(\T^2)\). Then, for every \(k\in\Gamma\), \(|z|\leq1\), and \(x,y\in\T^2\),
\begin{equation}\label{eq:ae-general-first-order-composition}
\big|F\bigl(\varphi_{z\theta_k}^k(x)-\varphi_{z\theta_k}^k(y)\bigr) - F(x-y)\big| \leq |z\theta_k|\,|\sigma_k(x)-\sigma_k(y)| \sup_{r\in[0,1]} \big|\nabla F\bigl(\varphi_{rz\theta_k}^k(x)-\varphi_{rz\theta_k}^k(y)\bigr)\big|,
\end{equation}
and
\begin{equation}\label{eq:ae-general-second-order-composition}
\begin{aligned}
&\bigl|F\bigl(\varphi_{z\theta_k}^k(x)-\varphi_{z\theta_k}^k(y)\bigr) - F(x-y) -z\theta_k\nabla F(x-y)\cdot\bigl(\sigma_k(x)-\sigma_k(y)\bigr)\bigr|\\
&\leq \frac12 |z|^2|\theta_k|^2 |\sigma_k(x)-\sigma_k(y)|^2 \sup_{r\in[0,1]} \big\|D^2F\bigl(\varphi_{rz\theta_k}^k(x)-\varphi_{rz\theta_k}^k(y)\bigr)\big\|.
\end{aligned}
\end{equation}
\end{lemma}

\begin{proof}
Apply \eqref{eq:ae-affine-first-order} and \eqref{eq:ae-affine-second-order} with \(v=x-y\) and
\(\Delta v=z\theta_k\bigl(\sigma_k(x)-\sigma_k(y)\bigr)\).
This proves \eqref{eq:ae-general-first-order-composition} and \eqref{eq:ae-general-second-order-composition}, respectively.
\end{proof}

We next take $\phi=e_l$ and sum over $k\in\Gamma$ to obtain the following estimates.

\begin{lemma}
\label{lem:wn-Fourier-test-estimates}
For every \(q\geq2\), there exists a constant \(C>0\) such that, for every \(l\in\Z_0^2\),
\begin{align}
\label{eq:wn-Fourier-flow-q-sum}
\sum_{k\in\Gamma}\int_{|z|\leq1}
\|e_l\bigl(\varphi_{z\theta_k}^k\bigr)-e_l\|_{L^\infty(\T^2)}^q
\,\nu(\d z)
&\leq C\langle l\rangle^2,
\\
\label{eq:wn-Fourier-remainder-sum}
\sum_{k\in\Gamma}\int_{|z|\leq1}
\big\|
e_l\bigl(\varphi_{z\theta_k}^k\bigr)-e_l
-z\theta_k\sigma_k\cdot\nabla e_l
\big\|_{L^\infty(\T^2)}
\,\nu(\d z)
&\leq C\langle l\rangle^2.
\end{align}
The constant \(C\) depends only on \(q\) and \(\kappa\).
\end{lemma}

\begin{proof}
By Lemma \ref{lem:ae-one-point-composition-estimates} with \(\phi=e_l\), and using
\(\|\nabla e_l\|_{L^\infty(\T^2)}\leq C\langle l\rangle\),
we have
\[
\|e_l\bigl(\varphi_{z\theta_k}^k\bigr)-e_l\|_{L^\infty(\T^2)}^2
\leq C\langle l\rangle^2|z|^2|\theta_k|^2.
\]
Moreover, since
\[
\|e_l\bigl(\varphi_{z\theta_k}^k\bigr)-e_l\|_{L^\infty(\T^2)}
\leq 2\|e_l\|_{L^\infty(\T^2)}
\leq 2\sqrt{2},
\]
for every \(q\geq2\), we have
\[
\begin{aligned}
\|e_l\bigl(\varphi_{z\theta_k}^k\bigr)-e_l\|_{L^\infty(\T^2)}^q
\leq (2\sqrt{2})^{q-2}
\|e_l\bigl(\varphi_{z\theta_k}^k\bigr)-e_l\|_{L^\infty(\T^2)}^2
\leq C_q\langle l\rangle^2|z|^2|\theta_k|^2.
\end{aligned}
\]
Summing over \(k\in\Gamma\) and integrating in \(z\), we obtain
\[
\begin{aligned}
\sum_{k\in\Gamma}\int_{|z|\leq1}
\|e_l\bigl(\varphi_{z\theta_k}^k\bigr)-e_l\|_{L^\infty(\T^2)}^q
\,\nu(\d z)&\leq C_q\langle l\rangle^2
\bigg(
\sum_{k\in\Gamma}|\theta_k|^2
\bigg)
\bigg(
\int_{|z|\leq1}z^2\,\nu(\d z)
\bigg)\leq C\langle l\rangle^2,
\end{aligned}
\]
where we used \(\|\theta\|_{\ell^2}=1\) and \eqref{eq:effective-viscosity}. This proves \eqref{eq:wn-Fourier-flow-q-sum}.

Next we  consider the second-order remainder. Since
\(\|D^2e_l\|_{L^\infty(\T^2)}\leq C\langle l\rangle^2\),
\eqref{eq:ae-one-point-second-order} in Lemma \ref{lem:ae-one-point-composition-estimates} yields
\begin{equation*}
\big\|
e_l\bigl(\varphi_{z\theta_k}^k\bigr)-e_l
-z\theta_k\sigma_k\cdot\nabla e_l
\big\|_{L^\infty(\T^2)}
\leq C\langle l\rangle^2|z|^2|\theta_k|^2.
\end{equation*}
Summing over \(k\in\Gamma\) and integrating in \(z\), we obtain
\[
\begin{aligned}
&\sum_{k\in\Gamma}\int_{|z|\leq1}
\left\|
e_l\bigl(\varphi_{z\theta_k}^k\bigr)-e_l
-z\theta_k\sigma_k\cdot\nabla e_l
\right\|_{L^\infty(\T^2)}
\,\nu(\d z)\\
&\quad\leq C\langle l\rangle^2
\bigg(
\sum_{k\in\Gamma}|\theta_k|^2
\bigg)
\bigg(
\int_{|z|\leq1}z^2\,\nu(\d z)
\bigg)\\
&\quad\leq C\langle l\rangle^2,
\end{aligned}
\]
which proves \eqref{eq:wn-Fourier-remainder-sum}.
\end{proof}
We finally recall two Sobolev inequalities. The first is an interpolation inequality.
\begin{lemma}\label{neicha}
Let $s,t\in\mathbb R$ and $\delta\in(0,1)$. For every $f\in H^s(\mathbb T^d)\cap H^t(\mathbb T^d)$,
\[
\|f\|_{H^{\delta s+(1-\delta)t}(\mathbb T^d)}\le\|f\|_{H^s(\mathbb T^d)}^\delta\|f\|_{H^t(\mathbb T^d)}^{1-\delta}.
\]
\end{lemma}
The following product estimate is the periodic analogue of \cite[Corollary~2.55, p.~90]{fourier}. Here the space $H^{s_1+s_2-d/2}(\mathbb T^d)$ for the product $fg$ is not restricted to functions with zero mean.
\begin{lemma}\label{fenkai}
Let $s_1,s_2<d/2$ with $s_1+s_2>0$. For every $f\in H^{s_1}(\mathbb T^d)$ and $g\in H^{s_2}(\mathbb T^d)$, the product $fg$ belongs to $H^{s_1+s_2-d/2}(\mathbb T^d)$ and satisfies
\[
\|fg\|_{H^{s_1+s_2-d/2}(\mathbb T^d)}\le C\|f\|_{H^{s_1}(\mathbb T^d)}\|g\|_{H^{s_2}(\mathbb T^d)},
\]
where $C$ depends only on $d,s_1$ and $s_2$.
\end{lemma}
\subsection{Gaussian moment estimates}

In this part we  give  estimates for spatial white noise $\omega$ and the empirical vorticity $\omega_t^N$ defined in \eqref{omega_t^N}. We first recall the estimates for spatial white noise, which follow from the Gaussian chaos structure; see \cite[Corollary~6(iii)]{FL17}.
\begin{lemma}
\label{lem:white-noise-pairing-moments}
Let \(\omega\) be a white noise on \(\T^2\) and let \(p\geq1\). Then, for every \(f\in L^2(\T^2)\),
\begin{equation}
\label{eq:white-noise-linear-moment}
\Bigl(
\E
\bigl|
\langle\omega,f\rangle
\bigr|^{2p}
\Bigr)^{1/p}
\leq
C_p
\|f\|_{L^2(\T^2)}^2.
\end{equation}
Moreover, for every symmetric \(F\in L^2(\T^2\times\T^2)\),
\begin{equation}
\label{eq:white-noise-quadratic-moment}
\Bigl(
\E
\bigl|
\langle\omega\otimes\omega,F\rangle
\bigr|^{2p}
\Bigr)^{1/p}
\leq
C_p
\|F\|_{L^2(\T^2\times\T^2)}^2.
\end{equation}
Here \(\langle\omega\otimes\omega,F\rangle\) denotes the canonical second Wiener chaos associated with \(F\).
\end{lemma}

\begin{proof}
Since $\langle\omega,f\rangle$ is a centered Gaussian random variable with variance $\|f\|_{L^2(\T^2)}^2$, we have
\[
\begin{aligned}
\Bigl(\E|\langle\omega,f\rangle|^{2p}\Bigr)^{1/p}
=\bigl((2p-1)!!\bigr)^{1/p}\|f\|_{L^2(\T^2)}^2\leq C_p\|f\|_{L^2(\T^2)}^2.
\end{aligned}
\]
This proves \eqref{eq:white-noise-linear-moment}.

The pairing $\langle\omega\otimes\omega,F\rangle$ is a second Wiener chaos. The standard moment estimate for second Wiener integrals and the identity
$\E|\langle\omega\otimes\omega,F\rangle|^2
=2\|F\|_{L^2(\T^2\times\T^2)}^2$ imply that
\[
\begin{aligned}
\Bigl(\E|\langle\omega\otimes\omega,F\rangle|^{2p}\Bigr)^{1/p}
&\leq C_p\E|\langle\omega\otimes\omega,F\rangle|^2=2C_p\|F\|_{L^2(\T^2\times\T^2)}^2.
\end{aligned}
\]
This proves \eqref{eq:white-noise-quadratic-moment}.
\end{proof}

We now estimate the moments of $\langle\omega_t^N,f\rangle$ and $\langle\omega_t^N\otimes\omega_t^N,F\rangle$ involving empirical vorticity. By the measure-preserving property in Theorem \ref{thm:intro-global-solvability}, it suffices to estimate these moments at time $0$, when the vortex positions and intensities are independent; see \cite[Lemma~2.4]{FlandoliLuo2019}.

Recall from \eqref{omega_t^N} that
\[
\omega_t^N=\frac{1}{\sqrt N}\sum_{i=1}^N\xi_i\delta_{X_t^{i,N}}.
\]
For a symmetric measurable function \(F:\T^2\times\T^2\to\R\), we use the  pairing
\begin{equation}
\label{eq:empirical-off-diagonal-pairing}
\langle\omega_t^N\otimes\omega_t^N,F\rangle
:=
\frac{1}{N}\sum_{i\neq j}\xi_i\xi_jF(X_t^{i,N},X_t^{j,N}).
\end{equation}
Thus only the off-diagonal values of \(F\) enter \eqref{eq:empirical-off-diagonal-pairing}. With this convention, the following lemma gives uniform moment bounds for the empirical vorticity $\omega_t^N$.

\begin{lemma}
\label{lem:wn-empirical-Lq-moments}
For every $q\geq2$, the following estimates hold uniformly in $N\geq1$.
\begin{enumerate}
\item For every \(f\in L^q(\T^2)\),
\begin{equation}
\label{eq:wn-linear-Lq-moment}
\left\|\langle\omega_t^N,f\rangle\right\|_{L^q(\Omega)}
\leq C_q\|f\|_{L^q(\T^2)}.
\end{equation}

\item For every symmetric \(F\in L^q(\T^2\times\T^2)\),
\begin{equation}
\label{eq:wn-quadratic-Lq-moment}
\left\|\langle\omega_t^N\otimes\omega_t^N,F\rangle\right\|_{L^q(\Omega)}
\leq C_q\|F\|_{L^q(\T^2\times\T^2)}.
\end{equation}
\end{enumerate}
The constant \(C_q\) depends only on \(q\) and is independent of \(N\) and \(t\).
\end{lemma}

\begin{proof}
Write
$$
\mathbf X_0^N=(X_0^1,\ldots,X_0^N),\quad \xi=(\xi_1,\ldots,\xi_N),
$$
and, for \(\mathbf x=(x_1,\ldots,x_N)\in(\T^2)^N \setminus \Delta_N \), denote by
$$
\mathbf X_t^N(\mathbf x;\xi,Z)
=
\bigl(X_t^{1,N}(\mathbf x;\xi,Z),\ldots,X_t^{N,N}(\mathbf x;\xi,Z)\bigr)
$$
the solution at time $t$ of \eqref{stoch-point-vortex-system-1} starting from $\mathbf x$, where $\xi=(\xi_1,\ldots,\xi_N)$ denotes the vortex intensities and $Z$ denotes the family of driving L\'evy processes. Since \(\xi_i\sim\mathcal N(0,1)\), one has $\P$-a.s. \(\xi_i \neq0\) for every \(i=1,\ldots,N\). Thanks to Theorem \ref{thm:intro-global-solvability}, for every deterministic \(t\in[0,T]\), we have
\begin{equation}
\label{eq:wn-flow-measure-preserving}
\bigl(\mathbf X_t^N(\,\cdot\,;\xi,Z)\bigr)_{\#}\operatorname{Leb}_N
=
\operatorname{Leb}_N
\end{equation}
for almost every realization of \((\xi,Z)\). Let \(\E_X\) denote expectation with respect to the initial positions, and let \(\E_{\xi,Z}\) denote expectation with respect to \((\xi,Z)\).

\medskip
\textbf{Step 1: the linear estimate.}
Recalling that \(\mathbf X_0^N\) is uniformly distributed on \((\T^2)^N\) and is independent of \((\xi,Z)\), we obtain from \eqref{eq:wn-flow-measure-preserving} that
\[
\begin{aligned}
\E\left|\langle\omega_t^N,f\rangle\right|^q
&=
\E_{\xi,Z}\int_{(\T^2)^N}
\bigg|
\frac{1}{\sqrt N}\sum_{i=1}^N\xi_i f\bigl(X_t^{i,N}(\mathbf x;\xi,Z)\bigr)
\bigg|^q\,\d\mathbf x
\\
&=
\E_{\xi,Z}\int_{(\T^2)^N}
\bigg|
\frac{1}{\sqrt N}\sum_{i=1}^N\xi_i f(x_i)
\bigg|^q\,\d\mathbf x
\\
&=
\E\left|\langle\omega_0^N,f\rangle\right|^q.
\end{aligned}
\]
We therefore only need to estimate the pairing at time \(0\). Indeed, conditional on \(\mathbf X_0^N\),
\[
\langle\omega_0^N,f\rangle
=
\frac{1}{\sqrt N}\sum_{i=1}^N\xi_i f(X_0^i)
\]
is a centered Gaussian random variable with variance
$\frac{1}{N}\sum_{i=1}^N|f(X_0^i)|^2.$
By the Gaussian moment formula and Jensen's inequality, we obtain 
\[
\begin{aligned}
\E\left|\langle\omega_0^N,f\rangle\right|^q
&=
\E_X\E_{\xi}\left|\langle\omega_0^N,f\rangle\right|^q
=
C_q\E_X\bigg(\frac{1}{N}\sum_{i=1}^N|f(X_0^i)|^2\bigg)^{q/2}
\\
&\leq
C_q\frac{1}{N}\sum_{i=1}^N\E_X|f(X_0^i)|^q
=
C_q\|f\|_{L^q(\T^2)}^q,
\end{aligned}
\]
where the last equality follows from the uniform distribution of each \(X_0^i\). Taking the \(q\)-th root gives \eqref{eq:wn-linear-Lq-moment}.

\textbf{Step 2: the quadratic estimate.}
For $N=1$, the pairing in \eqref{eq:empirical-off-diagonal-pairing} is zero, so the estimate is immediate. Let $N\geq2$. By \eqref{eq:wn-flow-measure-preserving} and \eqref{eq:empirical-off-diagonal-pairing}, the same change of variables as in Step~1 gives
\[
\begin{aligned}
\E\left|\langle\omega_t^N\otimes\omega_t^N,F\rangle\right|^q
&=
\E_{\xi,Z}\int_{(\T^2)^N}
\bigg|
\frac{1}{N}\sum_{i\neq j}\xi_i\xi_jF\bigl(X_t^{i,N}(\mathbf x;\xi,Z),X_t^{j,N}(\mathbf x;\xi,Z)\bigr)
\bigg|^q\,\d\mathbf x
\\
&=
\E_{\xi,Z}\int_{(\T^2)^N}
\bigg|
\frac{1}{N}\sum_{i\neq j}\xi_i\xi_jF(x_i,x_j)
\bigg|^q\,\d\mathbf x
\\
&=
\E\left|\langle\omega_0^N\otimes\omega_0^N,F\rangle\right|^q.
\end{aligned}
\]
It therefore suffices to estimate the $q$-th moment of 
\[
Y_0^{N,F}
:=
\langle\omega_0^N\otimes\omega_0^N,F\rangle
=
\frac1N\sum_{i\neq j}\xi_i\xi_jF(X_0^i,X_0^j).
\]
Conditional on $\mathbf X_0^N$, the random variable $Y_0^{N,F}$ belongs to the second Gaussian chaos. Wick's formula and the symmetry of $F$ give
\[
\E_{\xi}|Y_0^{N,F}|^2
=\frac{2}{N^2}\sum_{i\neq j}|F(X_0^i,X_0^j)|^2;
\]
see \cite[Lemma~5 and Corollary~6]{FL17} for the corresponding Wick calculation for white noise. Gaussian hypercontractivity then yields
\begin{equation}\label{eq:wn-quadratic-conditional-hypercontractivity}
\begin{aligned}
\bigl(\E_{\xi}|Y_0^{N,F}|^q\bigr)^{1/q}
\leq(q-1)\bigl(\E_{\xi}|Y_0^{N,F}|^2\bigr)^{1/2}
=\sqrt2(q-1)
\biggl(\frac1{N^2}\sum_{i\neq j}
|F(X_0^i,X_0^j)|^2\biggr)^{1/2}.
\end{aligned}
\end{equation}

To average this bound over the initial positions, we use $q/2\geq1$ and Jensen's inequality to obtain
$$
\begin{aligned}
\bigg(\frac1{N^2}\sum_{i\neq j}
|F(X_0^i,X_0^j)|^2\bigg)^{q/2}
&\leq
\bigg(\frac1{N(N-1)}\sum_{i\neq j}
|F(X_0^i,X_0^j)|^2\bigg)^{q/2}\\
&\leq
\frac1{N(N-1)}\sum_{i\neq j}|F(X_0^i,X_0^j)|^q.
\end{aligned}
$$
By raising both sides of \eqref{eq:wn-quadratic-conditional-hypercontractivity} to the $q$-th power and averaging over the initial positions, we obtain
\[
\begin{aligned}
\E|Y_0^{N,F}|^q
&= \E_X\E_{\xi}|Y_0^{N,F}|^q
\leq \bigl(\sqrt2(q-1)\bigr)^q \frac1{N(N-1)}
\sum_{i\neq j}\E_X|F(X_0^i,X_0^j)|^q\\
&= \bigl(\sqrt2(q-1)\bigr)^q \|F\|_{L^q(\T^2\times\T^2)}^q,
\end{aligned}
\]
where the last equality follows from the independence and uniform distribution of $X_0^i$ and $X_0^j$ for $i\neq j$. In view of the reduction to time $0$, taking the $q$-th root of this bound gives \eqref{eq:wn-quadratic-Lq-moment}.
\end{proof}

We finish this part by collecting the second-moment identities from the preceding proof for later use.
\begin{remark}
\label{rem:wn-empirical-moments}
Taking \(q=2\) in the preceding calculations gives
\begin{equation}
\label{eq:wn-linear-second-moment}
\E\left|\langle\omega_t^N,f\rangle\right|^2
=
\E\left|\langle\omega_0^N,f\rangle\right|^2
=
\|f\|_{L^2(\T^2)}^2,
\quad
f\in L^2(\T^2),
\end{equation}
and for every symmetric \(F\in L^2(\T^2\times\T^2)\),
\begin{equation}
\label{eq:wn-quadratic-second-moment}
\begin{aligned}
\E\left|\langle\omega_t^N\otimes\omega_t^N,F\rangle\right|^2
&=
\E\left|\langle\omega_0^N\otimes\omega_0^N,F\rangle\right|^2
=
\frac{2(N-1)}{N}\|F\|_{L^2(\T^2\times\T^2)}^2
\leq
2\|F\|_{L^2(\T^2\times\T^2)}^2.
\end{aligned}
\end{equation}
\end{remark}

\subsection{Skorokhod spaces $D([0,T];S)$}
\label{space D}
Let $(S,\rho)$ be a Polish space, and let $D([0,T];S)$ denote the space of $S$-valued c\`adl\`ag paths on $[0,T]$. Let $\Lambda$ be the collection of strictly increasing continuous bijections $\lambda:[0,T]\to[0,T]$. For $x,y\in D([0,T];S)$, define
\[
d_{J_1}(x,y)
:=
\inf_{\lambda\in\Lambda}
\Big[
\sup_{t\in[0,T]}|\lambda(t)-t|
\vee
\sup_{t\in[0,T]}
\rho\bigl(x(\lambda(t)),y(t)\bigr)
\Big].
\]
The topology induced by $d_{J_1}$ is called the Skorokhod $J_1$ topology. Throughout the paper, $D([0,T];S)$ is equipped with this topology. We recall the following characterization of convergence and its consequences; see \cite[Chapter~3]{D-space}.

\begin{proposition}\label{conD}
Let $x_n,x\in D([0,T];S)$. Then $x_n\to x$ in $D([0,T];S)$ if and only if there exist strictly increasing continuous bijections $\lambda_n:[0,T]\to[0,T]$ such that
\[
\sup_{t\in[0,T]}|\lambda_n(t)-t|\to0,
\quad
\sup_{t\in[0,T]}
\rho\bigl(x_n(\lambda_n(t)),x(t)\bigr)\to0.
\]
In this case, $x_n(t)\to x(t)$ at every continuity point $t$ of $x$. Moreover,
$x_n(0)\to x(0)$ and $
x_n(T)\to x(T)$
even when $x$ is discontinuous at $T$.
\end{proposition}

The following lemma is recalled from \cite[Lemma~2.9]{LT25} and will be used to match the jumps of the driving processes when passing to the limit in stochastic integrals.

\begin{lemma}\label{lem-jump-matching}
Suppose that, as $n\to \infty$,
\[
(x_n,z_n)\to(x,z)\quad\text{in }D([0,T];S\times\mathbb R)
\]
with the joint $J_1$ topology, and choose common time changes $\lambda_n$ as in Proposition \ref{conD}. Fix $\delta>0$ such that $|\Delta z(s)|\ne\delta$ for every $s\in(0,T]$, where $\Delta z(s)=z(s)-z(s-)$. Denote by $\tau_1<\cdots<\tau_{J^\delta}$ and $\tau_1^n<\cdots<\tau_{J_n^\delta}^n$ the jump times in $(0,T]$ of $z$ and $z_n$, respectively, whose absolute jump sizes are greater than $\delta$. Then, for all sufficiently large $n$,
\begin{equation}\label{jump-matching-threshold}
|\Delta z_n(\lambda_n(s))|>\delta\Longleftrightarrow|\Delta z(s)|>\delta,\quad s\in(0,T],
\end{equation}
and consequently
\begin{equation}\label{jump-matching-times}
J_n^\delta=J^\delta,\quad \tau_j^n=\lambda_n(\tau_j),\quad j=1,\ldots,J^\delta.
\end{equation}
Moreover, for every $j=1,\ldots,J^\delta$, $\tau_j^n\to\tau_j$ and
\begin{equation}\label{jump-matching-values}
\Delta z_n(\tau_j^n)\to\Delta z(\tau_j),\quad \rho\bigl(x_n(\tau_j^n-),x(\tau_j-)\bigr)\to0.
\end{equation}
\end{lemma}

\begin{proof}
We apply Proposition~\ref{conD} to $S\times\mathbb R$ and, after inverting the common time changes $\lambda_n$ if necessary, obtain
$\sup_{t\in[0,T]}|\lambda_n(t)-t|\to0$ and
\[
\sup_{t\in[0,T]}\rho\bigl(x_n(\lambda_n(t)),x(t)\bigr)\to0,\quad \sup_{t\in[0,T]}|z_n(\lambda_n(t))-z(t)|\to0.
\]
Since $\lambda_n$ is continuous and strictly increasing, $\lambda_n(r)\uparrow\lambda_n(s)$ as $r\uparrow s$ for every $s\in(0,T]$. We therefore have
\[
|z_n(\lambda_n(s)-)-z(s-)|
=\lim_{r\uparrow s}|z_n(\lambda_n(r))-z(r)|
\le\sup_{u\in[0,T]}|z_n(\lambda_n(u))-z(u)|.
\]
The same bound holds for $|z_n(\lambda_n(s))-z(s)|$, so the triangle inequality gives
\begin{equation}\label{jump-matching-error}
\sup_{0<s\le T}|\Delta z_n(\lambda_n(s))-\Delta z(s)|\le2\sup_{u\in[0,T]}|z_n(\lambda_n(u))-z(u)|\to0.
\end{equation}

We first claim that, for all sufficiently large $n$,
\begin{equation}\label{jump-matching-size-gap}
\bigl||\Delta z_n(\lambda_n(s))|-|\Delta z(s)|\bigr|<\bigl||\Delta z(s)|-\delta\bigr|,\quad s\in(0,T].
\end{equation}
To prove \eqref{jump-matching-size-gap}, we first observe that
\[
\inf_{0<s\le T}\bigl||\Delta z(s)|-\delta\bigr|>0.
\]
Indeed, if this infimum were zero, the assumption $|\Delta z(s)|\ne\delta$ would imply the existence of infinitely many distinct jumps whose absolute sizes converge to $\delta>0$. This contradicts the fact that a c\`adl\`ag path on $[0,T]$ has only finitely many jumps whose absolute sizes exceed any prescribed positive constant. By the reverse triangle inequality and \eqref{jump-matching-error},
\[
\sup_{0<s\le T}\bigl||\Delta z_n(\lambda_n(s))|-|\Delta z(s)|\bigr|\le\sup_{0<s\le T}|\Delta z_n(\lambda_n(s))-\Delta z(s)|\to0.
\]
Consequently, for all sufficiently large $n$,
\[
\sup_{0<s\le T}\bigl||\Delta z_n(\lambda_n(s))|-|\Delta z(s)|\bigr|<\inf_{0<s\le T}\bigl||\Delta z(s)|-\delta\bigr|.
\]
In particular, \eqref{jump-matching-size-gap} holds for every $s\in(0,T]$.

If $|\Delta z(s)|>\delta$, \eqref{jump-matching-size-gap} gives
\[
|\Delta z_n(\lambda_n(s))|>|\Delta z(s)|-\bigl(|\Delta z(s)|-\delta\bigr)=\delta.
\]
If $|\Delta z(s)|<\delta$, \eqref{jump-matching-size-gap} gives
\[
|\Delta z_n(\lambda_n(s))|<|\Delta z(s)|+\bigl(\delta-|\Delta z(s)|\bigr)=\delta.
\]
Since $|\Delta z(s)|\ne\delta$ for every $s\in(0,T]$, these two cases prove \eqref{jump-matching-threshold}. As $\lambda_n$ is a strictly increasing bijection, the jump times of $z_n$ with absolute jump sizes greater than $\delta$ are exactly $\lambda_n(\tau_1),\ldots,\lambda_n(\tau_{J^\delta})$, in increasing order. This proves \eqref{jump-matching-times}, including the case $J^\delta=0$.

It follows that $|\tau_j^n-\tau_j|\le\sup_{t\in[0,T]}|\lambda_n(t)-t|\to0$, and \eqref{jump-matching-error} gives the convergence of the corresponding jump sizes. Finally, applying the same left-limit argument to $x_n$ and using \eqref{jump-matching-times}, we obtain
\[
\rho\bigl(x_n(\tau_j^n-),x(\tau_j-)\bigr)\le\sup_{u\in[0,T]}\rho\bigl(x_n(\lambda_n(u)),x(u)\bigr)\to0,
\]
which completes the proof.
\end{proof}

We also record the boundedness and time-integrability consequences of Skorokhod convergence.

\begin{proposition}\label{Skorokhod-interpolation}
Let $E$ be a separable Banach space. If $x_n\to x$ in $D([0,T];E)$, then
\[
\sup_n\sup_{t\in[0,T]}\|x_n(t)\|_E<\infty,
\quad
x_n\to x\text{ in }L^p([0,T];E),
\quad 1\le p<\infty.
\]
\end{proposition}

\begin{proof}
By Proposition \ref{conD}, there are time changes $\lambda_n$ such that $\sup_{t\le T}\|x_n(t)-x(\lambda_n(t))\|_E\to0$. Since $x$ is bounded on $[0,T]$, this gives the uniform bound on $x_n$. We also have $x_n(t)\to x(t)$ at every continuity point of $x$, hence for almost every $t\in[0,T]$. The $L^p$ convergence now follows from the dominated convergence theorem.
\end{proof}

We now return to the general Polish space $(S,\rho)$ and recall a compactness criterion for $D([0,T];S)$.

\begin{definition}
For $f\in D([0,T];S)$ and $\delta>0$, define
\[
\omega_{[0,T],S}(f,\delta)
:=
\inf_{\Pi_\delta}\max_i
\sup_{t_i\le t<s<t_{i+1}}\rho(f(t),f(s)),
\]
where $\Pi_\delta$ is the collection of partitions $0=t_0<t_1<\cdots<t_m=T$ such that $t_{i+1}-t_i\ge\delta$ for every $i=0,\ldots,m-1$.
\end{definition}

The following characterization is recalled from \cite[Lemma~7.2]{Mo}.

\begin{lemma}\label{compact1}
A set $\mathcal K\subset D([0,T];S)$ has compact closure if and only if the following conditions hold:
\begin{enumerate}
\item[\textup{(1)}] There exists a dense set $I\subset[0,T]$
containing $0$ and $T$ such that, for every $t\in I$, the set $\{f(t):f\in\mathcal K\}$ has compact closure in $S$.
\item[\textup{(2)}]
$\displaystyle
\lim_{\delta\to0}
\sup_{f\in\mathcal K}
\omega_{[0,T],S}(f,\delta)=0$.
\end{enumerate}
\end{lemma}

To control this modulus for stochastic processes, we use Aldous' condition, introduced in \cite{Aldous}. Let $\mathcal T_T$ denote the collection of stopping times bounded by $T$.

\begin{definition}[Aldous' condition]
\label{def:aldous-condition}
A sequence of $S$-valued c\`adl\`ag adapted processes $\{X_n\}_{n\ge1}$ satisfies Aldous' condition if, for every
$\varepsilon>0$,
\begin{equation}\label{eq:aldous-condition}
\lim_{\delta\to0}
\sup_{n\ge1}
\sup_{\tau\in\mathcal T_T}
\sup_{0\le h\le\delta}
\P\Bigl(
\rho\bigl(X_n((\tau+h)\wedge T),X_n(\tau)\bigr)
\ge\varepsilon
\Bigr)=0.
\end{equation}
\end{definition}

The following sufficient condition is adapted from \cite[Lemma~9]{NS}.

\begin{lemma}[Moment criterion for Aldous' condition]
\label{adlous condition1}
\label{lem:aldous-moment-condition}
Let $\{X_n\}_{n\ge1}$ be a sequence of $S$-valued c\`adl\`ag adapted processes. Assume that there exist $\alpha,\gamma,C>0$ such that, for every $n\ge1$, every $\tau\in\mathcal T_T$ and every $h\in[0,1]$,
\begin{equation*}
\E\Bigl[
\rho\bigl(X_n((\tau+h)\wedge T),X_n(\tau)\bigr)^\alpha
\Bigr]
\le C h^\gamma.
\end{equation*}
Then $\{X_n\}_{n\ge1}$ satisfies Aldous' condition.
\end{lemma}

Combining Aldous' condition with compact containment gives the following tightness criterion; see \cite{D-space,NS}.

\begin{proposition}[Aldous tightness criterion]
\label{prop:aldous-tightness}
Let $\{X_n\}_{n\ge1}$ be a sequence of $S$-valued c\`adl\`ag adapted processes. Their laws are tight on $D([0,T];S)$ with the $J_1$ topology if the following conditions hold:
\begin{enumerate}
\item For every $\varepsilon>0$, there exists a compact set
$K_\varepsilon\subset S$ such that
\begin{equation*}
\inf_{n\ge1}\P\bigl(
X_n(t)\in K_\varepsilon
\text{ for all }t\in[0,T]
\bigr)
\ge1-\varepsilon.
\end{equation*}
\item The sequence $\{X_n\}_{n\ge1}$ satisfies
Aldous' condition \eqref{eq:aldous-condition}.
\end{enumerate}
\end{proposition}

\section{Global solvability of the point-vortex system}
\label{sec:ae-global-solvability}
In this section, we prove Theorem \ref{thm:intro-global-solvability} by adapting the argument of \cite[Sections~3.2--3.5]{FGP11} to the Marcus setting.

We consider the following system of \(N\geq2\) interacting point vortices:
\begin{equation*}
\d X_t^{i,N}
= \sum_{j\neq i}\xi_j
K\bigl(X_t^{i,N}-X_t^{j,N}\bigr)\,\d t
+\sum_{k\in\Gamma}\theta_k
\sigma_k\bigl(X_{t-}^{i,N}\bigr)\diamond\d Z_t^k,
\quad i=1,\ldots,N,
\end{equation*}
where \(X_t^N=(X_t^{1,N},\ldots,X_t^{N,N})\) denotes the vortex configuration at time \(t\). Let \(\Delta_N\) be the collision set defined in \eqref{delta}, and define
\begin{equation}
\label{eq:ae-distance-to-collision-set}
d(X,\Delta_N):=\min_{1\leq i<j\leq N}|x_i-x_j|,
\quad X=(x_1,\ldots,x_N)\in(\T^2)^N.
\end{equation}

\subsection{Regularization and the measure-preserving flow}
\label{subsec:ae-regularization-flow}
Our regularization of the Biot--Savart kernel is similar to that in \cite[Section~3.2]{FGP11}. By \eqref{eq:G_log_bound} and \eqref{eq:G_derivative_bounds}, for each \(\delta\in(0,1/2)\) we can choose an even function \(G_\delta\in C^\infty(\T^2)\) such that
\begin{equation}
\label{eq:ae-Gdelta-agreement}
G_\delta(x)=G(x),\quad |x|\geq\delta,
\end{equation}
and with constant \(C_G>0\) independent of \(\delta\),
\begin{equation}
\label{eq:ae-Gdelta-log-bounds}
\frac{1}{2\pi}\log\frac1{|x|\vee\delta}-C_G
\leq-G_\delta(x)
\leq C_G\biggl(1+\log\frac1{|x|\vee\delta}\biggr).
\end{equation}
The derivatives  satisfy
\begin{equation}
\label{eq:ae-Gdelta-derivative-bounds}
|\nabla G_\delta(x)|\leq\frac{C_G}{|x|\vee\delta},
\quad \|D^2G_\delta(x)\|\leq\frac{C_G}{(|x|\vee\delta)^2}.
\end{equation}
So the regularized Biot--Savart kernel \(K_\delta:=\nabla^\perp G_\delta\) is smooth, odd and divergence free, and satisfies
\begin{equation*}
\label{eq:ae-K-G-orthogonality}
K_\delta(x)\cdot\nabla G_\delta(x)=0.
\end{equation*}
Moreover, \eqref{eq:ae-Gdelta-derivative-bounds} gives
\[
|K_\delta(x)|\leq\frac{C_G}{|x|\vee\delta}.
\]
Combining this bound with \eqref{eq:ae-Gdelta-derivative-bounds}, we obtain
\begin{equation}
\label{eq:ae-Kdelta-Gdelta-product-bound}
\bigl|K_\delta(x)\cdot\nabla G_\delta(y)\bigr|
\leq\frac{C_G}
{\bigl(|x|\vee\delta\bigr)\bigl(|y|\vee\delta\bigr)}.
\end{equation}

We now consider the regularized system:
\begin{equation}
\label{eq:ae-regularized-point-vortex-system}
\d X_t^{i,\delta}= \sum_{j\neq i}\xi_j
K_\delta\bigl(X_t^{i,\delta}-X_t^{j,\delta}\bigr)\,\d t
+\sum_{k\in\Gamma}\theta_k
\sigma_k\bigl(X_{t-}^{i,\delta}\bigr)\diamond\d Z_t^k,
\end{equation}
where \(X^{i,\delta}\) denotes the position of the \(i\)-th vortex and
\(X^\delta=(X^{1,\delta},\ldots,X^{N,\delta})\).
By \eqref{eq:fixed-marcus-map-explicit}, the Marcus correction vanishes, so the system can be written in It\^o form as
\begin{equation*}
\begin{aligned}
\d X_t^{i,\delta}
&= \sum_{j\neq i}\xi_j
K_\delta\bigl(X_t^{i,\delta}-X_t^{j,\delta}\bigr)\,\d t+\sum_{k\in\Gamma}\int_{|z|\leq1}
z\theta_k\sigma_k\bigl(X_{t-}^{i,\delta}\bigr)
\,\widetilde N^k(\d z,\d t).
\end{aligned}
\end{equation*}
For fixed $\delta$, the drift and noise vector fields have smooth periodic extensions with bounded derivatives. By \cite[Theorem~6.2.3, p.~367]{Levyprocess}, \eqref{eq:ae-regularized-point-vortex-system} has a unique global strong solution. Moreover, \cite[Theorem~6.10.10, p.~424]{Levyprocess} implies that it generates a stochastic flow of diffeomorphisms on $(\T^2)^N$. We write \(X_t^\delta(\omega;X_0)\) for the solution starting from \(X_0\), omitting \(\omega\) when convenient.

We next show that the flow preserves product Lebesgue measure. Since \(K_\delta\) and \(\sigma_k\) are divergence free, for every \(i=1,\ldots,N\) and \(k\in\Gamma\),
\[
\operatorname{div}_{x_i}\biggl(
\sum_{j\neq i} \xi_j K_\delta(x_i-x_j)\biggr)=0,
\quad
\operatorname{div}_{x_i}\bigl(\theta_k\sigma_k(x_i)\bigr)=0.
\]
By the Marcus chain rule, the Jacobian determinant of the flow satisfies
\[
\det D_{X_0}X_t^\delta(\omega;X_0)=1,
\quad t\geq0.
\]
Consequently, the flow preserves product Lebesgue measure in the sense that, $\P$-a.s.,
\begin{equation}
\label{eq:ae-measure-preserving-flow}
\bigl(X_t^\delta(\omega;\,\cdot\,)\bigr)_{\#}
\operatorname{Leb}_N
=\operatorname{Leb}_N,\quad t\geq0.
\end{equation}
Moreover, whenever $Z^k$ has a jump of size $z$, all vortex positions are updated by the same measure-preserving map $\varphi_{z\theta_k}^k$, which does not depend on the regularization parameter $\delta$.

\subsection{Uniform Hamiltonian estimates}
\label{subsec:ae-logarithmic-Lyapunov}

As in \cite[Section~3.4]{FGP11}, for \(X=(x_1,\ldots,x_N)\), define
\begin{equation*}
g_\delta(X):=-\sum_{i\neq j}G_\delta(x_i-x_j).
\end{equation*}
For \(i\neq j\), applying the L\'evy--It\^o formula to \(G_\delta(X_t^{i,\delta}-X_t^{j,\delta})\) and noting that $K_\delta(x)\cdot\nabla G_\delta(x)=0 $, we obtain
\begin{equation}
\label{eq:ae-pairwise-Gdelta-decomposition}
G_\delta\bigl(X_t^{i,\delta}-X_t^{j,\delta}\bigr)
=G_\delta(x_i-x_j)
+I_1^{ij}(t)+I_2^{ij}(t)+M^{ij}(t)+C^{ij}(t),
\end{equation}
where  the nonlinear terms are
\begin{equation*}
\begin{aligned}
I_1^{ij}(t)&:= \int_0^t
\sum_{l\neq i,j}\xi_l
K_\delta\bigl(X_s^{i,\delta}-X_s^{l,\delta}\bigr)
\cdot\nabla G_\delta
\bigl(X_s^{i,\delta}-X_s^{j,\delta}\bigr)\,\d s,\\
I_2^{ij}(t)&:=- \int_0^t
\sum_{l\neq i,j}\xi_l
K_\delta\bigl(X_s^{j,\delta}-X_s^{l,\delta}\bigr)
\cdot\nabla G_\delta
\bigl(X_s^{i,\delta}-X_s^{j,\delta}\bigr)\,\d s.
\end{aligned}
\end{equation*}
The martingale and compensator terms are defined by
\begin{equation*}
\begin{aligned}
M^{ij}(t)&:=\sum_{k\in\Gamma}\int_0^t\int_{|z|\leq1}
\Delta_{k,\delta}^{ij}\bigl(X_{s-}^\delta,z\bigr)\,
\widetilde N^k(\d z,\d s),\\
C^{ij}(t)&:=\sum_{k\in\Gamma}\int_0^t\int_{|z|\leq1}
R_{k,\delta}^{ij}\bigl(X_s^\delta,z\bigr)\,\nu(\d z)\,\d s,
\end{aligned}
\end{equation*}
where we denote
\begin{equation*}
\begin{aligned}
\Delta_{k,\delta}^{ij}(X,z)
&:=G_\delta\bigl(
\varphi_{z\theta_k}^k(x_i)-\varphi_{z\theta_k}^k(x_j)
\bigr)-G_\delta(x_i-x_j),\\
R_{k,\delta}^{ij}(X,z)&:=\Delta_{k,\delta}^{ij}(X,z)
-z\theta_k\nabla G_\delta(x_i-x_j)
\cdot\bigl(\sigma_k(x_i)-\sigma_k(x_j)\bigr).
\end{aligned}
\end{equation*}
Summing \eqref{eq:ae-pairwise-Gdelta-decomposition} over \(1\le i\neq j \le N\), we obtain
\begin{equation}
\label{eq:ae-gdelta-decomposition}
g_\delta\bigl(X_t^\delta\bigr)
=g_\delta(X_0)-\sum_{i\neq j}
\bigl(I_1^{ij}(t)+I_2^{ij}(t)+M^{ij}(t)+C^{ij}(t)\bigr).
\end{equation}

The following estimate for $g_\delta$ will be used to rule out collisions between vortices.
\begin{proposition}[Uniform energy estimate]
\label{prop:ae-uniform-energy}
For every $T>0$, there exists $C_T>0$, independent of $\delta$, such that
\begin{equation}
\label{eq:ae-integrated-energy}
\E\int_{(\T^2)^N}\sup_{0\leq t\leq T}
g_\delta\bigl(X_t^\delta(X_0)\bigr)\,\d X_0\leq C_T.
\end{equation}
\end{proposition}

\begin{proof}
We first estimate the interaction terms. For \(X\notin\Delta_N\), set
\begin{equation*}
h(X):=C_{N,\xi}\sum_{i\neq j}\sum_{l\neq i,j}
\frac1{|x_i-x_l|\,|x_i-x_j|},
\end{equation*}
where $C_{N,\xi}$ is chosen to be sufficiently large. On $\Delta_N$, set $h=+\infty$. For distinct \(i,j,l\),  Fubini's theorem gives
\[
\int_{(\T^2)^N}\frac{\d X}{|x_i-x_l|\,|x_i-x_j|}
=\biggl(\int_{\T^2}\frac{\d u}{|u|}\biggr)^2<\infty.
\]
Hence \(h\in L^1((\T^2)^N)\).

Since $\nabla G_\delta$ is odd, we have $I_2^{ij}(t)=I_1^{ji}(t)$. Therefore, by \eqref{eq:ae-Kdelta-Gdelta-product-bound},
\[
\begin{aligned}
\sum_{i\neq j}\sup_{0\leq t\leq T}
\bigl(|I_1^{ij}(t)|+|I_2^{ij}(t)|\bigr)
&\leq 2C_G \int_0^T
\sum_{i\neq j}\sum_{l\neq i,j}
\frac{|\xi_l|}
{\bigl(|X_s^{i,\delta}-X_s^{l,\delta}|\vee\delta\bigr)
 \bigl(|X_s^{i,\delta}-X_s^{j,\delta}|\vee\delta\bigr)}
\,\d s\\
&\leq \int_0^T h\bigl(X_s^\delta\bigr)\,\d s.
\end{aligned}
\]

We next estimate the jump increments and remainders. Writing $r_{ij}:=|x_i-x_j|$, we deduce from \eqref{eq:ae-flow-distance-comparison} that
\[
\bigl|\varphi_{rz\theta_k}^k(x_i)
-\varphi_{rz\theta_k}^k(x_j)\bigr|
\vee\delta\geq\frac{r_{ij}\vee\delta}{1+L_\varphi},
\quad r\in[0,1].
\]
Applying Lemma \ref{lem:ae-general-composition-estimates} with $F=G_\delta$, together with \eqref{eq:ae-Gdelta-derivative-bounds} and the bound $|\sigma_k(x_i)-\sigma_k(x_j)|\leq C\,|k|\,r_{ij}$, yields
\begin{align}
\label{eq:ae-jump-increment-bound}
\bigl|\Delta_{k,\delta}^{ij}(X,z)\bigr|
&\leq C\,|z|\,|\theta_k|\,|k|\,
\frac{r_{ij}}{r_{ij}\vee\delta}
\leq C\,|z|\,|\theta_k|\,|k|,\\
\label{eq:ae-jump-remainder-bound}
\bigl|R_{k,\delta}^{ij}(X,z)\bigr|
&\leq C z^2\theta_k^2|k|^2
\frac{r_{ij}^2}{(r_{ij}\vee\delta)^2}
\leq C z^2\theta_k^2|k|^2.
\end{align}
Here the factors $r_{ij}$ and $r_{ij}^2$ compensate for the singular bounds on $\nabla G_\delta$ and $D^2G_\delta$, respectively. These estimates also hold when $r_{ij}=0$, since both $\Delta_{k,\delta}^{ij}$ and $R_{k,\delta}^{ij}$ then vanish.

Doob's inequality and the compensated-Poisson isometry give
\[
\begin{aligned}
\E\sup_{0\leq t\leq T}|M^{ij}(t)|
&\leq2\bigl(\E|M^{ij}(T)|^2\bigr)^{1/2}\\
&=2\biggl(\sum_{k\in\Gamma}\E\int_0^T\int_{|z|\leq1}
|\Delta_{k,\delta}^{ij}(X_{s-}^\delta,z)|^2
\,\nu(\d z)\,\d s\biggr)^{1/2}\\
&\leq C\biggl(T\sum_{k\in\Gamma}\theta_k^2|k|^2
\int_{|z|\leq1}z^2\,\nu(\d z)\biggr)^{1/2},
\end{aligned}
\]
where the equality uses orthogonality between different noise modes, and the last step uses \eqref{eq:ae-jump-increment-bound}. Similarly, \eqref{eq:ae-jump-remainder-bound} gives
\begin{equation*}
\E\sup_{0\leq t\leq T}|C^{ij}(t)|
\leq CT\sum_{k\in\Gamma}\theta_k^2|k|^2
\int_{|z|\leq1}z^2\,\nu(\d z).
\end{equation*}
Since $\theta$ has finite support and $\nu$ satisfies \eqref{eq:levy-measure-assumption}, both bounds are finite and independent of $X_0$ and $\delta$.

Combining the preceding estimates with \eqref{eq:ae-gdelta-decomposition}, we obtain
\begin{equation}
\label{eq:ae-energy-control}
\E\sup_{0\leq t\leq T}g_\delta\bigl(X_t^\delta(X_0)\bigr)
\leq g_\delta(X_0)
+\E\int_0^T h\bigl(X_s^\delta(X_0)\bigr)\,\d s+C_T.
\end{equation}
We now integrate both sides of \eqref{eq:ae-energy-control} with respect to product Lebesgue measure over the initial positions $X_0\in(\T^2)^N$. By \eqref{eq:ae-measure-preserving-flow} and Tonelli's theorem,
\begin{equation}
\label{eq:ae-integrated-h-bound}
\E\int_{(\T^2)^N}\int_0^T
h\bigl(X_s^\delta(X_0)\bigr)\,\d s\,\d X_0
=T\int_{(\T^2)^N}h(Y)\,\d Y<\infty.
\end{equation}
Moreover, \eqref{eq:ae-Gdelta-log-bounds} gives the following bound, independent of $\delta$:
\begin{equation}
\label{eq:ae-initial-energy-bound}
\int_{(\T^2)^N}g_\delta(X_0)\,\d X_0
=N(N-1)\int_{\T^2}-G_\delta(u)\,\d u
\leq C\int_{\T^2}\biggl(1+\log\frac1{|u|}\biggr)\,\d u<\infty.
\end{equation}
Integrating \eqref{eq:ae-energy-control} over $(\T^2)^N$ and using \eqref{eq:ae-integrated-h-bound} and \eqref{eq:ae-initial-energy-bound}, we obtain \eqref{eq:ae-integrated-energy}.
\end{proof}
\subsection{Almost-everywhere global strong existence}
\label{subsec:ae-global-existence}

The estimate in Proposition \ref{prop:ae-uniform-energy} yields the following bound on the probability that the solution \(X_t^\delta(X_0)\) of \eqref{eq:ae-regularized-point-vortex-system} approaches \(\Delta_N\); cf. \cite[Corollary~6]{FGP11}.

\begin{proposition}[Collision estimate]
\label{prop:ae-collision-estimate}
For every \(T>0\), there exists \(C_T>0\), independent of \(\delta\), such that, for \(r,\delta\in(0,e^{-1})\),
\begin{equation}
\label{eq:ae-collision-estimate}
(\operatorname{Leb}_N\otimes\P)
\biggl(\inf_{0\leq t\leq T}
d\bigl(X_t^\delta(X_0),\Delta_N\bigr)\leq r\biggr)
\leq\frac{C_T}{|\log(r\vee\delta)|},
\end{equation}
where $d\bigl(X,\Delta_N\bigr)$ is defined in \eqref{eq:ae-distance-to-collision-set}.
\end{proposition}

\begin{proof}
By \eqref{eq:ae-Gdelta-log-bounds}, there exist \(C_N,c_0>0\), independent of \(\delta\), such that
\begin{equation}
\label{eq:ae-gdelta-collision-lower-bound}
g_\delta(X)+C_N
\geq c_0\log\frac1{d(X,\Delta_N)\vee\delta}.
\end{equation}
Since the distance process \(t\mapsto d(X_t^\delta(X_0),\Delta_N)\) is c\`adl\`ag, its infimum over \([0,T]\) equals the infimum over
\(([0,T)\cap\mathbb Q)\cup\{T\}\).
Hence the event in \eqref{eq:ae-collision-estimate} is measurable.

Set
\[
A_{r,\delta}:=\Bigl\{(X_0,\omega):
\inf_{0\leq t\leq T}
d\bigl(X_t^\delta(\omega;X_0),\Delta_N\bigr)\leq r\Bigr\}.
\]
On \(A_{r,\delta}\), for every \(\varepsilon>0\) there is a time \(t_\varepsilon\in[0,T]\) with
\(d(X_{t_\varepsilon}^\delta,\Delta_N)\leq r+\varepsilon\).
Applying \eqref{eq:ae-gdelta-collision-lower-bound} and letting \(\varepsilon\to0\), we obtain
\[
\sup_{0\leq t\leq T}\bigl(g_\delta(X_t^\delta)+C_N\bigr)
\geq c_0\log\frac1{r\vee\delta}
\quad\text{on }A_{r,\delta}.
\]
Markov's inequality and Proposition \ref{prop:ae-uniform-energy} now give
\[
(\operatorname{Leb}_N\otimes\P)(A_{r,\delta})
\leq\frac{\E\int_{(\T^2)^N}\sup_{0\leq t\leq T}
\bigl(g_\delta(X_t^\delta(X_0))+C_N\bigr)\,\d X_0}
{c_0\log\bigl(1/(r\vee\delta)\bigr)}
\leq\frac{C_T}{|\log(r\vee\delta)|},
\]
where we used \(\operatorname{Leb}_N((\T^2)^N)=1\). This proves \eqref{eq:ae-collision-estimate}.
\end{proof}

We can now remove the regularization by localization, as in \cite[Theorem~8]{FGP11}.

\begin{proof}[Proof of Theorem \ref{thm:intro-global-solvability}]
\medskip
\textbf{Step 1.}
Let $\delta_m:=2^{-m-1}$, $m\geq1$, and let $X^{\delta_m}$ solve \eqref{eq:ae-regularized-point-vortex-system} with $\delta= \delta_m$ and the same noises $\{Z^k\}_{k\in\Gamma}$. For $X_0\in(\T^2)^N$, define
\begin{equation}\label{eq:ae-localization-times}
\tau_m(\omega;X_0):=\inf\bigl\{t\geq0:d\bigl(X_t^{\delta_m}(\omega;X_0),\Delta_N\bigr)<\delta_m\bigr\},
\end{equation}
with $\inf\varnothing=\infty$. 
We first note that $\tau_m$ is a stopping time for each fixed $X_0$, since $X^{\delta_m}$ is adapted and right-continuous. From the joint measurability of $X^{\delta_m}$, we also obtain that the map $(\omega,X_0)\mapsto\tau_m(\omega;X_0)$ is measurable, and we write simply $\tau_m$ when its arguments are clear from the context.

To compare the regularizations for $l\geq m$, we use \eqref{eq:ae-Gdelta-agreement}, which gives
\[
K_{\delta_l}(x)=K_{\delta_m}(x)=K(x),\quad |x|\geq\delta_m.
\]
Since all pairwise distances along $X^{\delta_m}$ are at least $\delta_m$ before $\tau_m$, we may replace $K_{\delta_m}$ by $K_{\delta_l}$ in the drift for $t\le \tau_m$.
Since the noise coefficients $\theta_k\sigma_k$ and the jump maps $\varphi_{z\theta_k}^k$ are also independent of $\delta$, the stopped process $X^{\delta_m}_{\cdot\wedge\tau_m}$ satisfies \eqref{eq:ae-regularized-point-vortex-system} with kernel $K_{\delta_l}$ and all integrals stopped at $\tau_m$.
 By pathwise uniqueness, for every $X_0\notin\Delta_N$, $\P$-a.s.,
\begin{equation}\label{eq:ae-stopped-consistency}
X_{t\wedge\tau_m}^{\delta_l}(X_0)=X_{t\wedge\tau_m}^{\delta_m}(X_0),\quad t\geq0,\quad l\geq m.
\end{equation}
In particular, if $0<\tau_m<\infty$ and $\Delta Z_{\tau_m}^k=z\neq0$, equality at $\tau_m$ follows from
\[
X_{\tau_m}^{i,\delta_l}=\varphi_{z\theta_k}^k\bigl(X_{\tau_m-}^{i,\delta_l}\bigr)=\varphi_{z\theta_k}^k\bigl(X_{\tau_m-}^{i,\delta_m}\bigr)=X_{\tau_m}^{i,\delta_m},\quad i=1,\ldots,N.
\]
Moreover, \eqref{eq:ae-flow-distance-comparison} implies that, if $\tau_m$ is a jump time of one of the driving processes, then $X_{\tau_m}^{i,\delta_m}\neq X_{\tau_m}^{j,\delta_m}$ whenever $X_{\tau_m-}^{i,\delta_m}\neq X_{\tau_m-}^{j,\delta_m}$.

By \eqref{eq:ae-localization-times} and \eqref{eq:ae-stopped-consistency}, $\tau_m\leq\tau_l$ for $l\geq m$. Set
\[
\tau:=\sup_{m\geq1}\tau_m=\lim_{m\to\infty}\tau_m.
\]
For $X_0\notin\Delta_N$, we have $\delta_m<d(X_0,\Delta_N)$ for all sufficiently large $m$, so right continuity implies that, $\P$-a.s., $\tau_m>0$. We therefore define
\begin{equation}\label{eq:ae-localized-solution}
X_t(X_0):=X_t^{\delta_m}(X_0),\quad 0\leq t<\tau_m.
\end{equation}
By \eqref{eq:ae-stopped-consistency}, the right-hand side does not depend on the choice of $m$. For $t<\tau$, take $m=\min\{j\geq1:t<\tau_j\}$ in \eqref{eq:ae-localized-solution}, and set $X_t(X_0)=X_0$ for $t\geq\tau$. Then $(t,\omega,X_0)\mapsto X_t(\omega;X_0)$ is measurable, and $X$ is adapted and c\`adl\`ag on $[0,\tau)$.

By \eqref{eq:ae-Gdelta-agreement}, $X$ satisfies \eqref{eq:stochastic-point-vortex-system} on $[0,\tau_m)$ for every $m$. Since $\tau_m\uparrow\tau$, it satisfies the same equation on $[0,\tau)$. To prove uniqueness, we compare any other solution with the same initial condition and driving processes with $X^{\delta_m}$, using the argument in \eqref{eq:ae-stopped-consistency}. Letting $m\to\infty$ then gives pathwise uniqueness. Thus $X$ is the unique strong solution of \eqref{eq:stochastic-point-vortex-system} on $[0,\tau)$.

\medskip
\textbf{Step 2.} We now prove that, for $\operatorname{Leb}_N$-a.e.
$X_0\in(\T^2)^N$, the solution starting from $X_0$ is $\P$-a.s. global and free of collisions.  To this end, we first show that $(\operatorname{Leb}_N\otimes\P)(\tau<\infty)=0$. Fix $T>0$. By right continuity and \eqref{eq:ae-localization-times},
\[
\{\tau_m\leq T\}\subset\Bigl\{\inf_{0\leq t\leq T}d\bigl(X_t^{\delta_m}(X_0),\Delta_N\bigr)\leq\delta_m\Bigr\}.
\]
Applying Proposition \ref{prop:ae-collision-estimate} with $r=\delta=\delta_m$, we obtain
\begin{equation*}
(\operatorname{Leb}_N\otimes\P)(\tau_m\leq T)\leq\frac{C_T}{|\log\delta_m|}=\frac{C_T}{(m+1)\log2}.
\end{equation*}
Since $\tau_m\uparrow\tau$ and $\{\tau\leq T\}=\bigcap_{m\geq1}\{\tau_m\leq T\}$, letting $m\to\infty$ gives
\begin{equation}\label{eq:ae-infinite-lifetime}
(\operatorname{Leb}_N\otimes\P)(\tau\leq T)=\lim_{m\to\infty}(\operatorname{Leb}_N\otimes\P)(\tau_m\leq T)=0.
\end{equation}
By \eqref{eq:ae-infinite-lifetime} with $T\in\mathbb N$ and Fubini's theorem, the measurable set
\[
U_N(\xi):=\bigl\{X_0\notin\Delta_N:\P\bigl(\tau(\,\cdot\,;X_0)=\infty\bigr)=1\bigr\}
\]
satisfies $\operatorname{Leb}_N\bigl(U_N(\xi)\bigr)=1$. Hence, by Step~1, for every $X_0\in U_N(\xi)$, \eqref{eq:ae-localized-solution} defines a unique global strong solution.

On $\{\tau=\infty\}$, for every $T>0$, choose $m$ such that $\tau_m>T$. By \eqref{eq:ae-localization-times} and \eqref{eq:ae-localized-solution},
\begin{equation*}
\inf_{0\leq t\leq T}d\bigl(X_t(X_0),\Delta_N\bigr)=\inf_{0\leq t\leq T}d\bigl(X_t^{\delta_m}(X_0),\Delta_N\bigr)\geq\delta_m>0.
\end{equation*}
Consequently, for every $X_0\in U_N(\xi)$, $\P$-a.s.,
\[
X_t^{i,N}(X_0)\neq X_t^{j,N}(X_0),\quad t\geq0,\quad i\neq j.
\]

\medskip
\textbf{Step 3.}
It remains to prove that, $\P$-a.s., the map $X_t(\omega;\,\cdot\,)$ preserves $\operatorname{Leb}_N$ for every $t\geq0$. By \eqref{eq:ae-stopped-consistency}, \eqref{eq:ae-infinite-lifetime} and Fubini's theorem, there exists $\Omega_0\in\mathcal F$ with $\P(\Omega_0)=1$ such that, for every $\omega\in\Omega_0$ and $\operatorname{Leb}_N$-a.e.\ $X_0$, $\tau(\omega;X_0)=\infty$ and \eqref{eq:ae-stopped-consistency} holds for all $l\geq m\geq1$ and $t\geq0$. Taking a countable intersection over $m$, we may also assume that \eqref{eq:ae-measure-preserving-flow} holds on $\Omega_0$ for every $\delta=\delta_m$.

Fix $T>0$ and $\omega\in\Omega_0$; then for $\operatorname{Leb}_N$-a.e.\ $X_0\in (\T^2)^N$, by \eqref{eq:ae-stopped-consistency} and \eqref{eq:ae-localized-solution}, we have
\begin{equation*}
\lim_{m\to\infty} X_t^{\delta_m}(\omega;X_0) =X_t(\omega;X_0).
\end{equation*}
For every $f\in C((\T^2)^N)$ and $t\geq0$, dominated convergence and \eqref{eq:ae-measure-preserving-flow} yield
\[
\begin{aligned}
\int_{(\T^2)^N}f\bigl(X_t(\omega;X_0)\bigr)\,\d X_0
&=\lim_{m\to\infty}\int_{(\T^2)^N}f\bigl(X_t^{\delta_m}(\omega;X_0)\bigr)\,\d X_0=\int_{(\T^2)^N}f(X_0)\,\d X_0.
\end{aligned}
\]
Therefore, on $\Omega_0$,
\begin{equation}\label{XtLeb}
\bigl(X_t(\omega;\,\cdot\,)\bigr)_{\#}\operatorname{Leb}_N=\operatorname{Leb}_N,\quad t\geq0.
\end{equation}
This completes the proof.
\end{proof}

\section{Existence of stationary white-noise solutions}
\label{sec:white-noise-existence}
In this section, we prove Theorem \ref{thm:intro-white-noise-existence} using the point-vortex approximation introduced in \eqref{stoch-point-vortex-system-1}. We first derive uniform estimates on the empirical vorticity to establish tightness, and then identify the equation satisfied by the weak limits.

By Theorem \ref{thm:intro-global-solvability}, the vortex trajectories are adapted and c\`adl\`ag. Since the map $x\mapsto\delta_x$ is continuous from $\T^2$ into $H^{-1-\eta}$ for every $\eta>0$, the empirical vorticity
\[
\omega_t^N=\frac1{\sqrt N}\sum_{i=1}^N\xi_i\delta_{X_t^{i,N}}
\]
is an adapted c\`adl\`ag process with values in $H^{-1-\eta}$. By \eqref{eq:fixed-noise-weak-formulation-vortex}, for every $\phi\in C^\infty(\T^2)$, the following identity holds $\P$-a.s. for all $t\in[0,T]$:
\begin{equation}\label{eq:wn-empirical-weak-form}
\begin{aligned}
\langle\omega_t^N,\phi\rangle
&=\langle\omega_0^N,\phi\rangle
+\int_0^t
\bigl\langle\omega_s^N\otimes\omega_s^N,H_\phi\bigr\rangle\,\d s
+\sum_{k\in\Gamma}\int_0^t\!\int_{|z|\leq1}
\bigl\langle
\omega_{s-}^N,
\phi\bigl(\varphi_{z\theta_k}^k\bigr)-\phi
\bigr\rangle\,\widetilde N^k(\d z,\d s)\\
&\quad+\sum_{k\in\Gamma}\int_0^t\!\int_{|z|\leq1}
\bigl\langle
\omega_s^N,
\phi\bigl(\varphi_{z\theta_k}^k\bigr)
-\phi-z\theta_k\sigma_k\cdot\nabla\phi
\bigr\rangle\,\nu(\d z)\,\d s.
\end{aligned}
\end{equation}

Moreover, fix $\eta>0$ and $t\in[0,T]$; recall that $\xi=(\xi_1,\ldots,\xi_N)$ denotes the vortex intensities. By \eqref{XtLeb} and the independence of $(X_0^1,\ldots,X_0^N)$ and $(\xi,Z)$, for every bounded measurable $\Psi:H^{-1-\eta}\to\R$, we have
\[
\begin{aligned}
\E\Psi(\omega_t^N)
&=\E_{\xi,Z}\int_{(\T^2)^N}\Psi\biggl(\frac1{\sqrt N}\sum_{i=1}^N\xi_i\delta_{X_t^{i,N}( X_0;\xi,Z)}\biggr)\,\d X_0\\
&=\E_\xi\int_{(\T^2)^N}\Psi\biggl(\frac1{\sqrt N}\sum_{i=1}^N\xi_i\delta_{x_i}\biggr)\,\d X_0=\E\Psi(\omega_0^N).
\end{aligned}
\]
Consequently,
\begin{equation}\label{eq:wn-empirical-stationarity}
\mathcal L(\omega_t^N)=\mu^N,\quad t\in[0,T],
\end{equation}
where $\mu^N:=\mathcal L(\omega_0^N)$. Finally, by \cite[Proposition~2.2]{FlandoliLuo2019}, $\mu^N$ converges weakly to $\mu$ on $H^{-1-}:=\bigcap_{\eta>0}H^{-1-\eta}$, and hence on $H^{-1-\eta}$ for every $\eta>0$.

\subsection{Uniform estimates and joint tightness}
\label{subsec:wn-uniform-negative-Sobolev}

We first derive a uniform negative Sobolev estimate for \(\omega^N\), then prove joint tightness of \(\omega^N\) and the driving processes. For \(k\in\Gamma\), \(|z|\leq1\) and \(\phi\in C^\infty(\T^2)\), set
 \begin{equation*}
\begin{aligned}
G_{k,z}^\phi :=\phi\bigl(\varphi_{z\theta_k}^k\bigr)-\phi,\quad
R_{k,z}^\phi:=G_{k,z}^\phi-z\theta_k\sigma_k\cdot\nabla\phi.
\end{aligned}
\end{equation*}
By Lemma \ref{lem:ae-one-point-composition-estimates} and the uniform bound on \(\sigma_k\), we have
\begin{equation}
\label{eq:wn-G-R-test-bounds}
\begin{aligned}
\|G_{k,z}^\phi\|_{L^\infty}
\leq C_\phi|\theta_k|\,|z|,\quad
\|R_{k,z}^\phi\|_{L^\infty}
\leq C_\phi\theta_k^2z^2,
\end{aligned}
\end{equation}
where \(C_\phi\) depends only on \(\phi\). For $l\in\Z_0^2$ and $q\geq2$, \eqref{eq:wn-Fourier-flow-q-sum} and \eqref{eq:wn-Fourier-remainder-sum} give
\begin{align}
\sum_{k\in\Gamma}\int_{|z|\le1}
\|G_{k,z}^{e_l}\|_{L^\infty}^q\,\nu(\d z)
&\le C_q\|\theta\|_{\ell^2}^2\langle l\rangle^2\le C_q\langle l\rangle^2,
\label{eq:wn-G-q-sum}\\
\sum_{k\in\Gamma}\int_{|z|\le1}
\|R_{k,z}^{e_l}\|_{L^\infty}\,\nu(\d z)
&\le C\|\theta\|_{\ell^2}^2\langle l\rangle^2\le C\langle l\rangle^2.
\label{eq:wn-R-sum}
\end{align}
For later use in the scaling limit, here and below we keep the dependence on $\|\theta\|_{\ell^2}$ explicit, even though $\|\theta\|_{\ell^2}=1$.
\begin{theorem}[Uniform negative Sobolev estimate]
\label{thm:wn-uniform-H-minus-a}
For every $a>1$, there exists a constant $C_{a,T}<\infty$ such that
\begin{equation}
\label{eq:wn-uniform-H-minus-a}
\sup_{N\geq1}\E\sup_{0\leq t\leq T}
\|\omega_t^N\|_{H^{-a}}^2
\leq C_{a,T}\bigl(1+\|\theta\|_{\ell^2}^{4}\bigr)\le2C_{a,T},
\end{equation}
where $C_{a,T}$ is independent of $N$, $\theta$ and  $\Gamma$.
\end{theorem}

\begin{proof}
Fix
\begin{equation}\label{eq:wn-choice-of-q}
q=q(a)>\max\bigg\{2,\frac{2}{a-1}\bigg\}.
\end{equation}
We first estimate the time supremum of each Fourier coefficient and then sum over the Fourier modes.

\medskip
\textbf{Step 1: Short-time estimates.}
Fix $l\in\Z_0^2$ and a deterministic interval $[r,r+h]\subset[0,T]$. We estimate the last three terms in \eqref{eq:wn-empirical-weak-form} with $\phi=e_l$.

By H\"older's inequality, \eqref{eq:wn-quadratic-Lq-moment} and \eqref{eq:wn-Heell-Linfty},
\begin{equation}\label{eq:wn-Fourier-Euler-short-time}
\begin{aligned}
\E\Bigg[\sup_{r\le t\le r+h}\bigg|\int_r^t\langle\omega_s^N\otimes\omega_s^N,H_{e_l}\rangle\,\d s\bigg|^q\Bigg]
&\le h^{q-1}\int_r^{r+h}\E\big|\langle\omega_s^N\otimes\omega_s^N,H_{e_l}\rangle\big|^q\,\d s\\
&\le C_qh^q\|H_{e_l}\|_{L^\infty}^q
\le C_qh^q\langle l\rangle^{2q}.
\end{aligned}
\end{equation}

Similarly, by H\"older's and Minkowski's inequalities, we obtain
\begin{equation}\label{eq:wn-Fourier-compensator-short-time}
\begin{aligned}
\E\Bigg[\sup_{r\le t\le r+h}\bigg|\int_r^t\sum_{k\in\Gamma}\int_{|z|\le1}\langle\omega_s^N,R_{k,z}^{e_l}\rangle\,\nu(\d z)\,\d s\bigg|^q\Bigg]
&\le h^{q-1}\int_r^{r+h}
\bigg\|\sum_{k\in\Gamma}\int_{|z|\le1}\langle\omega_s^N,R_{k,z}^{e_l}\rangle\,\nu(\d z)\bigg\|_{L^q(\Omega)}^q\,\d s\\
&\le C_qh^q\bigg(\sum_{k\in\Gamma}\int_{|z|\le1}\|R_{k,z}^{e_l}\|_{L^\infty}\,\nu(\d z)\bigg)^q\\
&\le C_qh^q\|\theta\|_{\ell^2}^{2q}\langle l\rangle^{2q},
\end{aligned}
\end{equation}
where the second inequality uses \eqref{eq:wn-linear-Lq-moment}, and the last inequality follows from \eqref{eq:wn-R-sum}.

For the stochastic integral term, Kunita's first inequality \cite[Theorem~4.4.23]{Levyprocess} and Minkowski's inequality yield
\begin{equation}\label{eq:wn-Fourier-martingale-short-time}
\begin{aligned}
M_{r,h}^{N,l}
&:=\E\Bigg[\sup_{r\le t\le r+h}\bigg|\sum_{k\in\Gamma}\int_r^t\!\int_{|z|\le1}
\langle\omega_{s-}^N,G_{k,z}^{e_l}\rangle\,\widetilde N^k(\d z,\d s)\bigg|^q\Bigg]\\
&\le C_q\bigg(\int_r^{r+h}\sum_{k\in\Gamma}\int_{|z|\le1}
\|\langle\omega_s^N,G_{k,z}^{e_l}\rangle\|_{L^q(\Omega)}^2\,\nu(\d z)\,\d s\bigg)^{q/2}\\
&\quad+C_q\int_r^{r+h}\sum_{k\in\Gamma}\int_{|z|\le1}
\|\langle\omega_s^N,G_{k,z}^{e_l}\rangle\|_{L^q(\Omega)}^q\,\nu(\d z)\,\d s.
\end{aligned}
\end{equation}
By \eqref{eq:wn-linear-Lq-moment} and \eqref{eq:wn-G-q-sum}, with exponents $2$ and $q$, we have
\begin{equation*}
\begin{aligned}
\int_r^{r+h}\sum_{k\in\Gamma}\int_{|z|\le1}
\|\langle\omega_s^N,G_{k,z}^{e_l}\rangle\|_{L^q(\Omega)}^2\,\nu(\d z)\,\d s
&\le C_qh\sum_{k\in\Gamma}\int_{|z|\le1}\|G_{k,z}^{e_l}\|_{L^\infty}^2\,\nu(\d z)
\le C_qh\|\theta\|_{\ell^2}^2\langle l\rangle^2,\\
\int_r^{r+h}\sum_{k\in\Gamma}\int_{|z|\le1}
\|\langle\omega_s^N,G_{k,z}^{e_l}\rangle\|_{L^q(\Omega)}^q\,\nu(\d z)\,\d s
&\le C_qh\sum_{k\in\Gamma}\int_{|z|\le1}\|G_{k,z}^{e_l}\|_{L^\infty}^q\,\nu(\d z)
\le C_qh\|\theta\|_{\ell^2}^2\langle l\rangle^2.
\end{aligned}
\end{equation*}
Substituting these bounds into \eqref{eq:wn-Fourier-martingale-short-time}, we obtain
\begin{equation}\label{eq:wn-Fourier-martingale-short-time-bound}
\begin{aligned}
M_{r,h}^{N,l}\le C_q\Big[
\|\theta\|_{\ell^2}^q\bigl(h\langle l\rangle^2\bigr)^{q/2}
+\|\theta\|_{\ell^2}^2h\langle l\rangle^2
\Big].
\end{aligned}
\end{equation}
Combining \eqref{eq:wn-Fourier-Euler-short-time}, \eqref{eq:wn-Fourier-compensator-short-time} and \eqref{eq:wn-Fourier-martingale-short-time-bound} gives
\begin{equation}\label{eq:wn-Fourier-short-time-increment}
\E\bigg[\sup_{r\le t\le r+h}
\big|\langle\omega_t^N-\omega_r^N,e_l\rangle\big|^q\bigg]
\le C_q\Big[
\bigl(1+\|\theta\|_{\ell^2}^{2q}\bigr)\bigl(h\langle l\rangle^2\bigr)^q
+\|\theta\|_{\ell^2}^q\bigl(h\langle l\rangle^2\bigr)^{q/2}
+\|\theta\|_{\ell^2}^2h\langle l\rangle^2
\Big].
\end{equation}

\medskip
\textbf{Step 2: Estimate of the time supremum.}
For each $l\in\Z_0^2$, set
\begin{equation*}
h_l:=\langle l\rangle^{-2},\quad
m_l:=\bigg\lceil\frac{T}{h_l}\bigg\rceil,\quad
t_j^l:=\frac{jT}{m_l},\quad j=0,\ldots,m_l.
\end{equation*}
Here $m_l$ is the smallest integer greater than or equal to $T/h_l$, and the points $t_j^l$ divide $[0,T]$ into $m_l$ equal subintervals. By construction,
\begin{equation}\label{m_ell}
t_{j+1}^l-t_j^l=\frac{T}{m_l}\le h_l,\quad
h_l\langle l\rangle^2\le1,\quad
m_l\le1+T\langle l\rangle^2.
\end{equation}
For $j=0,\ldots,m_l-1$, define
\begin{equation*}
Y_j^{N,l}:=\sup_{t_j^l\le t\le t_{j+1}^l}
\big|\big\langle\omega_t^N,e_l\big\rangle-\big\langle\omega_{t_j^l}^N,e_l\big\rangle\big|.
\end{equation*}
Taking the maximum over these intervals, we have
\begin{equation}\label{eq-estimate-0}
\sup_{t\le T}\big|\langle\omega_t^N,e_l\rangle\big|^2
\le2\max_{0\le j\le m_l}\big|\langle\omega_{t_j^l}^N,e_l\rangle\big|^2
+2\max_{0\le j<m_l}\bigl(Y_j^{N,l}\bigr)^2.
\end{equation}
We estimate the two terms on the right-hand side separately.

We first estimate the maximum over the times $t_j^l$, $j=0,\ldots,m_l$. By \eqref{eq:wn-linear-Lq-moment} and the uniform bound on $e_l$,
\begin{equation*}
\E\big|\langle\omega_{t_j^l}^N,e_l\rangle\big|^q
\le C_q\|e_l\|_{L^q}^q
\le C_q,
\end{equation*}
uniformly in $N$, $l$, $j$, $\theta$ and $\Gamma$. Since $2/q<1$, Jensen's inequality and \eqref{m_ell} give
\begin{equation}\label{eq:wn-Fourier-grid-maximum}
\begin{aligned}
\E\bigg[\max_{0\le j\le m_l}\big|\langle\omega_{t_j^l}^N,e_l\rangle\big|^2\bigg]
&\le\E\bigg[\bigg(\sum_{j=0}^{m_l}\big|\langle\omega_{t_j^l}^N,e_l\rangle\big|^q\bigg)^{2/q}\bigg]
\le\bigg(\sum_{j=0}^{m_l}\E\big|\langle\omega_{t_j^l}^N,e_l\rangle\big|^q\bigg)^{2/q}\\
&\le C_q(1+m_l)^{2/q}
\le C_{q,T}\langle l\rangle^{4/q}.
\end{aligned}
\end{equation}

We next estimate the increments on each interval $[t_j^l,t_{j+1}^l]$, $j=0,\ldots,m_l-1$. Applying \eqref{eq:wn-Fourier-short-time-increment} with $r=t_j^l$ and $h=t_{j+1}^l-t_j^l\le h_l$, we obtain from \eqref{m_ell} that
\begin{equation*}
\begin{aligned}
\E\bigl(Y_j^{N,l}\bigr)^q
&\le C_q\Big[
\bigl(1+\|\theta\|_{\ell^2}^{2q}\bigr)\bigl(h_l\langle l\rangle^2\bigr)^q
+\|\theta\|_{\ell^2}^q\bigl(h_l\langle l\rangle^2\bigr)^{q/2}
+\|\theta\|_{\ell^2}^2h_l\langle l\rangle^2
\Big]\\
&\le C_q\Big(
1+\|\theta\|_{\ell^2}^{2q}
+\|\theta\|_{\ell^2}^q
+\|\theta\|_{\ell^2}^2
\Big),
\end{aligned}
\end{equation*}
uniformly in $N$, $l$ and $j=0,\ldots,m_l-1$. Jensen's inequality therefore yields
\begin{equation}\label{eq:wn-Fourier-grid-oscillation}
\begin{aligned}
\E\bigg[\max_{0\le j<m_l}\bigl(Y_j^{N,l}\bigr)^2\bigg]
&\le\E\bigg[\bigg(\sum_{j=0}^{m_l-1}\bigl(Y_j^{N,l}\bigr)^q\bigg)^{2/q}\bigg]
\le\bigg(\sum_{j=0}^{m_l-1}\E\bigl(Y_j^{N,l}\bigr)^q\bigg)^{2/q}\\
&\le C_qm_l^{2/q}
\Big(1+\|\theta\|_{\ell^2}^{2q}+\|\theta\|_{\ell^2}^q+\|\theta\|_{\ell^2}^2\Big)^{2/q}\\
&\le C_{q,T}\bigl(1+\|\theta\|_{\ell^2}^4\bigr)\langle l\rangle^{4/q}.
\end{aligned}
\end{equation}

Taking expectations on both sides of \eqref{eq-estimate-0} and using \eqref{eq:wn-Fourier-grid-maximum} and \eqref{eq:wn-Fourier-grid-oscillation}, we obtain
\begin{equation}\label{eq:wn-Fourier-mode-path-bound}
\sup_{N\ge1}\E\bigg[\sup_{t\le T}\big|\langle\omega_t^N,e_l\rangle\big|^2\bigg]
\le C_{q,T}\bigl(1+\|\theta\|_{\ell^2}^4\bigr)\langle l\rangle^{4/q}.
\end{equation}

\medskip
\textbf{Step 3: Summation over the Fourier modes.}
Since the vortex intensities are constant in time,
\[
\langle\omega_t^N,1\rangle
=\frac1{\sqrt N}\sum_{i=1}^N\xi_i,
\quad
\E\sup_{t\le T}|\langle\omega_t^N,1\rangle|^2=1.
\]
Expanding the $H^{-a}$ norm in Fourier modes and applying Tonelli's theorem and \eqref{eq:wn-Fourier-mode-path-bound}, we obtain
\begin{equation*}
\begin{aligned}
\sup_{N\ge1}\E\bigg[\sup_{t\le T}\|\omega_t^N\|_{H^{-a}}^2\bigg]
&\le 1+\sum_{l\in\Z_0^2}\langle l\rangle^{-2a}
\sup_{N\ge1}\E\bigg[\sup_{t\le T}\big|\langle\omega_t^N,e_l\rangle\big|^2\bigg]\\
&\le 1+C_{q,T}\bigl(1+\|\theta\|_{\ell^2}^4\bigr)
\sum_{l\in\Z_0^2}\langle l\rangle^{-2a+4/q}.
\end{aligned}
\end{equation*}
By \eqref{eq:wn-choice-of-q}, we have $-2a+4/q<-2$, so the series converges. Since $q$ depends only on $a$, the right-hand side is bounded by $C_{a,T}\bigl(1+\|\theta\|_{\ell^2}^4\bigr)$, which proves \eqref{eq:wn-uniform-H-minus-a}.
\end{proof}

We next verify Aldous' condition in $H^{-1-\delta}(\T^2)$ by first estimating the increments of $\omega^N$ in $H^{-\beta}(\T^2)$ for $\beta>3$.

\begin{proposition}
\label{prop:aldous-in-Hminusbeta}
For every $\delta>0$, the sequence $\{\omega^N\}_{N\ge1}$ satisfies Aldous' condition in $H^{-1-\delta}(\T^2)$.
\end{proposition}
\begin{proof}
For a given $\delta>0$, we choose $\beta>\max\{3,1+\delta\}$ and consider an arbitrary sequence $\{\tau_N\}_{N\ge1}$ of $(\mathcal F_t)$-stopping times with $0\le\tau_N\le T$. For $h>0$, we write $\tau_N^h:=(\tau_N+h)\wedge T$ and estimate the increment over $[\tau_N,\tau_N^h]$ with constants independent of $N$, $\theta$, $\Gamma$ and the choice of stopping times.

For $l\in\Z_0^2$, \eqref{eq:wn-empirical-weak-form} gives
\[
\begin{aligned}
\big\langle\omega_{\tau_N^h}^N -\omega_{\tau_N}^N, e_l \big\rangle
&=\int_{\tau_N}^{\tau_N^h}
\langle\omega_s^N\otimes\omega_s^N,H_{e_l}\rangle\,\d s+\sum_{k\in\Gamma}
\int_{\tau_N}^{\tau_N^h}\!\int_{|z|\le1}
\langle\omega_{s-}^N,G_{k,z}^{e_l}\rangle
\,\widetilde N^k(\d z,\d s)\\
&\quad+\sum_{k\in\Gamma}
\int_{\tau_N}^{\tau_N^h}\!\int_{|z|\le1}
\langle\omega_s^N,R_{k,z}^{e_l}\rangle
\,\nu(\d z)\,\d s.
\end{aligned}
\]

\medskip
\textbf{Step 1: The nonlinear drift term.}
By the Cauchy--Schwarz inequality and the fact that $\tau_N^h-\tau_N\le h$,
\begin{equation}\label{eq:aldous-Euler-mode}
\begin{aligned}
\E\bigg|\int_{\tau_N}^{\tau_N^h}
\langle\omega_s^N\otimes\omega_s^N,H_{e_l}\rangle
\,\d s\bigg|^2
&\le h\E\int_{\tau_N}^{\tau_N^h}
\big|\langle\omega_s^N\otimes\omega_s^N,H_{e_l}\rangle
\big|^2\,\d s\\
&\le2Th\|H_{e_l}\|_{L^2(\T^2\times\T^2)}^2
\le CTh\langle l\rangle^4,
\end{aligned}
\end{equation}
where in the second step we have extended the time integral to $[0,T]$ and apply \eqref{eq:wn-quadratic-second-moment} with $F=H_{e_l}$, while the last inequality follows from \eqref{eq:wn-Heell-Linfty}.

\medskip
\textbf{Step 2: The L\'evy correction term.}
By Cauchy--Schwarz in time and Minkowski's inequality,
\[
\begin{aligned}
\E\bigg|\sum_{k\in\Gamma}
\int_{\tau_N}^{\tau_N^h}\!\int_{|z|\le1}
\langle\omega_s^N,R_{k,z}^{e_l}\rangle
\,\nu(\d z)\,\d s\bigg|^2
&\le h\int_0^T
\bigg\|\sum_{k\in\Gamma}\int_{|z|\le1}
\langle\omega_s^N,R_{k,z}^{e_l}\rangle
\,\nu(\d z)\bigg\|_{L^2(\Omega)}^2\,\d s\\
&\le h\int_0^T
\bigg(\sum_{k\in\Gamma}\int_{|z|\le1}
\bigl(\E|\langle\omega_s^N,R_{k,z}^{e_l}\rangle|^2
\bigr)^{1/2}\,\nu(\d z)\bigg)^2\,\d s.
\end{aligned}
\]
Applying \eqref{eq:wn-linear-Lq-moment} with $q=2$, we obtain
\begin{equation}\label{eq:aldous-compensator-mode}
\begin{aligned}
\E\bigg|\sum_{k\in\Gamma}
\int_{\tau_N}^{\tau_N^h}\!\int_{|z|\le1}
\langle\omega_s^N,R_{k,z}^{e_l}\rangle
\,\nu(\d z)\,\d s\bigg|^2
&\le CTh
\bigg(\sum_{k\in\Gamma}\int_{|z|\le1}
\|R_{k,z}^{e_l}\|_{L^\infty}\,\nu(\d z)\bigg)^2\\
&\le CTh\|\theta\|_{\ell^2}^4\langle l\rangle^4,
\end{aligned}
\end{equation}
where the last inequality uses \eqref{eq:wn-R-sum}.

\medskip
\textbf{Step 3: The stochastic integral term.}
By \eqref{eq:wn-linear-Lq-moment} with $q=4$,
\begin{equation}\label{four}
\bigl(\E|\langle\omega_s^N,G_{k,z}^{e_l}\rangle|^4
\bigr)^{1/2}
\le C\|G_{k,z}^{e_l}\|_{L^4}^2
\le C\|G_{k,z}^{e_l}\|_{L^\infty}^2.
\end{equation}
The Cauchy--Schwarz inequality in time yields
\begin{equation}\label{tingshi}
\begin{aligned}
\int_0^T\P(\tau_N<s\le\tau_N^h)^{1/2}\,\d s
&\le\bigg(T\int_0^T
\P(\tau_N<s\le\tau_N^h)\,\d s\bigg)^{1/2}\\
&=\bigl(T\E(\tau_N^h-\tau_N)\bigr)^{1/2}
\le(Th)^{1/2}.
\end{aligned}
\end{equation}
Cauchy--Schwarz in probability and \eqref{four} then give
\[
\begin{aligned}
\E\bigl[
\mathbf1_{\{\tau_N<s\le\tau_N^h\}}
|\langle\omega_s^N,G_{k,z}^{e_l}\rangle|^2
\bigr]
&\le\P(\tau_N<s\le\tau_N^h)^{1/2}
\bigl(\E|\langle\omega_s^N,G_{k,z}^{e_l}\rangle|^4
\bigr)^{1/2}\\
&\le C\P(\tau_N<s\le\tau_N^h)^{1/2}
\|G_{k,z}^{e_l}\|_{L^\infty}^2.
\end{aligned}
\]
By the compensated-Poisson isometry and orthogonality between different noise modes,
\begin{equation}\label{eq:aldous-martingale-mode}
\begin{aligned}
&\E\bigg|\sum_{k\in\Gamma}
\int_{\tau_N}^{\tau_N^h}\!\int_{|z|\le1}
\langle\omega_{s-}^N,G_{k,z}^{e_l}\rangle
\,\widetilde N^k(\d z,\d s)\bigg|^2\\
&\quad=\sum_{k\in\Gamma}\int_0^T\!\int_{|z|\le1}
\E\bigl[
\mathbf1_{\{\tau_N<s\le\tau_N^h\}}
|\langle\omega_s^N,G_{k,z}^{e_l}\rangle|^2
\bigr]\,\nu(\d z)\,\d s\\
&\quad\le CT^{1/2}h^{1/2}
\sum_{k\in\Gamma}\int_{|z|\le1}
\|G_{k,z}^{e_l}\|_{L^\infty}^2\,\nu(\d z)
\le CT^{1/2}h^{1/2}
\|\theta\|_{\ell^2}^2\langle l\rangle^2.
\end{aligned}
\end{equation}
Here the first inequality uses the preceding estimate and \eqref{tingshi}, while the last uses \eqref{eq:wn-G-q-sum} with $q=2$.

\medskip
\textbf{Step 4: The $H^{-\beta}$ estimate.}
Combining \eqref{eq:aldous-Euler-mode}, \eqref{eq:aldous-compensator-mode} and \eqref{eq:aldous-martingale-mode}, we obtain
\begin{equation*}
\E\big| \big\langle\omega_{\tau_N^h}^N-\omega_{\tau_N}^N,e_l \big\rangle \big|^2
\le C_T\Big[
(1+\|\theta\|_{\ell^2}^4)h\langle l\rangle^4
+\|\theta\|_{\ell^2}^2h^{1/2}\langle l\rangle^2
\Big].
\end{equation*}
Thus, by the definition of the Sobolev norm and the fact that $\beta>3$,
\begin{equation}\label{aldous}
\begin{aligned}
\sup_{N\ge1}\E
\big\|\omega_{\tau_N^h}^N -\omega_{\tau_N}^N \big\|_{H^{-\beta}}^2
&\le\sum_{l\in\Z_0^2}\langle l\rangle^{-2\beta}
\sup_{N\ge1}\E
\big|\big\langle\omega_{\tau_N^h}^N-\omega_{\tau_N}^N, e_l \big\rangle \big|^2\\
&\le C_T(1+\|\theta\|_{\ell^2}^4)h
\sum_{l\in\Z_0^2}\langle l\rangle^{-2\beta+4}
+C_T\|\theta\|_{\ell^2}^2h^{1/2}
\sum_{l\in\Z_0^2}\langle l\rangle^{-2\beta+2}\\
&\le C_{T,\beta}\Big[
(1+\|\theta\|_{\ell^2}^4)h
+\|\theta\|_{\ell^2}^2h^{1/2}\Big].
\end{aligned}
\end{equation}

\medskip
\textbf{Step 5: Interpolation and Aldous' condition.}
By Theorem \ref{thm:wn-uniform-H-minus-a},
\begin{equation}\label{eq:uniform-estimate-H-delta-half}
\sup_{N\ge1}\E\sup_{t\le T}
\|\omega_t^N\|_{H^{-1-\delta/2}}^2
\le C_{T,\delta}(1+\|\theta\|_{\ell^2}^4).
\end{equation}
Set $\alpha:=(\delta/2)/(\beta-1-\delta/2)\in(0,1)$. Since
\[
-1-\delta=(1-\alpha)(-1-\delta/2)+\alpha(-\beta),
\]
Lemma \ref{neicha} and H\"older's inequality with exponents $1/(1-\alpha)$ and $1/\alpha$ give
\[
\begin{aligned}
\E\big\|\omega_{\tau_N^h}^N- \omega_{\tau_N}^N
\big\|_{H^{-1-\delta}}^2
\le
\bigl(\E \big\|\omega_{\tau_N^h}^N-\omega_{\tau_N}^N
\big\|_{H^{-1-\delta/2}}^2\bigr)^{1-\alpha}
\bigl(\E \big\|\omega_{\tau_N^h}^N-\omega_{\tau_N}^N
\big\|_{H^{-\beta}}^2\bigr)^\alpha.
\end{aligned}
\]
The first expectation is bounded by
\[
4\E\sup_{t\le T}\|\omega_t^N\|_{H^{-1-\delta/2}}^2
\le4C_{T,\delta}(1+\|\theta\|_{\ell^2}^4)
\]
by \eqref{eq:uniform-estimate-H-delta-half}. Applying \eqref{aldous} to the second and using $\|\theta\|_{\ell^2}^2\le1+\|\theta\|_{\ell^2}^4$, we obtain
\begin{equation}\label{eq:aldous-moment-H-minus-one-delta}
\sup_{N\ge1}\E
\big\| \omega_{\tau_N^h}^N-\omega_{\tau_N}^N \big\|_{H^{-1-\delta}}^2
\le C_{T,\delta,\beta}
(1+\|\theta\|_{\ell^2}^4)(h+h^{1/2})^\alpha.
\end{equation}
Finally, Markov's inequality gives, for every $\varepsilon>0$,
\[
\begin{aligned}
\sup_{N\ge1}\P\bigl(
\big\|\omega_{\tau_N^h}^N- \omega_{\tau_N}^N \big\|_{H^{-1-\delta}}
>\varepsilon\bigr)
&\le\varepsilon^{-2}\sup_{N\ge1}\E
\big\|\omega_{\tau_N^h}^N- \omega_{\tau_N}^N \big\|_{H^{-1-\delta}}^2\\
&\le\frac{C_{T,\delta,\beta}}{\varepsilon^2}
(1+\|\theta\|_{\ell^2}^4)(h+h^{1/2})^\alpha
\to0
\quad\text{as }h\to0.
\end{aligned}
\]
The convergence is uniform in the stopping times. This proves Aldous' condition.
\end{proof}

For a fixed $\delta>0$, we write
\[
\mathcal Y:=D\bigl([0,T];H^{-1-\delta}(\T^2)\times\R^{\#\Gamma}\bigr),
\]
which is equipped with the joint $J_1$ topology. Recall that $Z:=(Z^k)_{k\in\Gamma}$; we denote by $P_N= \mathcal L_{\P}(\omega^N,Z)$ the law of $(\omega^N,Z)$ on $\mathcal Y$ for each $N\ge1$. To prove tightness of these joint laws, we use the uniform negative Sobolev estimate in Theorem~\ref{thm:wn-uniform-H-minus-a} and Aldous' condition for $\{\omega^N\}_{N\ge1}$ established in Proposition~\ref{prop:aldous-in-Hminusbeta}.

\begin{theorem}[Joint tightness]
\label{thm:tightness-in-H-minus-one-delta}
\label{prop:joint-tightness-omega-Z}
The family $\{P_N\}_{N\ge1}$ is tight on $\mathcal Y$. In particular, the laws of $\{\omega^N\}_{N\ge1}$ are tight in $D([0,T];H^{-1-\delta}(\T^2))$.
\end{theorem}

\begin{proof}
By \eqref{eq:uniform-estimate-H-delta-half}, Doob's inequality and the compensated-Poisson isometry,
\[
\begin{aligned}
\sup_{N\ge1}\E\sup_{t\le T}
\bigl(\|\omega_t^N\|_{H^{-1-\delta/2}}^2+|Z_t|^2\bigr)
\le\sup_{N\ge1}\E\sup_{t\le T}\|\omega_t^N\|_{H^{-1-\delta/2}}^2
+4T\,\#\Gamma\int_{|z|\le1}z^2\,\nu(\d z)\le C,
\end{aligned}
\]
where $C$ is independent of $N$. For $\varepsilon>0$, set $R_\varepsilon=\sqrt{2C/\varepsilon}$ and define
\[
\begin{aligned}
B_\varepsilon:=\Big\{(f,g)\in\mathcal Y:\sup_{t\le T}\bigl(\|f(t)\|_{H^{-1-\delta/2}}^2+|g(t)|^2\bigr)\le R_\varepsilon^2\Big\}.
\end{aligned}
\]
Markov's inequality gives
\begin{equation}\label{eq:wn-joint-compact-containment}
P_N(B_\varepsilon)
=\P\bigl((\omega^N,Z)\in B_\varepsilon\bigr)
\ge1-\frac{C}{R_\varepsilon^2}
=1-\frac{\varepsilon}{2},\quad N\ge1.
\end{equation}
The compact embedding $H^{-1-\delta/2}(\T^2)\Subset H^{-1-\delta}(\T^2)$ and finiteness of $\Gamma$ imply that
\[
\bigl\{(f(t),g(t)):(f,g)\in B_\varepsilon,\ t\in[0,T]\bigr\}
\]
has compact closure in $H^{-1-\delta}(\T^2)\times\R^{\#\Gamma}$. Thus \eqref{eq:wn-joint-compact-containment} gives compact containment.

We next verify the Aldous condition for the joint processes $(\omega^N,Z)$. Choose $\beta>\max\{3,1+\delta\}$ and set $\alpha=(\delta/2)/(\beta-1-\delta/2)\in(0,1)$. Let $\{\tau_N\}_N$ be a sequence of stopping times with respect to the original filtration, with $0\le\tau_N\le T$, and set $\tau_N^h=(\tau_N+h)\wedge T$. The stopped compensated-Poisson isometry gives
\[
\begin{aligned}
\E|Z_{\tau_N^h}-Z_{\tau_N}|^2
&=\sum_{k\in\Gamma}\E\int_{\tau_N}^{\tau_N^h}\!\int_{|z|\le1}z^2\,\nu(\d z)\,\d s=\#\Gamma\,\E(\tau_N^h-\tau_N)\int_{|z|\le1}z^2\,\nu(\d z)\\
&\le h\,\#\Gamma\int_{|z|\le1}z^2\,\nu(\d z).
\end{aligned}
\]
Combining this estimate with \eqref{eq:aldous-moment-H-minus-one-delta}, we obtain
\[
\begin{aligned}
\sup_{N\ge1}\E\Bigl[
\big\|\omega_{\tau_N^h}^N-\omega_{\tau_N}^N\big\|_{H^{-1-\delta}}^2
+\big|Z_{\tau_N^h}-Z_{\tau_N}\big|^2\Bigr]
&\le C_{T,\delta,\beta}\bigl(h+h^{1/2}\bigr)^\alpha
+h\,\#\Gamma\int_{|z|\le1}z^2\,\nu(\d z)\\
&\le C_{T,\delta,\beta}\bigl[\bigl(h+h^{1/2}\bigr)^\alpha+h\bigr].
\end{aligned}
\]
The bound is uniform in $N$ and $\tau_N$, and tends to zero as $h\to0$. Thus the joint processes satisfy the Aldous condition.

Proposition \ref{prop:aldous-tightness} therefore gives tightness of $\{P_N\}_{N\ge1}$ on $\mathcal Y$. The marginal tightness follows from continuity of the first-coordinate projection.
\end{proof}

By Prokhorov's theorem, there exist a subsequence, still denoted by $\{P_N\}_{N\ge1}$, and a probability measure $P_0$ on $\mathcal Y$ such that
\[
P_N \rightharpoonup P_0\quad\text{on }\mathcal Y.
\]
By Skorokhod's representation theorem in \cite{D-space}, we can find a new probability space $(\Omega',\mathcal F',\P')$, together with processes $(\omega^{\prime,N},Z^{\prime,N})$ and $(\omega',Z')$, satisfying the following properties:
\begin{enumerate}[label=\textup{(\arabic*)},ref=\arabic*]
\item\label{item:wn-Skorokhod-laws}
$\mathcal L_{\P'}(\omega^{\prime,N},Z^{\prime,N})=P_N$ for every $N\ge1$, and $\mathcal L_{\P'}(\omega',Z')=P_0$;
\item\label{item:wn-Skorokhod-convergence}
$\P'$-a.s., $(\omega^{\prime,N},Z^{\prime,N})\to(\omega',Z')$ as $N\to\infty$ in the topology of $\mathcal Y$.
\end{enumerate}
The processes $Z^{\prime,N}$ and $Z'$ have the same law as $Z$. For each $N\ge1$ and $k\in\Gamma$, we write
\begin{equation*}
Z_t^{\prime,N,k}
=\int_0^t\!\int_{|z|\le1}z\,
\widetilde N_k^{\prime,N}(\d z,\d s),
\end{equation*}
where
$\widetilde N_k^{\prime,N}(\d z,\d s) =N_k^{\prime,N}(\d z,\d s)-\nu(\d z)\,\d s$
and $N_k^{\prime,N}$ is the jump measure of
$Z^{\prime,N,k}$.

On the new probability space, we omit the primes from the represented processes and their jump measures, writing $(\omega^N,Z^N)$ and $(\omega,Z)$ for the two pairs while retaining the notation $\Omega'$ and $\P'$. We denote their completed, right-continuous natural filtrations by $(\mathcal F_t^{\prime,N})$ and $(\mathcal F_t')$, respectively. 

Before passing to the limit in the equation, we verify that the driving processes remain L\'evy processes with respect to these filtrations and identify the compensators of their jump measures.

\begin{lemma}\label{prop:preservation-levy-structure}
For every $N\ge1$, the coordinates $Z^{N,k}$, $k\in\Gamma$, are independent $(\mathcal F_t^{\prime,N})$-L\'evy processes with the prescribed characteristics, and their jump measures $N_k^N$ have compensators $\nu(\d z)\,\d s$. The same conclusions hold for the limiting coordinates $Z^k$, $k\in\Gamma$, and their jump measures $N_k$ with respect to $(\mathcal F_t')$. In particular, for every $k\in\Gamma$, the identity
\begin{equation}\label{eq:wn-levy-poisson-representation}
Z_t^k
=\int_0^t\!\int_{|z|\le1}z\,\widetilde N_k(\d z,\d s)
\end{equation}
holds $\P'$-a.s. for all $t\in[0,T]$, where
\begin{equation}\label{eq:wn-compensated-jump-measure}
\widetilde N_k(\d z,\d s)
=N_k(\d z,\d s)-\nu(\d z)\,\d s.
\end{equation}
\end{lemma}
\begin{proof}
We first verify the independence of increments. For each $N\ge1$, the equality $\mathcal L_{\P'}(\omega^N,Z^N)=P_N$ gives
\[
Z_t^N-Z_s^N
\quad\text{is independent of}\quad
\sigma\bigl((\omega_r^N,Z_r^N):0\le r\le s\bigr),
\quad 0\le s<t\le T.
\]
To pass to the limit, we take $0\le r_1<\cdots<r_p\le s<t\le T$ in a dense set of deterministic a.s.\ continuity times of $(\omega,Z)$, with $0$ and $T$ adjoined. For every bounded continuous $F:(H^{-1-\delta}\times\R^{\#\Gamma})^p\to\R$ and $a\in\R^{\#\Gamma}$, joint Skorokhod convergence and bounded convergence give
\[
\begin{aligned}
\E_{\P'}\Bigl[F\bigl((\omega_{r_i},Z_{r_i})_{i=1}^p\bigr)
{\rm e}^{{\rm i}\langle a,Z_t-Z_s\rangle}\Bigr]
&=\lim_{N\to\infty}
\E_{\P'}F\bigl((\omega_{r_i}^N,Z_{r_i}^N)_{i=1}^p\bigr)\,
\E_{\P'}{\rm e}^{{\rm i}\langle a,Z_t^N-Z_s^N\rangle}\\
&=\E_{\P'}F\bigl((\omega_{r_i},Z_{r_i})_{i=1}^p\bigr)\,
\E_{\P'}{\rm e}^{{\rm i}\langle a,Z_t-Z_s\rangle}.
\end{aligned}
\]
Right continuity and a monotone class argument therefore give independence of $Z_t-Z_s$ from the natural past $\mathcal F'_s$ for every $s<t$. Taking $s_j\downarrow s$ with $s_j<t$ extends this independence to the right-continuous filtrations, and completion preserves it. Since $Z^N$ and $Z$ have the same law as the original driving process, their coordinates are independent and have the prescribed L\'evy characteristics. In particular, for any $k\in\Gamma$, the coordinates $Z^{N,k}$ and $Z^k$ have $\nu$ as their L\'evy measure, and the representation \eqref{eq:wn-levy-poisson-representation} holds.
\end{proof}

\iffalse
We next identify the compensators. For $k\in\Gamma$ and any Borel set $B\subset\{z:0<|z|\le1\}$ bounded away from zero, independence from $\mathcal F_s'$ and equality in law give
\[
\E_{\P'}\bigl[N_k(B\times(s,t])\mid\mathcal F_s'\bigr]
=\E_{\P'}N_k(B\times(s,t])
=(t-s)\nu(B).
\]
Thus $N_k(B\times(0,t])-t\nu(B)$ is an $(\mathcal F_t')$-martingale, so $N_k$ has compensator $\nu(\d z)\,\d s$. The same argument gives the compensator of $N_k^N$ in $(\mathcal F_t^{\prime,N})$.

Finally, to prove \eqref{eq:wn-levy-poisson-representation}, we use the identity
\[
\int_0^t\!\int_{\varepsilon<|z|\le1}z\,\widetilde N_k(\d z,\d s)
=\sum_{0<s\le t}\Delta Z_s^k\mathbf 1_{\{\varepsilon<|\Delta Z_s^k|\le1\}}
-t\int_{\varepsilon<|z|\le1}z\,\nu(\d z),
\quad 0<\varepsilon<1.
\]
The right-hand side is a function of the path of $Z^k$. Equality in law with the original driving process, Doob's inequality and the compensated-Poisson isometry yield
\[
\E_{\P'}\sup_{t\le T}\bigg|
Z_t^k-\int_0^t\!\int_{\varepsilon<|z|\le1}z\,\widetilde N_k(\d z,\d s)
\bigg|^2
\le4T\int_{|z|\le\varepsilon}z^2\,\nu(\d z)\to0.
\]
The same bound applies to the omitted integral over $|z|\le\varepsilon$, so \eqref{eq:wn-levy-poisson-representation} holds $\P'$-a.s. for all $t\in[0,T]$.
\fi

We next derive two consequences of the convergence.
\begin{proposition}\label{lem:preliminary-consequences-Skorokhod}
Under the above Skorokhod representation, the following assertions hold.
\begin{enumerate}
\item[\textup{(i)}] $\omega^N$ converges to $\omega$  $\P'$-a.s. in $L^1([0,T];H^{-1-\delta})$, and
\begin{equation}\label{eq:omega-pointwise-ae-time}
\omega_s^N\to\omega_s\quad\text{in }H^{-1-\delta}\text{ for a.e. }s\in[0,T].
\end{equation}
\item[\textup{(ii)}] For every $t\in[0,T]$,
\refstepcounter{equation}\label{eq:white-noise-law-every-time}%
$\mathcal L_{\P'}(\omega_t)=\mu$.
\hfill\textup{(\theequation)}\par
\end{enumerate}
\end{proposition}

\begin{proof}
Assertion \textup{(i)} follows directly from Propositions \ref{conD} and \ref{Skorokhod-interpolation}. Since c\`adl\`ag paths differ from their left limits only at countably many times, the same convergence statements hold for the left limits.

It remains to prove \textup{(ii)}. By \eqref{eq:omega-pointwise-ae-time} and Fubini's theorem, $\omega_s^N\to\omega_s$ $\P'$-a.s. for a.e. deterministic $s\in[0,T]$. This convergence also holds at $s=T$ by Proposition \ref{conD}. For every $s\in[0,T]$, $\mathcal L_{\P'}(\omega^N,Z^N)=P_N$ and \eqref{eq:wn-empirical-stationarity} give
$\mathcal L_{\P'}(\omega_s^N)=\mu^N$.
For a.e.\ $s\in[0,T]$ and every $F\in C_b(H^{-1-\delta})$,
\[
\E_{\P'}F(\omega_s)=\lim_{N\to\infty}\E_{\P'}F(\omega_s^N)=\lim_{N\to\infty}\int F(u)\,\mu^N(\d u)=\int F(u)\,\mu(\d u),
\]
where we used bounded convergence and \eqref{eq:empirical-white-noise-convergence}.

Since $\mathcal L_{\P'}(\omega_s)=\mu$ for a.e. $s\in[0,T]$, for every $t<T$ we can choose $s_j\downarrow t$ such that $\mathcal L_{\P'}(\omega_{s_j})=\mu$ for every $j$. By right continuity and bounded convergence,
\[
\E_{\P'}F(\omega_t)=\lim_{j\to\infty}\E_{\P'}F(\omega_{s_j})=\int F(u)\,\mu(\d u).
\]
Together with the case $t=T$ proved above, this proves \eqref{eq:white-noise-law-every-time} for every $t\in[0,T]$, which completes the proof.
\end{proof}

\subsection{Identification of the limiting equation}
\label{subsec:wn-identification-limit}

We now pass to the limit in \eqref{eq:wn-empirical-weak-form} to complete the proof of Theorem \ref{thm:intro-white-noise-existence}.

\begin{proposition}[Identification of the limiting equation]
\label{prop:identification-limiting-Marcus-equation}
For every $\phi\in C^\infty(\T^2)$, the limiting process $\omega$ satisfies \eqref{eq:fixed-noise-weak-formulation} $\P'$-a.s. for all $t\in[0,T]$.
\end{proposition}

\begin{proof}
Fix $\phi\in C^\infty(\T^2)$. By equality of joint laws, the processes $(\omega^N,Z^N)$ on the new probability space $(\Omega',\mathcal F',\P')$ satisfy \eqref{eq:wn-empirical-weak-form}; as a result, $\P'$-a.s. for all $N\ge1$ and $t\in[0,T]$,
\begin{equation}\label{eq:approximate-equation-new-space}
\begin{aligned}
\langle\omega_t^N,\phi\rangle
&=\langle\omega_0^N,\phi\rangle+\int_0^t\langle\omega_s^N\otimes\omega_s^N,H_\phi\rangle\,\d s+\sum_{k\in\Gamma}\int_0^t\!\int_{|z|\le1}\langle\omega_{s-}^N, G_{k,z}^\phi\rangle\,\widetilde N_k^N(\d z,\d s)\\
&\quad+\sum_{k\in\Gamma}\int_0^t\!\int_{|z|\le1}\langle\omega_s^N, R_{k,z}^\phi\rangle\,\nu(\d z)\,\d s,
\end{aligned}
\end{equation}
where $G_{k,z}^\phi$ and $ R_{k,z}^\phi$ are defined at the beginning of Section \ref{subsec:wn-uniform-negative-Sobolev}. We write $B_t^{N,\phi}$, $M_t^{N,\phi}$ and $A_t^{N,\phi}$ for the three integral terms on the right-hand side of \eqref{eq:approximate-equation-new-space}, respectively, and define the corresponding terms for $\omega$ by
\[
\begin{aligned}
B_t^\phi&:=\int_0^t\langle\omega_s\otimes\omega_s,H_\phi\rangle\,\d s,\\
M_t^\phi&:=\sum_{k\in\Gamma}\int_0^t\!\int_{|z|\le1}\langle\omega_{s-},G_{k,z}^\phi\rangle\,\widetilde N_k(\d z,\d s),\\
A_t^\phi&:=\sum_{k\in\Gamma}\int_0^t\!\int_{|z|\le1}\langle\omega_s,R_{k,z}^\phi\rangle\,\nu(\d z)\,\d s.
\end{aligned}
\]
Here the nonlinear pairing in $B_t^\phi$ is understood as in Subsection \ref{subs-marcus-solution-concepts}, and the stochastic integrals are taken in the respective filtrations of $(\omega^N,Z^N)$ and $(\omega,Z)$ from Lemma \ref{prop:preservation-levy-structure}. Since $\omega^N$ and $\omega$ are adapted and c\`adl\`ag, their left-limit processes are predictable and agree with the corresponding processes for $\d s\otimes\P'$-a.e.\ $(s,\omega')$.

By \eqref{eq:white-noise-law-every-time}, the moment estimates in Lemma \ref{lem:white-noise-pairing-moments} apply to $\omega_s$ at every $s\in[0,T]$. Combining these estimates with \eqref{eq:wn-G-R-test-bounds} and using Doob's inequality and the compensated-Poisson isometry for $M^\phi$, we obtain
\[
\begin{aligned}
&\E_{\P'}\int_0^T\bigl|\langle\omega_s\otimes\omega_s,H_\phi\rangle\bigr|\,\d s
\le\sqrt2\,T\|H_\phi\|_{L^2}<\infty,\\
&\E_{\P'}\sup_{t\le T}|M_t^\phi|^2
\le4T\sum_{k\in\Gamma}\int_{|z|\le1}\|G_{k,z}^\phi\|_{L^2}^2\,\nu(\d z)
\le C_{\phi,\theta}T\int_{|z|\le1}z^2\,\nu(\d z)<\infty,\\
&\E_{\P'}\int_0^T\sum_{k\in\Gamma}\int_{|z|\le1}\bigl|\langle\omega_s,R_{k,z}^\phi\rangle\bigr|\,\nu(\d z)\,\d s
\le C_{\phi,\theta}T\int_{|z|\le1}z^2\,\nu(\d z)<\infty.
\end{aligned}
\]
Hence $B^\phi$ and $A^\phi$ have continuous paths, and $M^\phi$ is a square-integrable c\`adl\`ag martingale. We now pass to the limit term by term in \eqref{eq:approximate-equation-new-space} in probability in $L^1([0,T])$.

\medskip
\textbf{Step 1: Convergence of $\omega^N$.}
Since $\phi\in H^{1+\delta}(\T^2)$, the joint Skorokhod convergence gives
\begin{equation}\label{eq:pairing-convergence-identification}
\langle\omega^N,\phi\rangle\to\langle\omega,\phi\rangle\quad\P'\text{-a.s. in }D([0,T];\R).
\end{equation}
In particular, Proposition \ref{conD} implies
\begin{equation}\label{eq:initial-convergence-identification}
\bigl|\langle\omega_0^N-\omega_0,\phi\rangle\bigr|\to0\quad\P'\text{-a.s.}
\end{equation}
Moreover, by Proposition \ref{Skorokhod-interpolation}, $\P'$-a.s.,
\begin{equation}\label{eq:wn-identification-path-bound}
\sup_{N\ge1}\sup_{s\le T}\|\omega_s^N\|_{H^{-1-\delta}}+\sup_{s\le T}\|\omega_s\|_{H^{-1-\delta}}<\infty.
\end{equation}
By Proposition \ref{lem:preliminary-consequences-Skorokhod}, we obtain, $\P'$-a.s., as $N\to\infty$,
\[
\int_0^T\bigl|\langle\omega_s^N-\omega_s,\phi\rangle\bigr|\,\d s\le\|\phi\|_{H^{1+\delta}}\int_0^T\|\omega_s^N-\omega_s\|_{H^{-1-\delta}}\,\d s\to0.
\]

\medskip
\textbf{Step 2: Convergence of the nonlinear term.} 
We follow the idea in \cite[Section~2.4]{FL17} to approximate $H_\phi$ by smooth kernels: choose a symmetric cutoff $\chi_\varepsilon\in C^\infty(\T^2\times\T^2)$ with $0\leq\chi_\varepsilon\leq1$ such that
\[
\chi_\varepsilon(x,y)
=
\begin{cases}
0,
& |x-y|\leq\varepsilon,
\\[2mm]
\text{a smooth function taking values in }[0,1],
& \varepsilon<|x-y|<2\varepsilon,
\\[2mm]
1,
& |x-y|\geq2\varepsilon.
\end{cases}
\]
Define $H_\phi^\varepsilon:=\chi_\varepsilon H_\phi$. Then \(H_\phi^\varepsilon\) is smooth and symmetric and satisfies $H_\phi^\varepsilon(x,x)=0$. By \eqref{eq:ae-Hphi-Linfty},
\[
\|H_\phi\|_{L^\infty(\mathbb T^2\times\mathbb T^2)}
\leq C\|D^2\phi\|_{L^\infty(\mathbb T^2)}.
\]
Moreover, \(H_\phi-H_\phi^\varepsilon\) is supported in $\{(x,y):|x-y|\leq2\varepsilon\}$. Hence
\[
\|H_\phi-H_\phi^\varepsilon\|_{L^2(\mathbb T^2\times\mathbb T^2)}
\to 0
\quad\text{as }\varepsilon\to0.
\]

For every \(t\in[0,T]\), we decompose
\begin{equation}\label{eq:B-three-term-decomposition}
\begin{aligned}
B^{N,\phi}(t)-B^\phi(t)
&=\int_0^t\big\langle\omega^N(s)\otimes\omega^N(s),H_\phi-H_\phi^\varepsilon\big\rangle\,\mathrm{d}s
+\int_0^t\big\langle\omega(s)\otimes\omega(s),H_\phi^\varepsilon-H_\phi\big\rangle\,\mathrm{d}s\\
&\quad+\int_0^t\big\langle\omega^N(s)\otimes\omega^N(s)-\omega(s)\otimes\omega(s),H_\phi^\varepsilon\big\rangle\,\mathrm{d}s.
\end{aligned}
\end{equation}
By \eqref{eq:wn-quadratic-second-moment}, Lemma \ref{lem:white-noise-pairing-moments} and \eqref{eq:white-noise-law-every-time}, the Cauchy--Schwarz inequality gives
\begin{align}
\label{eq:B-first-tail-estimate}
\mathbb E_{\mathbb P'}\sup_{t\le T}\bigg|\int_0^t\big\langle\omega^N(s)\otimes\omega^N(s),H_\phi-H_\phi^\varepsilon\big\rangle\,\mathrm{d}s\bigg|
&\le\sqrt2\,T\|H_\phi-H_\phi^\varepsilon\|_{L^2},\\
\label{eq:B-third-tail-estimate}
\mathbb E_{\mathbb P'}\sup_{t\le T}\bigg|\int_0^t\big\langle\omega(s)\otimes\omega(s),H_\phi^\varepsilon-H_\phi\big\rangle\,\mathrm{d}s\bigg|
&\le\sqrt2\,T\|H_\phi-H_\phi^\varepsilon\|_{L^2}.
\end{align}
Next, for fixed $\varepsilon>0$, Sobolev duality for the smooth kernel $H_\phi^\varepsilon$, \eqref{eq:wn-identification-path-bound} and  Proposition \ref{lem:preliminary-consequences-Skorokhod} imply, $\mathbb P'$-a.s.,
\begin{equation}\label{eq:B-middle-term-convergence}
\begin{aligned}
\sup_{t\le T}\bigg|\int_0^t\big\langle\omega^N(s)\otimes\omega^N(s)-\omega(s)\otimes\omega(s),H_\phi^\varepsilon\big\rangle\,\mathrm{d}s\bigg|
&\le C_{\varepsilon,\phi}\sup_{s\le T}\bigl(\|\omega^N(s)\|_{H^{-1-\delta}}+\|\omega(s)\|_{H^{-1-\delta}}\bigr)\\
&\quad \times \int_0^T\|\omega^N(s)-\omega(s)\|_{H^{-1-\delta}}\,\mathrm{d}s\to0.
\end{aligned}
\end{equation}

By \eqref{eq:B-three-term-decomposition}--\eqref{eq:B-middle-term-convergence} and Markov's inequality, for every $\eta>0$,
\[
\limsup_{N\to\infty}\mathbb P'\Big(\sup_{t\le T}|B^{N,\phi}(t)-B^\phi(t)|>\eta\Big)
\le\frac{6\sqrt2\,T}{\eta}\|H_\phi-H_\phi^\varepsilon\|_{L^2}.
\]
Letting $\varepsilon\to0$ proves
\begin{equation}\label{eq:B-term-convergence-final}
\sup_{t\le T}|B^{N,\phi}(t)-B^\phi(t)|\to0\quad\text{in probability}.
\end{equation}

\medskip
\textbf{Step 3: Convergence of stochastic integrals.}
Fix $k\in\Gamma$ and denote the $k$th summands of $M^{N,\phi}$ and $M^\phi$ by $M^{N,k}$ and $M^k$, respectively. We compare these integrals by truncating the small jumps. Fix $\rho\in(0,1)$ such that $\nu(\{z:|z|=\rho\})=0$; then $Z^k$ has no jumps of absolute size $\rho$ $\P'$-a.s. on $[0,T]$. Define
\[
\begin{aligned}
M_\rho^{N,k}(t)&:=\int_0^t\!\int_{\rho<|z|\le1}\langle\omega_{s-}^N,G_{k,z}^\phi\rangle\,\widetilde N_k^N(\d z,\d s),\\
M_\rho^k(t)&:=\int_0^t\!\int_{\rho<|z|\le1}\langle\omega_{s-},G_{k,z}^\phi\rangle\,\widetilde N_k(\d z,\d s).
\end{aligned}
\]
We first show that $M_\rho^{N,k}\to M_\rho^k$ $\P'$-a.s. in $D([0,T];\R)$. Let 
  $$\tau_1^N<\cdots<\tau_{J_N}^N\quad \mbox{and} \quad \tau_1<\cdots<\tau_J$$ 
be the jump times in $(0,T]$ of $Z^{N,k}$ and $Z^k$, respectively, whose absolute jump sizes are greater than $\rho$, and set 
  $$z_j^N:=\Delta Z_{\tau_j^N}^{N,k}, \quad 1\le j\le J_N; \quad z_j:=\Delta Z_{\tau_j}^k, \quad 1\le j\le J.$$ 
Since $\nu(\{z:\rho<|z|\le1\})<\infty$, $J_N$ and $J$ are $\P'$-a.s. finite, and
\[
\begin{aligned}
M_\rho^{N,k}(t)&=\sum_{j=1}^{J_N}\bigl\langle\omega_{\tau_j^N-}^N,G_{k,z_j^N}^\phi\bigr\rangle\,\mathbf1_{\{\tau_j^N\le t\}}-\int_0^t\!\int_{\rho<|z|\le1}\langle\omega_s^N,G_{k,z}^\phi\rangle\,\nu(\d z)\,\d s,\\
M_\rho^k(t)&=\sum_{j=1}^J\bigl\langle\omega_{\tau_j-},G_{k,z_j}^\phi\bigr\rangle\,\mathbf1_{\{\tau_j\le t\}}-\int_0^t\!\int_{\rho<|z|\le1}\langle\omega_s,G_{k,z}^\phi\rangle\,\nu(\d z)\,\d s.
\end{aligned}
\]
For $\P'$-a.e.\ $\omega'\in\Omega'$, let $\lambda_N=\lambda_N(\omega')$ be the time changes realizing the joint Skorokhod convergence. Thus, as $N\to\infty$,
\begin{equation}\label{eq:wn-identification-time-changes}
\sup_{t\le T}|\lambda_N(t)-t|+\sup_{t\le T}\|\omega_{\lambda_N(t)}^N-\omega_t\|_{H^{-1-\delta}}+\sup_{t\le T}|Z_{\lambda_N(t)}^N-Z_t|\to0.
\end{equation}
For $t\in[0,T]$, we have
\begin{equation}\label{eq:wn-truncated-martingale-difference}
\begin{aligned}
M_\rho^{N,k}(\lambda_N(t))-M_\rho^k(t)
&=I_N(t)-\int_0^{\lambda_N(t)}\!\int_{\rho<|z|\le1}\langle\omega_s^N-\omega_s,G_{k,z}^\phi\rangle\,\nu(\d z)\,\d s\\
&\quad-\int_t^{\lambda_N(t)}\!\int_{\rho<|z|\le1}\langle\omega_s,G_{k,z}^\phi\rangle\,\nu(\d z)\,\d s,
\end{aligned}
\end{equation}
where
\[
\begin{aligned}
I_N(t)
&:=\sum_{j=1}^{J_N}\bigl\langle\omega_{\tau_j^N-}^N,G_{k,z_j^N}^\phi\bigr\rangle\,\mathbf1_{\{\tau_j^N\le\lambda_N(t)\}}-\sum_{j=1}^J\bigl\langle\omega_{\tau_j-},G_{k,z_j}^\phi\bigr\rangle\,\mathbf1_{\{\tau_j\le t\}}.
\end{aligned}
\]
Applying Lemma \ref{lem-jump-matching} to $(\omega^N,Z^{N,k})$, we obtain, $\P'$-a.s. for all sufficiently large $N$,
\[
J_N=J,\quad\tau_j^N=\lambda_N(\tau_j),\quad j=1,\ldots,J.
\]
Since $\lambda_N$ is strictly increasing, $\mathbf1_{\{\tau_j^N\le\lambda_N(t)\}}=\mathbf1_{\{\tau_j\le t\}}$. Hence, for these $N$,
\[
\begin{aligned}
I_N(t)
&=\sum_{j=1}^J\bigl\langle\omega_{\tau_j^N-}^N,G_{k,z_j^N}^\phi-G_{k,z_j}^\phi\bigr\rangle\,\mathbf1_{\{\tau_j\le t\}}+\sum_{j=1}^J\bigl\langle\omega_{\tau_j^N-}^N-\omega_{\tau_j-},G_{k,z_j}^\phi\bigr\rangle\,\mathbf1_{\{\tau_j\le t\}}.
\end{aligned}
\]
Taking left limits in \eqref{eq:wn-identification-time-changes} and comparing the jump sizes yield
\[
\begin{aligned}
\big\|\omega_{\tau_j^N-}^N-\omega_{\tau_j-} \big\|_{H^{-1-\delta}}&\le\sup_{s\le T}\|\omega_{\lambda_N(s)}^N-\omega_s\|_{H^{-1-\delta}}\to0,\\
|z_j^N-z_j|&\le2\sup_{s\le T} \big|Z_{\lambda_N(s)}^{N,k}-Z_s^k \big|\to0.
\end{aligned}
\]
By \eqref{eq:fixed-marcus-map-explicit} and the smoothness of $\phi$, the map $z\mapsto G_{k,z}^\phi$ is continuous from $[-1,1]$ into $H^{1+\delta}$. Thus Sobolev duality, \eqref{eq:wn-identification-path-bound} and the above estimates imply that, $\P'$-a.s.,
\begin{equation*}
\sup_{t\le T}|I_N(t)|
\le\sum_{j=1}^J \big\| \omega_{\tau_j^N-}^N \big\|_{H^{-1-\delta}}\,\bigl\|G_{k,z_j^N}^\phi-G_{k,z_j}^\phi\bigr\|_{H^{1+\delta}}+\sum_{j=1}^J \big\| \omega_{\tau_j^N-}^N-\omega_{\tau_j-} \big\|_{H^{-1-\delta}}\,\bigl\|G_{k,z_j}^\phi\bigr\|_{H^{1+\delta}}\to0,
\end{equation*}
since $J<\infty$.

Now we return to \eqref{eq:wn-truncated-martingale-difference}. Since
\[
\int_{\rho<|z|\le1}\|G_{k,z}^\phi\|_{H^{1+\delta}}\,\nu(\d z)\le C_\rho<\infty,
\]
where $C_\rho$ is independent of $N$, Sobolev duality gives, $\P'$-a.s.,
\[
\begin{aligned}
\sup_{t\le T}\bigl|M_\rho^{N,k}(\lambda_N(t))-M_\rho^k(t)\bigr|
&\le\sup_{t\le T}|I_N(t)|+C_\rho\int_0^T\|\omega_s^N-\omega_s\|_{H^{-1-\delta}}\,\d s\\
&\quad+C_\rho\sup_{s\le T}\|\omega_s\|_{H^{-1-\delta}}\sup_{t\le T}|\lambda_N(t)-t|\to0.
\end{aligned}
\]
Here the convergence follows from Proposition \ref{lem:preliminary-consequences-Skorokhod}\textup{(i)}, \eqref{eq:wn-identification-path-bound}, \eqref{eq:wn-identification-time-changes} and the preceding estimate for $I_N$. By Proposition \ref{conD}, $\P'$-a.s.,
\begin{equation}\label{eq:wn-truncated-martingale-convergence}
d_{J_1}(M_\rho^{N,k},M_\rho^k)\to0\quad \text{as } N\to \infty.
\end{equation}

We next remove the truncation. By Doob's inequality, the compensated-Poisson isometry, \eqref{eq:wn-linear-second-moment}, Lemma \ref{lem:white-noise-pairing-moments} and \eqref{eq:wn-G-R-test-bounds},
\begin{equation*}
\begin{aligned}
&\sup_{N\ge1}\E_{\P'}\sup_{t\le T}\bigl|M^{N,k}(t)-M_\rho^{N,k}(t)\bigr|^2+\E_{\P'}\sup_{t\le T}\bigl|M^k(t)-M_\rho^k(t)\bigr|^2\\
&\quad\le CT\int_{|z|\le\rho}\|G_{k,z}^\phi\|_{L^2}^2\,\nu(\d z)\le CT\int_{|z|\le\rho}z^2\,\nu(\d z),
\end{aligned}
\end{equation*}
where $C$ is independent of $N$ and $\rho$. The triangle inequality and Markov's inequality give, for every $\varepsilon>0$,
\[
\begin{aligned}
\P'\bigl(d_{J_1}(M^{N,k},M^k)>\varepsilon\bigr)
&\le\P'\bigl(d_{J_1}(M_\rho^{N,k},M_\rho^k)>\varepsilon/3\bigr)\\
&\quad+\frac9{\varepsilon^2}\biggl(\E_{\P'}\sup_{t\le T}\bigl|M^{N,k}(t)-M_\rho^{N,k}(t)\bigr|^2+\E_{\P'}\sup_{t\le T}\bigl|M^k(t)-M_\rho^k(t)\bigr|^2\biggr)\\
&\le\P'\bigl(d_{J_1}(M_\rho^{N,k},M_\rho^k)>\varepsilon/3\bigr)+\frac{CT}{\varepsilon^2}\int_{|z|\le\rho}z^2\,\nu(\d z).
\end{aligned}
\]
For fixed $\rho$, \eqref{eq:wn-truncated-martingale-convergence} yields
\[
\limsup_{N\to\infty}\P'\bigl(d_{J_1}(M^{N,k},M^k)>\varepsilon\bigr)\le\frac{CT}{\varepsilon^2}\int_{|z|\le\rho}z^2\,\nu(\d z).
\]
Since $\int_{|z|\le1}z^2\,\nu(\d z)<\infty$, the integral on the right tends to zero as $\rho\to0$. Letting $\rho\to0$ through values satisfying $\nu(\{z:|z|=\rho\})=0$, we obtain
\[
M^{N,k}\to M^k\quad\text{in probability in }D([0,T];\R)\text{ with the }J_1\text{ topology}.
\]
By Proposition \ref{Skorokhod-interpolation}, we also have $M^{N,k}\to M^k$ in probability in $L^1([0,T])$. Using finiteness of $k\in \Gamma$, we obtain
\begin{equation}\label{eq:M-term-convergence-final}
\begin{aligned}
\int_0^T|M^{N,\phi}(t)-M^\phi(t)|\,\d t&\le\sum_{k\in\Gamma}\int_0^T|M^{N,k}(t)-M^k(t)|\,\d t\to0
\end{aligned}
\end{equation}
in probability as $N\to \infty$.

\medskip
\textbf{Step 4: Convergence of the L\'evy correction term.}
We want to show that $A^{N,\phi}$ converges to $A^\phi$. For every $k\in\Gamma$ and $|z|\le1$, the function $R_{k,z}^\phi$ is smooth. By \eqref{eq:omega-pointwise-ae-time}, $\P'$-a.s. for a.e.\ $s\in[0,T]$,
\[
\langle\omega_s^N-\omega_s,R_{k,z}^\phi\rangle\to0.
\]
Moreover, \eqref{eq:wn-linear-second-moment}, Lemma \ref{lem:white-noise-pairing-moments} and \eqref{eq:white-noise-law-every-time} give
\[
\sup_{N\ge1}\E_{\P'}\bigl|\langle\omega_s^N-\omega_s,R_{k,z}^\phi\rangle\bigr|^2\le4\|R_{k,z}^\phi\|_{L^2}^2.
\]
Fubini's theorem and uniform integrability therefore yield
\[
\E_{\P'}\bigl|\langle\omega_s^N-\omega_s,R_{k,z}^\phi\rangle\bigr|\to0\quad\text{for a.e. }s\in[0,T].
\]
Again by the Cauchy--Schwarz inequality and \eqref{eq:wn-G-R-test-bounds},
\[
\E_{\P'}\bigl|\langle\omega_s^N-\omega_s,R_{k,z}^\phi\rangle\bigr|\le2\|R_{k,z}^\phi\|_{L^2}\le C_\phi\theta_k^2z^2.
\]
Since $\Gamma$ is finite and $\int_{|z|\le1}z^2\,\nu(\d z)<\infty$, dominated convergence implies
\begin{equation}\label{eq:Levy-compensation-convergence}
\E_{\P'}\sup_{t\le T}|A_t^{N,\phi}-A_t^\phi|\le\sum_{k\in\Gamma}\int_0^T\!\int_{|z|\le1}\E_{\P'}\bigl|\langle\omega_s^N-\omega_s,R_{k,z}^\phi\rangle\bigr|\,\nu(\d z)\,\d s\to0.
\end{equation}

\medskip
\textbf{Step 5: Passage to the limit.}
Combining Step~1 with \eqref{eq:B-term-convergence-final}, \eqref{eq:M-term-convergence-final} and \eqref{eq:Levy-compensation-convergence}, we can pass to the limit in \eqref{eq:approximate-equation-new-space} in probability in $L^1([0,T])$. Thus, $\P'$-a.s. for a.e.\ $t\in[0,T]$,
\begin{equation}\label{eq:limiting-Marcus-weak-equation}
\begin{aligned}
\langle\omega_t,\phi\rangle
&=\langle\omega_0,\phi\rangle+\int_0^t\langle\omega_s\otimes\omega_s,H_\phi\rangle\,\d s+\sum_{k\in\Gamma}\int_0^t\!\int_{|z|\le1}\bigl\langle\omega_{s-},\phi\bigl(\varphi_{z\theta_k}^k\bigr)-\phi\bigr\rangle\,\widetilde N_k(\d z,\d s)\\
&\quad+\sum_{k\in\Gamma}\int_0^t\!\int_{|z|\le1}\bigl\langle\omega_s,\phi\bigl(\varphi_{z\theta_k}^k\bigr)-\phi-z\theta_k\sigma_k\cdot\nabla\phi\bigr\rangle\,\nu(\d z)\,\d s.
\end{aligned}
\end{equation}
The right continuity of both sides extends this identity to every $t<T$. At $t=T$, Proposition \ref{conD}, \eqref{eq:pairing-convergence-identification}, \eqref{eq:initial-convergence-identification}, \eqref{eq:B-term-convergence-final}, \eqref{eq:M-term-convergence-final} and \eqref{eq:Levy-compensation-convergence} give convergence of every term in probability. Hence \eqref{eq:limiting-Marcus-weak-equation} also holds at $T$, which completes the proof.
\end{proof}

\begin{proof}[Proof of Theorem \ref{thm:intro-white-noise-existence}]
By Proposition \ref{lem:preliminary-consequences-Skorokhod}, $\mathcal L_{\P'}(\omega_t)=\mu$ for every $t\in[0,T]$. Lemma \ref{prop:preservation-levy-structure} and Proposition \ref{prop:identification-limiting-Marcus-equation} show that $\omega$ satisfies \eqref{eq:fixed-noise-weak-formulation} with some limit driving L\'evy processes $(Z^k)_{k\in\Gamma}$. Hence $\omega$ is a stationary white-noise solution in the sense of Definition \ref{def:stationary-white-noise-solution}.  This completes the proof.
\end{proof}

\section{Scaling limit}
\label{sec:scaling-limit}
Throughout this section, $n$ denotes the scaling parameter in Assumption \ref{ass:scaling-theta}. Recall that we consider a sequence of stochastic 2D Euler equations \eqref{eq:fixed-noise-euler}, with $\theta$ replaced by $\theta^n$, where the coefficients $\{\theta^n\}_{n\ge1}\subset\ell^2(\Z_0^2)$ satisfy Assumption \ref{ass:scaling-theta}. For each $n\ge1$, let $\Gamma_n:=\{k\in\Z_0^2:\theta_k^n\ne0\}$ be the support of $\theta^n$. According to Theorem \ref{thm:intro-white-noise-existence}, the corresponding equation admits a stationary white-noise solution $\omega^n$, driven by independent L\'evy processes $\{Z^{n,k}\}_{k\in\Gamma_n}$ defined as in \eqref{eq:levy-small-jump-processes} using the same intensity measure $\nu$. These solutions may be defined on different probability spaces, but for simplicity of notation we do not distinguish $\Omega$, $\P$ and
$\E$.

By Definition \ref{def:stationary-white-noise-solution}, for each $n\ge1$ and $\phi\in C^\infty(\T^2)$, $\P$-a.s. for all
$t\in[0,T]$,
\begin{equation}\label{eq:sc-weak-formulation}
\begin{aligned}
\langle\omega_t^n,\phi\rangle
&=\langle\omega_0^n,\phi\rangle+\int_0^t\langle\omega_s^n\otimes\omega_s^n,H_\phi\rangle\,\d s+\sum_{k\in\Gamma_n}\int_0^t\!\int_{|z|\le1}\bigl\langle\omega_{s-}^n,\phi\bigl(\varphi_{z\theta_k^n}^k\bigr)-\phi\bigr\rangle\,\widetilde N_k^n(\d z,\d s)\\
&\quad+\sum_{k\in\Gamma_n}\int_0^t\!\int_{|z|\le1}\bigl\langle\omega_s^n,\phi\bigl(\varphi_{z\theta_k^n}^k\bigr)-\phi-z\theta_k^n\sigma_k\cdot\nabla\phi\bigr\rangle\,\nu(\d z)\,\d s,
\end{aligned}
\end{equation}
where $\widetilde N_k^n$ is the compensated jump measure of
$Z^{n,k}$. Since $\omega^n$ is a stationary white-noise solution, we have
\begin{equation*}
\mathcal L(\omega_t^n)=\mu,\quad n\ge1,\quad t\in[0,T].
\end{equation*}
Thus Lemma \ref{lem:white-noise-pairing-moments} gives, for every $p\ge1$,
\begin{equation}\label{eq:sc-white-noise-pairing-moments}
\begin{aligned}
\sup_{n\ge1}\sup_{s\le T}\bigl(\E|\langle\omega_s^n,g\rangle|^{2p}\bigr)^{1/p}
&\le C_p\|g\|_{L^2}^2,\\
\sup_{n\ge1}\sup_{s\le T}\bigl(\E|\langle\omega_s^n\otimes\omega_s^n,F\rangle|^{2p}\bigr)^{1/p}
&\le C_p\|F\|_{L^2}^2,
\end{aligned}
\end{equation}
where $g\in L^2(\T^2)$ and $F$ is a symmetric function in $L^2(\T^2\times\T^2)$. The term $\langle\omega^n_s\otimes\omega^n_s, H_\phi\rangle$ in \eqref{eq:sc-weak-formulation} is understood as in Subsection \ref{subs-marcus-solution-concepts}.

\subsection{Uniform estimates and tightness}
\label{subsec:sc-tightness}

Following the methodology of Section \ref{sec:white-noise-existence}, we can derive in a similar way uniform estimates and tightness results for the sequence of solutions $\{\omega^n\}_{n\ge1}$. First, we give a uniform estimate.

\begin{proposition}[Uniform negative Sobolev estimate]
\label{prop:sc-uniform-H-minus-a}
For every $a>1$, there exists $C_{a,T}<\infty$, independent of $n$, such that
\begin{equation}\label{eq:sc-uniform-H-minus-a}
\sup_{n\ge1}\E\sup_{t\le T}
\|\omega_t^n\|_{H^{-a}}^2
\le C_{a,T}.
\end{equation}
\end{proposition}
\begin{proof}
Fix $a>1$ and choose
\[
q=q(a)>\max\bigg\{2,\frac{2}{a-1}\bigg\}.
\]
We follow the proof of Theorem~\ref{thm:wn-uniform-H-minus-a} with $\theta$ and $\Gamma$ replaced by $\theta^n$ and $\Gamma_n$, respectively. For the linear and quadratic pairings, we use \eqref{eq:sc-white-noise-pairing-moments} in place of \eqref{eq:wn-linear-Lq-moment} and \eqref{eq:wn-quadratic-Lq-moment}, while the estimates \eqref{eq:wn-Heell-Linfty}, \eqref{eq:wn-G-q-sum} and \eqref{eq:wn-R-sum} still hold. 

With these estimates and the normalization $\|\theta^n\|_{\ell^2}=1$, the arguments in Step~1 of the proof of Theorem \ref{thm:wn-uniform-H-minus-a} yield the following bound on every deterministic interval $[r,r+h]\subset[0,T]$:
\begin{equation}\label{eq:sc-Fourier-short-time-increment}
\E\sup_{r\le t\le r+h}|\langle\omega_t^n-\omega_r^n,e_l\rangle|^q
\le C_q\Big[
(h\langle l\rangle^2)^q
+(h\langle l\rangle^2)^{q/2}
+h\langle l\rangle^2
\Big].
\end{equation}
The constant is independent of $n$, $l$ and $\Gamma_n$. Moreover, \eqref{eq:sc-white-noise-pairing-moments} gives
\begin{equation}\label{eq:sc-Fourier-pointwise-moment}
\sup_{n\ge1}\sup_{t\le T}
\E|\langle\omega_t^n,e_l\rangle|^q
\le C_q.
\end{equation}

Using \eqref{eq:sc-Fourier-short-time-increment} and \eqref{eq:sc-Fourier-pointwise-moment} on the time partition satisfying \eqref{m_ell}, we repeat the arguments leading to \eqref{eq:wn-Fourier-grid-maximum} and \eqref{eq:wn-Fourier-grid-oscillation} to obtain
\[
\begin{aligned}
\sup_{n\ge1}\E\sup_{t\le T}
|\langle\omega_t^n,e_l\rangle|^2
&\le 2\bigg(
\sum_{j=0}^{m_l}\sup_{n\ge1}
\E|\langle\omega_{t_j^l}^n,e_l\rangle|^q
\bigg)^{2/q}+2\bigg(
\sum_{j=0}^{m_l-1}\sup_{n\ge1}\E
\sup_{t_j^l\le t\le t_{j+1}^l}
|\langle\omega_t^n-\omega_{t_j^l}^n,e_l\rangle|^q
\bigg)^{2/q}\\
&\le C_q(m_l+1)^{2/q}
\le C_{q,T}\langle l\rangle^{4/q}.
\end{aligned}
\]
Taking $\phi=1$ in \eqref{eq:sc-weak-formulation}, we obtain, $\P$-a.s. for all $t\in[0,T]$,
$\langle\omega_t^n,1\rangle=\langle\omega_0^n,1\rangle$.
Since $\omega_0^n$ has law $\mu$,
$\E|\langle\omega_0^n,1\rangle|^2=1$.
Finally, summing over the Fourier modes yields
\[
\begin{aligned}
\sup_{n\ge1}\E\sup_{t\le T}
\|\omega_t^n\|_{H^{-a}}^2
&\le1+\sum_{l\in\Z_0^2}\langle l\rangle^{-2a}
\sup_{n\ge1}\E\sup_{t\le T}
|\langle\omega_t^n,e_l\rangle|^2
\le1+C_{q,T}\sum_{l\in\Z_0^2}
\langle l\rangle^{-2a+4/q}<\infty,
\end{aligned}
\]
which proves \eqref{eq:sc-uniform-H-minus-a}.
\end{proof}

We now verify Aldous' condition for $\{\omega^n\}_{n\ge1}$ using the estimates established in Proposition \ref{prop:sc-uniform-H-minus-a}.

\begin{proposition}
\label{prop:sc-aldous-H-minus-beta}
For every  $\delta>0$, the sequence $\{\omega^n\}_{n\ge1}$ satisfies Aldous' condition in $H^{-1-\delta}(\T^2)$.
\end{proposition}
\begin{proof}
Fix $\beta>3$ and $h>0$, and let $\{\tau_n\}_{n\ge1}$ be a sequence of $(\mathcal F_t)$-stopping times with $0\le\tau_n\le T$. For $l\in\Z_0^2$, substituting $\phi=e_l$ in \eqref{eq:sc-weak-formulation} gives
\begin{equation*}
\begin{aligned}
\big\langle
\omega_{(\tau_n+h)\wedge T}^n-\omega_{\tau_n}^n,e_l
\big\rangle
&=\int_{\tau_n}^{(\tau_n+h)\wedge T}
\langle\omega_s^n\otimes\omega_s^n,H_{e_l}\rangle\,\d s\\
&\quad+\sum_{k\in\Gamma_n}
\int_{\tau_n}^{(\tau_n+h)\wedge T}\!\int_{|z|\le1}
\big\langle
\omega_{s-}^n,
e_l\bigl(\varphi_{z\theta_k^n}^k\bigr)-e_l
\big\rangle\,\widetilde N_k^n(\d z,\d s)\\
&\quad+\sum_{k\in\Gamma_n}
\int_{\tau_n}^{(\tau_n+h)\wedge T}\!\int_{|z|\le1}
\big\langle
\omega_s^n,
e_l\bigl(\varphi_{z\theta_k^n}^k\bigr)-e_l
-z\theta_k^n\sigma_k\cdot\nabla e_l
\big\rangle\,\nu(\d z)\,\d s.
\end{aligned}
\end{equation*}
Denote the three terms on the right-hand side by $I^n_1$, $I^n_2$ and $I^n_3$, respectively.

We estimate these terms as in Steps~1--3 of the proof of Proposition \ref{prop:aldous-in-Hminusbeta}, with $\theta$ and $\Gamma$ replaced by $\theta^n$ and $\Gamma_n$. The linear moment bounds in \eqref{eq:wn-linear-Lq-moment} with $q=2,4$ and the quadratic second-moment bound in \eqref{eq:wn-quadratic-second-moment} are replaced by \eqref{eq:sc-white-noise-pairing-moments}. The kernel estimates \eqref{eq:wn-Heell-Linfty}, \eqref{eq:wn-G-q-sum} and \eqref{eq:wn-R-sum} remain valid under this replacement. Thus we obtain
\[
\begin{aligned}
\E|I^n_1|^2
&\le CTh\langle l\rangle^4,\\
\E|I^n_3|^2
&\le CTh\|\theta^n\|_{\ell^2}^4\langle l\rangle^4,\\
\E|I^n_2|^2
&\le CT^{1/2}h^{1/2}
\|\theta^n\|_{\ell^2}^2\langle l\rangle^2.
\end{aligned}
\]
Since $\|\theta^n\|_{\ell^2}=1$ by Assumption \ref{ass:scaling-theta}, the preceding estimates give
\[
\E\big|\big\langle \omega_{(\tau_n+h)\wedge T}^n-\omega_{\tau_n}^n,e_l\big\rangle\big|^2
\le C_T\bigl(h\langle l\rangle^4+h^{1/2}\langle l\rangle^2\bigr),
\]
where $C_T$ is independent of $n$, $l$, $\Gamma_n$ and the stopping times. For $\beta>3$, multiplying both sides by $\langle l\rangle^{-2\beta}$ and summing over $l\in\Z_0^2$, we arrive at
\begin{equation*}
\sup_{n\ge1}\E
\|\omega_{(\tau_n+h)\wedge T}^n-\omega_{\tau_n}^n\|_{H^{-\beta}}^2
\le C_{T,\beta}(h+h^{1/2}).
\end{equation*}
For any $\delta>0$, the interpolation argument in Step~5 of the proof of Proposition~\ref{prop:aldous-in-Hminusbeta} applies with $\beta>\max\{3,1+\delta\}$ and $\alpha:=(\delta/2)/(\beta-1-\delta/2)\in(0,1)$. Combining the last estimate with \eqref{eq:sc-uniform-H-minus-a} for $a=1+\delta/2$ therefore yields
\begin{equation*}
\sup_{n\ge1}\E
\|\omega_{(\tau_n+h)\wedge T}^n-\omega_{\tau_n}^n\|_{H^{-1-\delta}}^2
\le C_{T,\delta,\beta}(h+h^{1/2})^\alpha.
\end{equation*}
Both bounds tend to zero as $h\to0$ uniformly in the stopping times, so Markov's inequality applied to the latter gives Aldous' condition in $H^{-1-\delta}$.
\end{proof}

Since $\Gamma_n$ may vary with $n$, we place the driving processes in a common space by extending each family $\{Z^{n,k}\}_{k\in\Gamma_n}$ to all $k\in\Z_0^2$ when necessary. The additional coordinates are independent copies of \eqref{eq:levy-small-jump-processes}, independent also of the original probability space, and the filtration is enlarged accordingly. As $\theta_k^n=0$ for $k\notin\Gamma_n$, the weak formulation \eqref{eq:sc-weak-formulation} and the preceding estimates remain valid on the enlarged space. For $\delta>0$, we write
\[
Z^n:=(Z^{n,k})_{k\in\Z_0^2},\quad
\mathcal Y_\delta:=D\bigl([0,T];H^{-1-\delta}(\T^2)\times\R^{\Z_0^2}\bigr).
\]
Here $\mathcal Y_\delta$ carries the joint $J_1$ topology, and for a fixed enumeration $\Z_0^2=\{k_j:j\ge1\}$, the product metric on $\R^{\Z_0^2}$ is given by
\[
\rho_\infty(z,z')
:=\sum_{j\ge1}2^{-j}\bigl(1\wedge|z_{k_j}-z'_{k_j}|\bigr).
\]

\begin{theorem}
\label{thm:sc-tightness}
For every $\delta>0$, the joint laws of $\{(\omega^n,Z^n)\}_{n\ge1}$ are tight in $\mathcal Y_\delta$, and hence the laws of $\{\omega^n\}_{n\ge1}$ are tight in $D([0,T];H^{-1-\delta}(\T^2))$.
\end{theorem}

\begin{proof}
We follow the proof of Theorem \ref{prop:joint-tightness-omega-Z}. By \eqref{eq:sc-uniform-H-minus-a} with $a=1+\delta/2$ and Markov's inequality,
$$
\sup_{n\ge1}\P\bigg(
\sup_{t\le T}\|\omega_t^n\|_{H^{-1-\delta/2}}>R
\bigg)
\le\frac{C_{\delta,T}}{R^2}\to0
\quad\text{as }R\to\infty.
$$
For every $k\in\Z_0^2$, Doob's inequality and the compensated-Poisson isometry give
$$
\sup_{n\ge1}\E\sup_{t\le T}\big|Z_t^{n,k}\big|^2
\le4T\int_{|z|\le1}z^2\,\nu(\d z).
$$
Thus, for every $\varepsilon>0$, we can choose $R_j>0$ such that
$$
\sup_{n\ge1}\P\bigg(
\sup_{t\le T}|Z_t^{n,k_j}|>R_j
\bigg)\le\varepsilon2^{-j}.
$$
The set $\prod_{j\ge1}[-R_j,R_j]$ is compact in the product metric. Summing the exceptional probabilities and using the compact embedding $H^{-1-\delta/2}(\T^2)\Subset H^{-1-\delta}(\T^2)$, we obtain condition \textup{(1)} of Proposition \ref{prop:aldous-tightness} for the joint processes $(\omega^n,Z^n)$.

We next verify Aldous' condition for the joint process. For the same stopping time $0\le\tau_n\le T$ and every $h>0$, the stopped compensated-Poisson isometry gives
$$
\E\big|Z_{(\tau_n+h)\wedge T}^{n,k}
-Z_{\tau_n}^{n,k}\big|^2
\le h\int_{|z|\le1}z^2\,\nu(\d z).
$$
Proposition \ref{prop:sc-aldous-H-minus-beta} and this estimate imply Aldous' condition for the joint processes. The sum over $j>J$ in $\rho_\infty$ is bounded by $2^{-J}$, uniformly in $n$ and time. Letting first $h\to0$ and then $J\to\infty$ proves Aldous' condition in the joint state space. Proposition \ref{prop:aldous-tightness} completes the proof.
\end{proof}

By Prokhorov's theorem, there exist a subsequence, not relabeled for simplicity of notation, and a probability measure $Q$ on $\mathcal Y_\delta$ such that
\begin{equation*}
\mathcal L(\omega^n,Z^n)\rightharpoonup Q.
\end{equation*}
An application of Skorokhod's representation theorem yields a new probability space $(\overline\Omega,\overline{\mathcal F},\overline\P)$ supporting processes $(\bar\omega^n,\bar Z^n)$ and $(\bar\omega,\bar Z)$ such that
\begin{enumerate}
\item[(1)]
$\mathcal L_{\overline\P}(\bar\omega^n,\bar Z^n)
=\mathcal L(\omega^n,Z^n)$ for every $n\ge1$, and
$\mathcal L_{\overline\P}(\bar\omega,\bar Z)=Q$;
\item[(2)]
$\overline\P$-a.s.,
$(\bar\omega^n,\bar Z^n)\to(\bar\omega,\bar Z)$
in $\mathcal Y_\delta$.
\end{enumerate}
By Proposition \ref{Skorokhod-interpolation} and the same argument as in Proposition \ref{lem:preliminary-consequences-Skorokhod}, $\forall\, p\ge 1$,
\begin{equation}\label{eq:sc-L1-time-convergence}
\int_0^T
\|\bar\omega_s^n-\bar\omega_s\|_{H^{-1-\delta}}^p \,\d s
\to0
\quad\overline\P\text{-a.s.},
\end{equation}
and
\begin{equation}\label{eq:sc-white-noise-marginal-laws}
\mathcal L_{\overline\P}(\bar\omega_t^n)
=\mathcal L_{\overline\P}(\bar\omega_t)=\mu,
\quad n\ge1,\quad t\in[0,T].
\end{equation}

For each $n$, we use the completed, right-continuous natural filtration of $(\bar\omega^n,\bar Z^n)$. Equality of joint laws preserves independence of future noise increments from the past of this pair, as in Lemma \ref{prop:preservation-levy-structure}. If $\bar N_k^n$ denotes the jump measure of $\bar Z^{n,k}$, then
\[
\widetilde{\bar N}_k^n(\d z,\d s)
:=\bar N_k^n(\d z,\d s)-\nu(\d z)\,\d s,
\quad 0<|z|\le1,
\]
is its compensated jump measure.

Thanks to the equality in law in item (1), the weak formulation \eqref{eq:sc-weak-formulation} transfers to the present setting; consequently, for each $n\ge1$ and $\phi\in C^\infty(\T^2)$, $\overline\P$-a.s. for all $t\in[0,T]$,
\begin{equation}\label{eq:sc-copied-weak-formulation}
\begin{aligned}
\langle\bar\omega_t^n,\phi\rangle
&=\langle\bar\omega_0^n,\phi\rangle
+\int_0^t
\langle\bar\omega_s^n\otimes\bar\omega_s^n,H_\phi\rangle\,\d s+\sum_{k\in\Gamma_n}\int_0^t\!\int_{|z|\le1}
\big\langle\bar\omega_{s-}^n,
\phi\bigl(\varphi_{z\theta_k^n}^k\bigr)-\phi
\big\rangle\,\widetilde{\bar N}_k^n(\d z,\d s)\\
&\quad+\sum_{k\in\Gamma_n}\int_0^t\!\int_{|z|\le1}
\big\langle\bar\omega_s^n,
\phi\bigl(\varphi_{z\theta_k^n}^k\bigr)-\phi
-z\theta_k^n\sigma_k\cdot\nabla\phi
\big\rangle\,\nu(\d z)\,\d s.
\end{aligned}
\end{equation}
Denote the three integral terms on the right-hand side by $\bar B_t^{n,\phi}$, $\bar M_t^{n,\phi}$ and $\bar A_t^{n,\phi}$, respectively.

\subsection{Identification of the limit}\label{subs-identif-limit}

For $k\in\Gamma_n$ and $|z|\le1$, denote the test-function increment and its remainder after subtracting the linear part by
\[
\begin{aligned}
G_{k,z}^{n,\phi}
:=\phi\bigl(\varphi_{z\theta_k^n}^k\bigr)-\phi,\quad
R_{k,z}^{n,\phi}
:=G_{k,z}^{n,\phi}-z\theta_k^n\sigma_k\cdot\nabla\phi.
\end{aligned}
\]

We now identify the limits of the three integral terms in \eqref{eq:sc-copied-weak-formulation}. All processes below are defined on $(\overline\Omega,\overline{\mathcal F},\overline\P)$.

\begin{lemma}\label{prop:sc-nonlinear-convergence}
For every $\phi\in C^\infty(\T^2)$, denote
\[
\bar B_t^\phi:=\int_0^t
\langle\bar\omega_s\otimes\bar\omega_s,H_\phi\rangle\,\d s.
\]
Then
\begin{equation}\label{eq:sc-nonlinear-convergence}
\overline\E\sup_{t\le T}
\big|\bar B_t^{n,\phi}-\bar B_t^\phi\big|\to0.
\end{equation}
\end{lemma}

\begin{proof}
Fix $0<\varepsilon<1/2$, and let $H_\phi^\varepsilon$ be the smooth kernel defined in Step~2 of the proof of Proposition \ref{prop:identification-limiting-Marcus-equation}. Using the estimates \eqref{eq:sc-white-noise-pairing-moments} and Sobolev duality for the smooth kernel $H_\phi^\varepsilon$, we obtain
\[
\begin{aligned}
\overline\E\sup_{t\le T}
\big|\bar B_t^{n,\phi}-\bar B_t^\phi\big|
&\le C T
\|H_\phi-H_\phi^\varepsilon\|_{L^2}+C_{\phi,\varepsilon}\overline\E\int_0^T
\bigl(\|\bar\omega_s^n\|_{H^{-1-\delta}}
+\|\bar\omega_s\|_{H^{-1-\delta}}\bigr)
\|\bar\omega_s^n-\bar\omega_s\|_{H^{-1-\delta}}\,\d s\\
&\le C T
\|H_\phi-H_\phi^\varepsilon\|_{L^2}
+C_{\phi,\varepsilon,T}
\bigg(\overline\E\int_0^T
\|\bar\omega_s^n-\bar\omega_s\|_{H^{-1-\delta}}^2
\,\d s\bigg)^{1/2}.
\end{aligned}
\]
Here the last inequality follows from Cauchy--Schwarz on $\overline\Omega\times[0,T]$, \eqref{eq:sc-uniform-H-minus-a} and  \eqref{eq:sc-white-noise-marginal-laws}. By  \eqref{eq:sc-L1-time-convergence}, the time integral on the right side $\overline\P$-a.s. converges to zero. Moreover, Minkowski's inequality and Lemma \ref{lem:white-noise-pairing-moments} give
\[
\begin{aligned}
\bigl(\overline\E\|\bar\omega_s^n\|_{H^{-1-\delta}}^4\bigr)^{1/2}
\le\sqrt3+\sum_{l\in\Z_0^2}\langle l\rangle^{-2-2\delta}
\bigl(\overline\E|\langle\bar\omega_s^n,e_l\rangle|^4\bigr)^{1/2}
\le C\biggl(1+\sum_{l\in\Z_0^2}
\langle l\rangle^{-2-2\delta}\biggr)<\infty.
\end{aligned}
\]
By \eqref{eq:sc-white-noise-marginal-laws}, the same bound holds for $\bar\omega_s$, uniformly in $s$. By the Cauchy--Schwarz inequality and $(a+b)^4\le8(a^4+b^4)$, we have
\[
\begin{aligned}
\sup_{n\ge1}\overline\E
\bigg(\int_0^T\|\bar\omega_s^n-\bar\omega_s\|_{H^{-1-\delta}}^2\,\d s\bigg)^2
&\le T\sup_{n\ge1}\overline\E\int_0^T
\|\bar\omega_s^n-\bar\omega_s\|_{H^{-1-\delta}}^4\,\d s\le C_{\delta,T}.
\end{aligned}
\]
Uniform integrability therefore gives convergence of its expectation to zero. Letting first $n\to\infty$ and then $\varepsilon\to0$ proves \eqref{eq:sc-nonlinear-convergence}.
\end{proof}

Next, we deal with the last term in \eqref{eq:sc-copied-weak-formulation}.

\begin{lemma}\label{prop:sc-compensation-convergence}
For every $\phi\in C^\infty(\T^2)$,
\begin{equation}\label{eq:sc-compensation-remainder-convergence}
\overline\E\sup_{t\le T}\bigg|\bar A_t^{n,\phi}
-\kappa\int_0^t\langle\bar\omega_s^n,\Delta\phi\rangle\,\mathrm{d}s\bigg|^2\to0,
\end{equation}
where $\kappa=\frac14\int_{|z|\le1}z^2\,\nu(\mathrm{d}z)$. Moreover,
\begin{equation}\label{eq:sc-compensation-final-convergence}
\sup_{t\le T}\bigg|\bar A_t^{n,\phi}
-\kappa\int_0^t\langle\bar\omega_s,\Delta\phi\rangle\,\mathrm{d}s\bigg|\to0
\quad\text{in }\overline\P\text{-probability}.
\end{equation}
\end{lemma}

\begin{proof}
Denote
\begin{equation*}
\Phi_z^n(x):=\sum_{k\in\Gamma_n}
\bigl[\phi\bigl(\varphi_{z\theta_k^n}^k(x)\bigr)-\phi(x)
-z\theta_k^n(\sigma_k\cdot\nabla\phi)(x)\bigr],
\quad x\in\T^2.
\end{equation*}
By Taylor's formula and \eqref{eq:fixed-marcus-map-explicit}, we have
\begin{equation*}
\begin{aligned}
\phi\bigl(\varphi_{z\theta_k^n}^k(x)\bigr)-\phi(x)
&=z\theta_k^n\sigma_k(x)\cdot\nabla\phi(x)
+\frac{z^2(\theta_k^n)^2}{2}
\nabla^2\phi\bigl(\eta_k^n(x)\bigr):
(\sigma_k\otimes\sigma_k)(x),
\end{aligned}
\end{equation*}
where $\eta_k^n(x)$ belongs to the line segment linking $x$ and $x+z\theta_k^n\sigma_k(x)$. Therefore,
\[
\begin{aligned}
\Phi_z^n(x)
&=\frac{z^2}{2}\sum_{k\in\Gamma_n}(\theta_k^n)^2
\nabla^2\phi\bigl(\eta_k^n(x)\bigr):
(\sigma_k\otimes\sigma_k)(x)\\
&=\frac{z^2}{2}\sum_{k\in\Gamma_n}(\theta_k^n)^2
\nabla^2\phi(x):(\sigma_k\otimes\sigma_k)(x)\\
&\quad+\frac{z^2}{2}\sum_{k\in\Gamma_n}(\theta_k^n)^2
\bigl[\nabla^2\phi\bigl(\eta_k^n(x)\bigr)-\nabla^2\phi(x)\bigr]:
(\sigma_k\otimes\sigma_k)(x).
\end{aligned}
\]
Let $\Psi_z^n$ be the last term. Recalling \eqref{eq-important-equality} and Assumption \ref{ass:scaling-theta}\textup{--(3)} we obtain
\[
\Phi_z^n(x)=\frac{z^2}{4}\Delta\phi(x)+\Psi_z^n(x).
\]
In particular, $\Psi_z^n=\Phi_z^n-\frac{z^2}{4}\Delta\phi$ is a smooth function of $x$. This decomposition yields
\[
\begin{aligned}
\bar A_t^{n,\phi}
&=\int_0^t\!\int_{|z|\le1}
\langle\bar\omega_s^n,\Phi_z^n\rangle
\,\nu(\mathrm{d}z)\,\mathrm{d}s=\kappa\int_0^t\langle\bar\omega_s^n,\Delta\phi\rangle
\,\mathrm{d}s
+\int_0^t\!\int_{|z|\le1}
\langle\bar\omega_s^n,\Psi_z^n\rangle
\,\nu(\mathrm{d}z)\,\mathrm{d}s.
\end{aligned}
\]

It remains to estimate the last term. Since $\eta_k^n(x)$ belongs to the line segment linking $x$ and $x+z\theta_k^n\sigma_k(x)$, we have
\[
\begin{aligned}
\bigl|\nabla^2\phi\bigl(\eta_k^n(x)\bigr)-\nabla^2\phi(x)\bigr|
&\le\|\nabla^3\phi\|_{L^\infty}\,|\eta_k^n(x)-x|\\
&\le\|\nabla^3\phi\|_{L^\infty}\,|z|\,|\theta_k^n|\,
\|\sigma_k\|_{L^\infty}\\
&\le\sqrt2\,\|\nabla^3\phi\|_{L^\infty}\,
|z|\,\|\theta^n\|_{\ell^\infty},
\end{aligned}
\]
where the last inequality uses
$\|\sigma_k\|_{L^\infty}\le\sqrt2$.
Also, since $\|\theta^n\|_{\ell^2}=1$,
\[
\sum_{k\in\Gamma_n}(\theta_k^n)^2
|(\sigma_k\otimes\sigma_k)(x)|
\le2\sum_{k\in\Gamma_n}(\theta_k^n)^2=2.
\]
Combining these estimates, we obtain
\[
\|\Psi_z^n\|_{L^\infty}
\le C|z|^3\|\nabla^3\phi\|_{L^\infty}
\|\theta^n\|_{\ell^\infty}.
\]
By the Cauchy--Schwarz inequality in time and Minkowski's inequality, we have
\[
\begin{aligned}
\overline\E\sup_{t\le T}
\bigg|\int_0^t\!\int_{|z|\le1}
\langle\bar\omega_s^n,\Psi_z^n\rangle
\,\nu(\mathrm{d}z)\,\mathrm{d}s\bigg|^2&\le T\int_0^T
\overline\E\bigg|
\int_{|z|\le1}\langle\bar\omega_s^n,\Psi_z^n\rangle
\,\nu(\mathrm{d}z)\bigg|^2\,\mathrm{d}s\\
&\le T\int_0^T
\bigg(\int_{|z|\le1}
\bigl(\overline\E|\langle\bar\omega_s^n,\Psi_z^n\rangle|^2\bigr)^{1/2}
\,\nu(\mathrm{d}z)\bigg)^2\,\mathrm{d}s.
\end{aligned}
\]
Since $\mathcal L_{\overline\P}(\bar\omega_s^n)=\mu$, Lemma \ref{lem:white-noise-pairing-moments} gives
$\bigl(\overline\E
|\langle\bar\omega_s^n,\Psi_z^n\rangle|^2\bigr)^{1/2}
\le\|\Psi_z^n\|_{L^2}.$
Substituting this bound and using the preceding estimate for $\Psi_z^n$, we obtain
\[
\begin{aligned}
\overline\E\sup_{t\le T}
\bigg|\int_0^t\!\int_{|z|\le1}
\langle\bar\omega_s^n,\Psi_z^n\rangle
\,\nu(\mathrm{d}z)\,\mathrm{d}s\bigg|^2
&\le T^2
\bigg(\int_{|z|\le1}\|\Psi_z^n\|_{L^2}
\,\nu(\mathrm{d}z)\bigg)^2\\
&\le C_\phi T^2\|\theta^n\|_{\ell^\infty}^2
\bigg(\int_{|z|\le1}z^2\,\nu(\mathrm{d}z)\bigg)^2
\to0,
\end{aligned}
\]
where we also used $|z|^3\le z^2$ for $|z|\le1$ and $\|\theta^n\|_{\ell^\infty}\to0$ as $n\to \infty$. This proves \eqref{eq:sc-compensation-remainder-convergence}.

Furthermore, by \eqref{eq:sc-L1-time-convergence}, $\overline\P$-a.s.,
\[
\sup_{t\le T}\bigg|
\int_0^t\langle\bar\omega_s^n-\bar\omega_s,\Delta\phi\rangle
\,\mathrm{d}s\bigg|
\le\|\Delta\phi\|_{H^{1+\delta}}
\int_0^T\|\bar\omega_s^n-\bar\omega_s\|_{H^{-1-\delta}}
\,\mathrm{d}s\to0.
\]
Combining this with \eqref{eq:sc-compensation-remainder-convergence} proves \eqref{eq:sc-compensation-final-convergence}.
\end{proof}

Finally, we turn to the martingale term $\bar M^{n,\phi}$ in \eqref{eq:sc-copied-weak-formulation}. 

\begin{lemma}\label{prop:sc-martingale-FCLT}
Possibly after extending the probability space, there exists an $L^2(\T^2;\R^2)$-cylindrical Wiener process $\bar W$, with respect to a filtration to which $\bar\omega$ is adapted, such that, for every $\phi_1,\ldots,\phi_m\in C^\infty(\T^2)$, as $n\to \infty$,
\begin{equation}\label{eq:sc-vector-martingale-convergence}
(\bar M^{n,\phi_1},\ldots,\bar M^{n,\phi_m})
\to
\sqrt{2\kappa}
\biggl(
\int_0^\cdot
\langle\nabla^{\perp}\phi_i,\mathrm{d}\bar W_s\rangle_{L^2}
\biggr)_{i=1}^m
\end{equation}
in probability in $D([0,T];\R^m)$ with the Skorokhod $J_1$ topology, where
$\kappa=\frac14\int_{|z|\le1}z^2\,\nu(\mathrm{d}z).$
Moreover,
\[
\overline\P\text{-a.s.} \quad\bar\omega\in C([0,T];H^{-1-\delta}(\T^2)).
\]
\end{lemma}
\begin{proof}
We prove that the limiting processes $\bar M^\phi$ are continuous martingales and admit a representation with a common cylindrical Wiener process.

\medskip
\textbf{Step 1.}
We first identify the limit of the martingale terms and its law. For $\phi\in C^\infty(\T^2)$, define
\[
\bar M_t^\phi
:=\langle\bar\omega_t-\bar\omega_0,\phi\rangle
-\bar B_t^\phi
-\kappa\int_0^t
\langle\bar\omega_s,\Delta\phi\rangle\,\mathrm{d}s.
\]
Fix $\phi_1,\ldots,\phi_m\in C^\infty(\T^2)$. The convergence $\bar\omega^n\to\bar\omega$ in $D\big([0,T]; H^{-1-\delta}(\T^2) \big)$, together with Proposition \ref{conD}, yields
\begin{equation}\label{jcon}
\bigl(\langle\bar\omega^n,\phi_i\rangle\bigr)_{i=1}^m
\to
\bigl(\langle\bar\omega,\phi_i\rangle\bigr)_{i=1}^m
\quad \overline\P\text{-a.s.}\,\,\text{in }D([0,T];\R^m).
\end{equation}
Combining Lemmas \ref{prop:sc-nonlinear-convergence} and \ref{prop:sc-compensation-convergence} with \eqref{eq:sc-copied-weak-formulation} and \eqref{jcon}, we obtain
\begin{equation}\label{eq:sc-residual-martingale-convergence}
(\bar M^{n,\phi_1},\ldots,\bar M^{n,\phi_m})
\to
(\bar M^{\phi_1},\ldots,\bar M^{\phi_m})
\quad\text{in probability in }D([0,T];\R^m).
\end{equation}

Lemma \ref{lem:sc-martingale-FCLT-verification} in Appendix \ref{app:martingale-FCLT} verifies the assumptions of Theorem \ref{thm:martingale-FCLT}. Hence $(\bar M^{n,\phi_1},\ldots,\bar M^{n,\phi_m})$ converges in distribution to a Brownian motion with covariance matrix $(c_{ij})_{1\le i,j\le m}$, where
\[
c_{ij}=2\kappa
\langle\nabla^{\perp}\phi_i,\nabla^{\perp}\phi_j\rangle_{L^2}.
\]
Comparing this convergence with \eqref{eq:sc-residual-martingale-convergence}, we conclude from the uniqueness of the limit in distribution that
$(\bar M^{\phi_1},\ldots,\bar M^{\phi_m})$
has the same law as the above Brownian motion. In particular, $\bar M^\phi$ has continuous paths for every $\phi\in C^\infty(\T^2)$, and
\begin{equation}\label{eq:sc-limit-martingale-covariance}
[\bar M^\phi,\bar M^\psi]_t
=2\kappa t
\langle\nabla^{\perp}\phi,\nabla^{\perp}\psi\rangle_{L^2},
\quad
\phi,\psi\in C^\infty(\T^2).
\end{equation}

\medskip
\textbf{Step 2.}
We prove that $\bar\omega$ has continuous paths and that $\bar M^\phi$ is a martingale in the filtration of $\bar\omega$. By Step~1, the definition of $\bar M^{e_k}$ and the continuity of the two time integrals, $t\mapsto\langle\bar\omega_t,e_k\rangle$ is continuous for every $k\in\Z_0^2$. Taking $\phi=1$ in the definition of $\bar M^\phi$ and using $\bar M^1=0$ from Step~1, we also obtain
\[
\langle\bar\omega_t,1\rangle
=\langle\bar\omega_0,1\rangle,\quad t\in[0,T].
\]
Since $\Z_0^2$ is countable, these assertions hold on a common event of probability one. On this event, for every $t\in(0,T]$ and $k\in\Z_0^2$,
\[
\begin{aligned}
\langle\bar\omega_t-\bar\omega_{t-},e_k\rangle
&=\langle\bar\omega_t,e_k\rangle
-\lim_{s\uparrow t}\langle\bar\omega_s,e_k\rangle
=0,
\end{aligned}
\]
and $\langle\bar\omega_t-\bar\omega_{t-},1\rangle=0$. Consequently,
\[
\begin{aligned}
\|\bar\omega_t-\bar\omega_{t-}\|_{H^{-1-\delta}}^2
=|\langle\bar\omega_t-\bar\omega_{t-},1\rangle|^2+\sum_{k\in\Z_0^2}\langle k\rangle^{-2-2\delta}
|\langle\bar\omega_t-\bar\omega_{t-},e_k\rangle|^2
=0.
\end{aligned}
\]
Thus $\bar\omega_t=\bar\omega_{t-}$ for every $t\in(0,T]$. Since $\bar\omega$ already has c\`adl\`ag paths in $H^{-1-\delta}(\T^2)$, its paths are continuous.

Let $(\overline{\mathcal F}_t)$ be the completed, right-continuous natural filtration of $\bar\omega$. By its definition, $\bar M^\phi$ is adapted to this filtration. Fix $0\le s_1,\ldots,s_m\le s<t\le T$, and let $F:(H^{-1-\delta}(\T^2))^m\to\R$ be bounded and continuous. For every $n$, the martingale property of $\bar M^{n,\phi}$ gives
\[
\overline\E\bigl[
(\bar M_t^{n,\phi}-\bar M_s^{n,\phi})
F(\bar\omega_{s_1}^n,\ldots,\bar\omega_{s_m}^n)
\bigr]=0.
\]
Since $\bar\omega$ has continuous paths, the Skorokhod convergence $\bar\omega^n\to\bar\omega$ implies that, $\overline\P$-a.s., $\bar\omega_{s_i}^n\to\bar\omega_{s_i}$ for $i=1,\ldots,m$. Moreover, the continuity of $\bar M^\phi$ and \eqref{eq:sc-residual-martingale-convergence} imply, as $n\to \infty$,
\[
\bar M_t^{n,\phi}-\bar M_s^{n,\phi}
\to\bar M_t^\phi-\bar M_s^\phi
\quad\text{in probability}.
\]
By the continuity of $F$, the products
\[
(\bar M_t^{n,\phi}-\bar M_s^{n,\phi})
F(\bar\omega_{s_1}^n,\ldots,\bar\omega_{s_m}^n)
\]
therefore converge in probability to
$(\bar M_t^\phi-\bar M_s^\phi)F(\bar\omega_{s_1},\ldots,\bar\omega_{s_m})$.

The boundedness of $F$ and \eqref{eq:sc-uniform-fourth-moment} imply that these products are uniformly integrable. We may thus pass to the limit in the preceding martingale identity and obtain
\[
\overline\E\bigl[
(\bar M_t^\phi-\bar M_s^\phi)
F(\bar\omega_{s_1},\ldots,\bar\omega_{s_m})
\bigr]=0.
\]
A monotone class argument shows that $\bar M^\phi$ is a martingale in the natural filtration of $\bar\omega$. Since $\bar M^\phi$ is continuous and square-integrable by Step~1, this martingale property extends to the completed, right-continuous natural filtration
$(\overline{\mathcal F}_t)$.

For $\phi,\psi\in C^\infty(\T^2)$, the predictable quadratic covariation of these continuous martingales agrees with their quadratic covariation. Hence \eqref{eq:sc-limit-martingale-covariance} yields
\begin{equation}\label{eq:sc-limit-martingale-dense-family}
\langle\bar M^\phi,\bar M^\psi\rangle_t
=[\bar M^\phi,\bar M^\psi]_t
=2\kappa t\langle\nabla^{\perp}\phi,\nabla^{\perp}\psi\rangle_{L^2}.
\end{equation}

\medskip
\textbf{Step 3.}
We construct a common cylindrical Wiener process representing $\bar M^\phi$ for every $\phi\in C^\infty(\T^2)$. Define
\[
\bar W_t(\nabla^{\perp}\phi)
:=\frac{\bar M_t^\phi}{\sqrt{2\kappa}},
\quad \phi\in C^\infty(\T^2).
\]
By linearity, \eqref{eq:sc-limit-martingale-dense-family} and L\'evy's characterization, this definition extends by continuity to a cylindrical $(\overline{\mathcal F}_t)$-Wiener process on the closure of smooth divergence-free fields with zero spatial average in $L^2(\T^2;\R^2)$. Adding an independent cylindrical Wiener process on its orthogonal complement gives an $L^2(\T^2;\R^2)$-cylindrical Wiener process $\bar W$ on an extension of the probability space and filtration. By construction,
\begin{equation*}
\bar M_t^\phi
=\sqrt{2\kappa}\int_0^t
\langle\nabla^{\perp}\phi,\mathrm{d}\bar W_s\rangle_{L^2},
\quad \phi\in C^\infty(\T^2).
\end{equation*}
Combining this representation with \eqref{eq:sc-residual-martingale-convergence} proves \eqref{eq:sc-vector-martingale-convergence}. This completes the proof.
\end{proof}

\subsection{Proof of Theorem \ref{thm:intro-scaling-limit}}
\label{subsec:sc-limit-identification}

\begin{proof}[Proof of Theorem \ref{thm:intro-scaling-limit}]
The tightness assertion follows from Theorem \ref{thm:sc-tightness}. By Lemma \ref{prop:sc-martingale-FCLT}, the process $\bar\omega$ has continuous paths, and there exists a common $L^2(\T^2;\R^2)$-cylindrical Wiener process $\bar W$ with respect to a filtration to which $\bar\omega$ is adapted.

By Lemmas \ref{prop:sc-nonlinear-convergence},  \ref{prop:sc-compensation-convergence} and \ref{prop:sc-martingale-FCLT}, we may pass to the limit in \eqref{eq:sc-copied-weak-formulation}. For every $\phi\in C^\infty(\T^2)$, $\overline\P$-a.s. for all $t\in[0,T]$,
\begin{equation*}
\begin{aligned}
\langle\bar\omega_t,\phi\rangle
&=\langle\bar\omega_0,\phi\rangle
+\int_0^t
\langle\bar\omega_s\otimes\bar\omega_s,H_\phi\rangle
\,\mathrm{d}s+
\kappa\int_0^t
\langle\bar\omega_s,\Delta\phi\rangle\,\mathrm{d}s
+\sqrt{2\kappa}\int_0^t
\langle\nabla^{\perp}\phi,\mathrm{d}\bar W_s\rangle_{L^2}.
\end{aligned}
\end{equation*}
Thus $(\bar\omega,\bar W)$ satisfies \eqref{eq:intro-limit-equation}, while \eqref{eq:intro-limit-stationarity} follows from \eqref{eq:sc-white-noise-marginal-laws}. To prove uniqueness in law of stationary white-noise solutions, we use the Biot--Savart law to transform the above equation to the velocity formulation of 2D Navier--Stokes equation driven by space-time white noise; it is known that the uniqueness in law of stationary solutions holds for the latter equation, see \cite[Proposition 2.11]{FlandoliLuo2020}. This implies the uniqueness in law of stationary white-noise solutions to \eqref{eq:intro-limit-equation}. Consequently, all subsequential limits have the same law, which yields the convergence in distribution of the entire sequence $\{\bar \omega^n \}_{n\ge 1}$. This completes the proof.
\end{proof}

\begin{appendices}
\renewcommand{\appendixname}{Appendix}
\renewcommand{\thesection}{\Alph{section}}

\section{Verification of the martingale convergence conditions}
\label{app:martingale-FCLT}
This appendix verifies the conditions of the martingale functional central limit theorem used in the proof of Lemma \ref{prop:sc-martingale-FCLT}. We first recall the theorem on a fixed time interval.

\begin{theorem}[{\cite[Theorem~2.1(ii)]{Whitt2007}}]
\label{thm:martingale-FCLT}
Let $m\ge 1$ and $M^n=(M^{n,1},\ldots,M^{n,m})$ be c\`adl\`ag, locally square-integrable martingales on $[0,T]$, with $M_0^n=0$. Their probability spaces and filtrations may depend on $n$. Let $C=(c_{ij})_{1\le i,j\le m}$ be a symmetric nonnegative definite matrix. Assume that, for every $1\le i,j\le m$,
\[
\E\sup_{0<s\le T}
\bigl|\Delta\langle M^{n,i},M^{n,j}\rangle_s\bigr|\to0,
\quad
\E\sup_{0<s\le T}\|\Delta M_s^n\|_{\R^m}^2\to0,
\]
and
\[
\langle M^{n,i},M^{n,j}\rangle_t\to c_{ij}t
\quad\text{in probability for every }t\in[0,T].
\]
Then $M^n$ converges in distribution in $D([0,T];\R^m)$ to a Brownian motion $B$ with
\[
\E B_t=0,
\quad
\E[B_t^iB_s^j]=c_{ij}(t\wedge s),
\quad
0\le s,t\le T.
\]
\end{theorem}

We next verify the assumptions of Theorem \ref{thm:martingale-FCLT} for the martingales $\bar M^{n,\phi}$ in \eqref{eq:sc-copied-weak-formulation}.

\begin{lemma}\label{lem:sc-martingale-FCLT-verification}
For each $n\ge1$, the processes $\bar M^{n,\phi}$ are square-integrable martingales, starting from zero, in the completed, right-continuous natural filtration of $(\bar\omega^n,\bar Z^n)$. Their predictable quadratic covariations are continuous. Moreover, for every $\phi,\psi\in C^\infty(\T^2)$, as $n\to \infty$,
\begin{equation}\label{eq:sc-bracket-convergence}
\overline\E\sup_{t\le T}
\bigl|\langle\bar M^{n,\phi},\bar M^{n,\psi}\rangle_t
-2\kappa t\langle\nabla^{\perp}\phi,\nabla^{\perp}\psi\rangle_{L^2}\bigr|
\to0,
\end{equation}
\begin{equation}\label{eq:sc-maximal-jump-convergence}
\overline\E\sup_{0<s\le T}
|\Delta\bar M_s^{n,\phi}|^2\to0,
\end{equation}
and
\begin{equation}\label{eq:sc-uniform-fourth-moment}
\sup_{n\ge1}\overline\E\sup_{t\le T}
|\bar M_t^{n,\phi}|^4<\infty.
\end{equation}
In particular, for every finite family $\phi_1,\ldots,\phi_m\in C^\infty(\T^2)$, the vector $(\bar M^{n,\phi_1},\ldots,\bar M^{n,\phi_m})$ satisfies the assumptions of Theorem \ref{thm:martingale-FCLT}, with
$c_{ij}=2\kappa\langle\nabla\phi_i,\nabla\phi_j\rangle_{L^2}$.
\end{lemma}

\begin{proof}
Recall the functions $G_{k,z}^{n,\phi}$ and $R_{k,z}^{n,\phi}$ defined at the beginning of Section \ref{subs-identif-limit}; we have
\begin{equation}\label{eq:sc-G-linear-remainder}
G_{k,z}^{n,\phi}
=z\theta_k^n\sigma_k\cdot\nabla\phi+R_{k,z}^{n,\phi}.
\end{equation}
By Lemma \ref{lem:ae-one-point-composition-estimates} and
$\|\sigma_k\|_{L^\infty}\le\sqrt2$,
\begin{equation}\label{eq:sc-G-R-L2-bounds}
\|G_{k,z}^{n,\phi}\|_{L^2}
\le C_\phi|z|\,|\theta_k^n|,
\quad
\|R_{k,z}^{n,\phi}\|_{L^2}
\le C_\phi z^2|\theta_k^n|^2.
\end{equation}
Together with \eqref{eq:sc-white-noise-pairing-moments} and the compensated-Poisson isometry, these bounds show that each $\bar M^{n,\phi}$ is a square-integrable martingale, starting from zero, in the completed, right-continuous natural filtration of
$(\bar\omega^n,\bar Z^n)$.

\medskip
\textbf{Step 1.}
We first prove convergence of the predictable quadratic covariations. By the formula for the predictable quadratic covariation of compensated Poisson integrals,
\[
\langle\bar M^{n,\phi},\bar M^{n,\psi}\rangle_t
=\sum_{k\in\Gamma_n}\int_0^t\!\int_{|z|\le1}
\langle\bar\omega_s^n,G_{k,z}^{n,\phi}\rangle
\langle\bar\omega_s^n,G_{k,z}^{n,\psi}\rangle
\,\nu(\mathrm{d}z)\,\mathrm{d}s.
\]
By \eqref{eq-important-equality} and the definition of $\kappa$ in Lemma \ref{prop:sc-compensation-convergence}, we have
\[
\begin{aligned}
&\bigg(\int_{|z|\le1}z^2\,\nu(\mathrm{d}z)\bigg)
\sum_{k\in\Gamma_n}(\theta_k^n)^2
\langle\sigma_k\cdot\nabla\phi,
\sigma_k\cdot\nabla\psi\rangle_{L^2}=2\kappa
\langle\nabla^{\perp}\phi,\nabla^{\perp}\psi\rangle_{L^2}.
\end{aligned}
\]
Define
\[
\begin{aligned}
\bar Q_n^{\phi,\psi}(t)
&:=4\kappa \int_0^t\sum_{k\in\Gamma_n}(\theta_k^n)^2
\Bigl[ \langle\bar\omega_s^n,\sigma_k\cdot\nabla\phi\rangle
\langle\bar\omega_s^n,\sigma_k\cdot\nabla\psi\rangle-
\langle\sigma_k\cdot\nabla\phi,
\sigma_k\cdot\nabla\psi\rangle_{L^2}
\Bigr]\,\mathrm{d}s.
\end{aligned}
\]
Expanding the product by \eqref{eq:sc-G-linear-remainder}, and using \eqref{eq:sc-G-R-L2-bounds} and the Cauchy--Schwarz inequality, we obtain
\begin{equation}\label{eq:sc-bracket-decomposition}
\begin{aligned}
&\overline\E\sup_{t\le T}
\bigl|\langle\bar M^{n,\phi},\bar M^{n,\psi}\rangle_t
-2\kappa t\langle \nabla^\perp \phi,\nabla^\perp\psi \rangle_{L^2}
-\bar Q_n^{\phi,\psi}(t)\bigr|\\
&\quad\le C_{\phi,\psi,T}\bigg(
\sum_{k\in\Gamma_n}|\theta_k^n|^3
\int_{|z|\le1}|z|^3\,\nu(\mathrm{d}z)
+\sum_{k\in\Gamma_n}|\theta_k^n|^4
\int_{|z|\le1}|z|^4\,\nu(\mathrm{d}z)
\bigg)\\
&\quad\le
C_{\phi,\psi,T,\nu}\|\theta^n\|_{\ell^\infty}\to0,
\end{aligned}
\end{equation}
where we used
$\sum_k|\theta_k^n|^p
\le\|\theta^n\|_{\ell^\infty}^{p-2}$ for $p\ge2$,
$\|\theta^n\|_{\ell^\infty}\le1$ and $|z|^p\le z^2$ for $|z|\le1$.

To estimate $\bar Q_n^{\phi,\psi}$, we first take $\psi=\phi$. Then the Cauchy--Schwarz inequality in time gives
\[
\begin{aligned}
\overline\E\sup_{t\le T}|\bar Q_n^{\phi,\phi}(t)|^2
&\le 16\kappa^2 T
\int_0^T\overline\E\bigg|
\sum_{k\in\Gamma_n}(\theta_k^n)^2
\Bigl(\langle\bar\omega_s^n,\sigma_k\cdot\nabla\phi\rangle^2
-\|\sigma_k\cdot\nabla\phi\|_{L^2}^2\Bigr)
\bigg|^2\,\mathrm{d}s\\
&=32 \kappa^2T^2
\sum_{k,l\in\Gamma_n}(\theta_k^n)^2(\theta_l^n)^2
\langle\sigma_k\cdot\nabla\phi,
\sigma_l\cdot\nabla\phi\rangle_{L^2}^2,
\end{aligned}
\]
where the last equality follows by  applying Wick's formula. Since $\{\sigma_l\}_{l\in\Z_0^2}$ is an orthonormal system in $L^2(\T^2;\R^2)$, Bessel's inequality yields
\[
\begin{aligned}
&\sum_{k,l\in\Gamma_n}
(\theta_k^n)^2(\theta_l^n)^2
\langle \sigma_k\cdot\nabla\phi,
\sigma_l\cdot\nabla\phi \rangle_{L^2}^2\\
&\quad\le
\|\theta^n\|_{\ell^\infty}^2
\sum_{k\in\Gamma_n}(\theta_k^n)^2
\sum_{l\in\Z_0^2}
\langle(\sigma_k\cdot\nabla\phi)\nabla\phi,
\sigma_l\rangle_{L^2}^2\\
&\quad\le
\|\theta^n\|_{\ell^\infty}^2
\sum_{k\in\Gamma_n}(\theta_k^n)^2
\|(\sigma_k\cdot\nabla\phi)\nabla\phi\|_{L^2}^2
\le C_\phi\|\theta^n\|_{\ell^\infty}^2.
\end{aligned}
\]
For general $\phi,\psi$, the identity
\[
\bar Q_n^{\phi,\psi}
=\frac14\bigl(
\bar Q_n^{\phi+\psi,\phi+\psi}
-\bar Q_n^{\phi-\psi,\phi-\psi}
\bigr)
\]
therefore gives
\begin{equation}\label{eq:sc-Q-L2-convergence}
\overline\E\sup_{t\le T}
|\bar Q_n^{\phi,\psi}(t)|^2
\le C_{\phi,\psi,T,\nu}
\|\theta^n\|_{\ell^\infty}^2\to0.
\end{equation}
Combining \eqref{eq:sc-bracket-decomposition} and \eqref{eq:sc-Q-L2-convergence} proves \eqref{eq:sc-bracket-convergence}.

\medskip
\textbf{Step 2.}
We next estimate the maximal jumps. For each $n$, distinct noise coordinates $\overline\P$-a.s. have no simultaneous jumps. By the property of Poisson random measure, we have
\[
\begin{aligned}
\overline\E\sup_{0<s\le T}
|\Delta\bar M_s^{n,\phi}|^2
&\le
\bigg(
\overline\E\sum_{0<s\le T}
|\Delta\bar M_s^{n,\phi}|^4
\bigg)^{1/2}\\
&=
\bigg(
\sum_{k\in\Gamma_n}\int_0^T\!\int_{|z|\le1}
\overline\E
|\langle\bar\omega_{s}^n,G_{k,z}^{n,\phi}\rangle|^4
\,\nu(\mathrm{d}z)\,\mathrm{d}s
\bigg)^{1/2}\\
&\le C_{\phi,T}
\bigg(
\sum_{k\in\Gamma_n}|\theta_k^n|^4
\int_{|z|\le1}|z|^4\,\nu(\mathrm{d}z)
\bigg)^{1/2}
\le C_{\phi,T,\nu}
\|\theta^n\|_{\ell^\infty}\to0,
\end{aligned}
\]
where the third step follows from \eqref{eq:sc-white-noise-pairing-moments} and \eqref{eq:sc-G-R-L2-bounds}. This proves \eqref{eq:sc-maximal-jump-convergence}. For a fixed family $\phi_1,\ldots,\phi_m$, \eqref{eq:sc-maximal-jump-convergence} gives
\[
\overline\E\sup_{0<s\le T}
\bigl\|
\bigl(
\Delta\bar M_s^{n,\phi_1},\ldots,
\Delta\bar M_s^{n,\phi_m}
\bigr)
\bigr\|_{\R^m}^2
\le
\sum_{i=1}^m
\overline\E\sup_{0<s\le T}
|\Delta\bar M_s^{n,\phi_i}|^2\to0.
\]
By the formula in Step~1,
$\langle\bar M^{n,\phi_i},\bar M^{n,\phi_j}\rangle$
is a time integral and hence has continuous paths. Therefore, for every $n\ge1$ and $1\le i,j\le m$,
\[
\overline\E\sup_{0<s\le T}
\bigl|
\Delta\langle\bar M^{n,\phi_i},\bar M^{n,\phi_j}\rangle_s
\bigr|=0.
\]
Together with \eqref{eq:sc-bracket-convergence}, these estimates verify the assumptions of Theorem \ref{thm:martingale-FCLT} for
$(\bar M^{n,\phi_1},\ldots,\bar M^{n,\phi_m})$,
with
$c_{ij}=2\kappa
\langle\nabla^\perp\phi_i,\nabla^\perp\phi_j\rangle_{L^2}$.

\medskip
\textbf{Step 3.}
Finally, Kunita's inequality \cite[Theorem~4.4.23]{Levyprocess} gives
\[
\begin{aligned}
\overline\E\sup_{t\le T}|\bar M_t^{n,\phi}|^4
&\le C\overline\E\bigg(
\sum_{k\in\Gamma_n}\int_0^T\!\int_{|z|\le1}
|\langle\bar\omega_{s}^n,G_{k,z}^{n,\phi}\rangle|^2
\,\nu(\mathrm{d}z)\,\mathrm{d}s\bigg)^2\\
&\quad+C\sum_{k\in\Gamma_n}\int_0^T\!\int_{|z|\le1}
\overline\E|\langle\bar\omega_{s}^n,G_{k,z}^{n,\phi}\rangle|^4
\,\nu(\mathrm{d}z)\,\mathrm{d}s.
\end{aligned}
\]
For the first term, Minkowski's inequality gives
\[
\begin{aligned}
&\bigg[\overline\E\bigg(
\sum_{k\in\Gamma_n}\int_0^T\!\int_{|z|\le1}
|\langle\bar\omega_{s}^n,G_{k,z}^{n,\phi}\rangle|^2
\,\nu(\mathrm{d}z)\,\mathrm{d}s\bigg)^2\bigg]^{1/2}\\
&\quad\le\sum_{k\in\Gamma_n}\int_0^T\!\int_{|z|\le1}
\bigl(\overline\E
|\langle\bar\omega_{s}^n,G_{k,z}^{n,\phi}\rangle|^4
\bigr)^{1/2}\,\nu(\mathrm{d}z)\,\mathrm{d}s\\
&\quad\le CT\sum_{k\in\Gamma_n}\int_{|z|\le1}
\|G_{k,z}^{n,\phi}\|_{L^2}^2\,\nu(\mathrm{d}z),
\end{aligned}
\]
where the last step uses \eqref{eq:sc-white-noise-pairing-moments} with $p=2$. The same moment estimate dominates the second term by
$CT\sum_{k\in\Gamma_n}\int_{|z|\le1}
\|G_{k,z}^{n,\phi}\|_{L^2}^4\,\nu(\mathrm{d}z)$.
Finally, \eqref{eq:sc-G-R-L2-bounds}, $\|\theta^n\|_{\ell^2}=1$ and $\sum_k|\theta_k^n|^4\le1$ bound both deterministic integrals uniformly in $n$, using $|z|^4\le z^2$ for $|z|\le1$. Substituting these bounds proves \eqref{eq:sc-uniform-fourth-moment} and completes the proof.
\end{proof}
\end{appendices}

\bigskip

\noindent\textbf{Acknowledgements.} The first author is grateful to the financial supports of the National Natural Science Foundation of China (No. 12595281) and the Open Foundation of the State Key Laboratory of Mathematical Sciences (Grant No. 09). The second author is grateful to the financial supports of the National Natural Science Foundation of China (No. 12601266) and the Stability Support Program for Basic Research (Grant No. WZJC202601005).

\bigskip

\noindent\textbf{Declaration of AI use.} In preparing this manuscript, the authors acknowledge the use of ChatGPT~6, which suggested the proof strategy for the uniform negative Sobolev estimate in Theorem \ref{thm:wn-uniform-H-minus-a} of Subsection \ref{subsec:wn-uniform-negative-Sobolev}. With its assistance, the authors also located the martingale functional central limit theorem of Whitt \cite[Theorem~2.1(ii)]{Whitt2007}, stated here as Theorem \ref{thm:martingale-FCLT}. ChatGPT~6 was also used to improve the English and to help identify potential mathematical errors in the manuscript.  The authors reviewed and revised the AI-assisted content and take full responsibility for the mathematical arguments and the final manuscript.

\end{document}